\documentclass[11pt]{article}
\usepackage{iftex}
\ifpTeX
  \PassOptionsToPackage{dvipdfmx}{xcolor}
  \PassOptionsToPackage{dvipdfmx}{hyperref}
\fi
\usepackage[T1]{fontenc}
\usepackage{lmodern}
\usepackage[margin=29mm]{geometry}
\usepackage{amsmath,amssymb,amsthm,mathtools,microtype}
\usepackage{xcolor,framed}

\usepackage{mathbbol}
\usepackage[hidelinks,pdftitle={On several questions concerning the Borel conjecture and its dual}]{hyperref}
\allowdisplaybreaks[2]
\numberwithin{equation}{section}
\newtheorem{theorem}{Theorem}[section]
\newtheorem{lemma}[theorem]{Lemma}
\newtheorem{proposition}[theorem]{Proposition}
\newtheorem{corollary}[theorem]{Corollary}
\theoremstyle{definition}
\newtheorem{definition}{Definition}[section]
\newcommand{\CH}{\mathsf{CH}}
\newcommand{\BC}{\mathsf{BC}}
\newcommand{\dBC}{\mathsf{dBC}}
\newcommand{\SN}{\mathcal{SN}}
\newcommand{\SM}{\mathcal{SM}}
\newcommand{\Lb}{\mathsf{Lb}}
\newcommand{\NullCode}{\mathsf{NullCode}}
\newcommand{\NN}{\mathcal N}
\newcommand{\MM}{\mathcal M}
\newcommand{\EE}{\mathcal E}
\newcommand{\covtE}{\operatorname{cov}_t(\EE)}
\newcommand{\epat}{\mathfrak{e}_{\mathrm{pat}}}
\newcommand{\daLc}{\mathfrak{d}^{\mathrm{aLc}}_{\bar{q},1}}
\newcommand{\PP}{\mathbb P}
\newcommand{\QQ}{\mathbb Q}
\newcommand{\LL}{\mathbb L}
\newcommand{\Ma}{\mathbb{Ma}}
\newcommand{\Mi}{\mathbb{Mi}}
\newcommand{\res}{\upharpoonright}
\newcommand{\ctbl}{[2^\omega]^{\leq\aleph_0}}
\DeclareMathOperator{\epd}{epd}
\newcommand{\Expect}{\mathbf{E}}
\newcommand{\Count}{\mathsf{count}}
\DeclareMathOperator{\ran}{ran}
\DeclareMathOperator{\err}{err}
\DeclareMathOperator{\supp}{supp}
\DeclareMathOperator{\ot}{otp}
\DeclareMathOperator{\stem}{stem}
\DeclareMathOperator{\diam}{diam}

\usepackage{xpatch}
\newcounter{proofdepth}

\xpretocmd{\proof}{%
	\stepcounter{proofdepth}%
	\ifnum\value{proofdepth}=1
	\else
	\fi
}{}{}

\xapptocmd{\endproof}{%
	\addtocounter{proofdepth}{-1}%
}{}{}

\newcounter{claim}[theorem]

\newtheorem{innerclaim}{Claim}

\newenvironment{claim}{%
	\refstepcounter{claim}%
	\begin{innerclaim}
	}{%
	\end{innerclaim}
}

\title{On several questions concerning the Borel conjecture and its dual}
\author{Tatsuya Goto\\[2pt]
	\small Institute of Discrete Mathematics and Geometry, TU Wien,\\
	\small Wiedner Hauptstra\ss{}e 8--10/104, 1040 Wien, Austria\\
	\small e-mail: \texttt{goto.tatsuya@icloud.com}}
\date{\today}

\begin{document}
\maketitle
\begin{abstract}
A forcing with effective Axiom~A and the Laver property for its
fusion orders destroys the strong measure zero property of every
uncountable ground-model set when it adds a dominating real.
Over \(\mathsf{CH}\) we construct a proper forcing with the ordinary Laver
property that adds a dominating real and forces a ground-model
uncountable strong measure zero set to remain strong measure zero.
These results answer Wohofsky's Question~2.18. We prove the Borel
conjecture in the iterations of increasing Sacks amoeba forcing,
the Miller square, and Zapletal's club-shooting forcing. We also
construct an uncountable strongly meager set in the Laver model and
prove the consistency of
\((\mathcal E,\mathcal M)^*=[2^\omega]^{\leq\aleph_0}\).
\end{abstract}

{\linespread{0.86}\small
 \tableofcontents}
\clearpage

\section{Introduction}

Two classes of small sets have long been studied in combinatorial set
theory, both on the real line and in Cantor space \(2^\omega\).
These are the ideal \(\SN\) of strong measure zero sets and the family
\(\SM\) of strongly meager sets. The \emph{Borel conjecture} (\(\BC\)) asserts that
every strong measure zero set is countable, i.e., \(\SN=\ctbl\).
The \emph{dual Borel conjecture} (\(\dBC\)) asserts that \(\SM=\ctbl\).
The class \((\EE,\MM)^*\), defined using the ideal \(\EE\) generated
by closed null sets and the ideal \(\MM\) of meager sets, gives a
natural simultaneous strengthening of both conjectures. We answer
several questions about these conjectures and their variants
\cite{woh,weiss,weiss-centenary}.

A key feature of Laver's consistency proof of \(\BC\) is that the
iteration adds dominating reals while retaining the Laver property.
Wohofsky asked whether a forcing with the Laver property can add a
dominating real and preserve an uncountable strong measure zero set
\cite[Question 2.18]{woh}. Our answer has two parts. If the forcing
satisfies effective Axiom~A and has the Laver property for the
corresponding fusion orders, adding a dominating real destroys strong
measure zero for every uncountable ground-model set
(Theorem~\ref{thm:effective}). Under \(\CH\) this criterion yields
\(\BC\) in the \(\omega_2\)-stage iterations of increasing Sacks amoeba
forcing \(\mathbb A\) and of the Miller square \(\Mi\times\Mi\)
(Corollaries~\ref{cor:amoeba} and~\ref{cor:miller-square}). This
answers Wohofsky's question about the amoeba model
\cite[Question 2.41]{woh}.

Under \(\CH\) we also construct a proper forcing \(\PP\) with the
ordinary Laver property that adds a dominating real and preserves a
ground-model strong measure zero set of size \(\aleph_1\)
(Theorem~\ref{thm:counter}). We use Mathias forcing and the parametrized
Galvin--Prikry theorem to prepare a special strong measure zero set
\(X\) in the ground model. The second forcing ensures that \(X\)
remains strong measure zero.

Zapletal's club-shooting forcing \(P_S\) gives another model of \(\BC\).
Using an auxiliary Laver extension, we show that \(P_S\) has the Laver
property and that a single stage destroys strong measure zero for all
uncountable ground-model sets. Under \(\CH\) the \(\omega_2\)-stage
iteration of \(P_S\) therefore forces \(\BC\) (Theorem~\ref{thm:zap}).

Bartoszy\'nski and Shelah proved that the Laver model contains no
strongly meager set of size \(\mathfrak c\) \cite{bs}. Wohofsky then
asked whether \(\dBC\) holds in that model \cite[Question 3.33]{woh}.
We answer this question negatively. Under \(\CH\) we construct
\(X\subseteq 2^\omega\) of size \(\aleph_1\) such that the
\(\omega_2\)-stage Laver iteration forces \(\check X\in\SM\)
(Theorem~\ref{thm:dBC}). Two ingredients are crucial. In countable
Laver iterations we use fusion in the weak-star topology to find a
ground-model perfect set inside a name for a closed set. Continuous
reading of names lets us enumerate the codes on countably many
coordinates needed for the construction.

Finally we answer the questions of Weiss \cite[Question 9]{weiss}
\cite[Question 2.22]{weiss-centenary} and Tsaban
\cite[Question 10]{weiss} about \((\EE,\MM)^*\). In view of
Cie\'slak's equivalence \cite[Theorem 2.17]{cieslak}, we construct a
forcing extension of a model of \(\CH\) in which every
\(X\in[2^\omega]^{\aleph_1}\) admits an \(E\in\EE\) with
\(X+E=2^\omega\). This proves the consistency of
\((\EE,\MM)^*=\ctbl\) (Theorem~\ref{thm:em}). Since this equality
implies both \(\BC\) and \(\dBC\), we obtain another proof of the
consistency of \(\BC+\dBC\), originally proved by Goldstern, Kellner,
Shelah and Wohofsky \cite{gksw}.

Section~2 collects the notation and facts about forcing and iterations.
Section~3 proves Theorem~\ref{thm:effective} and applies it to
\(\mathbb A\) and \(\Mi\times\Mi\) in Corollaries~\ref{cor:amoeba}
and~\ref{cor:miller-square}. Section~4 gives the example for the ordinary
Laver property (Theorem~\ref{thm:counter}), and Section~5 deals with
\(P_S\) (Theorem~\ref{thm:zap}). Section~6 constructs the strongly
meager set in the Laver model (Theorem~\ref{thm:dBC}).
In Section~7 we introduce the pattern evasion number \(\epat\), a
variant of the linear evasion number. We show that
\(\aleph_1=\covtE<\epat\), where \(\covtE\) is the covering number
for translates of sets in \(\EE\), suffices for
\((\EE,\MM)^*=\ctbl\) (Theorem~\ref{thm:em-criterion}). We then
prove the consistency of this inequality by updating probability
distributions on finite sets and iterating ultralaver forcing
(Theorem~\ref{thm:em}). We bound \(\covtE\) from above by the anti-localization cardinal
\(\daLc\) for a suitable sequence \(\bar q\).

\section{Preliminaries}

On \(2^\omega\), addition is coordinatewise modulo \(2\), and \(\Lb\)
denotes Haar probability measure. Write \(1_A\) for the indicator
function of \(A\), equal to \(1\) on \(A\) and \(0\) elsewhere.
The quantifiers \(\forall^\infty n\) and \(\exists^\infty n\) mean
\emph{for all but finitely many \(n\)} and \emph{for infinitely many
\(n\)}, respectively. For \(s\in2^{<\omega}\) and
\(\sigma=(\sigma_n)_{n\in\omega}\in(2^{<\omega})^\omega\), put
\[
 [s]=\{x\in 2^\omega:s\subseteq x\},\qquad
 [\sigma]_\infty=\bigcap_m\bigcup_{n\ge m}[\sigma_n].
\]
We use the following characterization of \emph{strong measure zero}.
\begin{equation}\label{eq:sn}
 X\in\SN\quad\text{iff}\quad
 \forall d\in\omega^\omega\ \exists\sigma\
 \bigl(\forall n\ |\sigma_n|=d(n)\ \land\ X\subseteq[\sigma]_\infty\bigr).
\end{equation}
Let \(\NN,\MM,\EE\) be the ideals of null sets, meager sets, and
subsets of \(F_\sigma\) null sets, respectively. Let \(\SM\) be the class of \emph{strongly meager sets}.
\[
 \SM=\{X:\forall N\in\NN\ (X+N\ne 2^\omega)\},\qquad
 (\EE,\MM)^*=\{X:\forall E\in\EE\ (X+E\in\MM)\}.
\]
The \emph{Borel conjecture} \(\BC\) asserts \(\SN=\ctbl\) and
the \emph{dual Borel conjecture} \(\dBC\) asserts \(\SM=\ctbl\).

Write \(V\) for the ground model. We use the convention that smaller
conditions are stronger. Write \(P\res p=\{q\in P:q\leq p\}\) for the
forcing below \(p\) in \(P\).
Write \(\leq^*\) for \emph{eventual domination} and \(\subseteq^*\) for
\emph{almost inclusion}. Reinterpret Borel codes in extensions.

\subsection{Forcing notions}\label{sec:forcing-definitions}

For a tree \(T\subseteq A^{<\omega}\) put
\[
 [T]=\{x\in A^\omega:\forall n\ x\res n\in T\},\qquad
 \operatorname{succ}_T(s)=\{a\in A:s^\frown a\in T\}.
\]
A \emph{splitting node} \(s\) has \(|\operatorname{succ}_T(s)|>1\).
Write \(\operatorname{Split}(T)\) for these nodes and \(\stem(T)\)
for the \emph{stem}, the first splitting node when it exists. Write \(T_s\) for the nodes
of \(T\) comparable with \(s\), and \(T_S=\bigcup_{s\in S\cap T}T_s\).
A \emph{pure extension} of a Laver, Miller, or ultralaver tree
preserves the stem.

\begin{definition}\label{def:laver-miller}
\emph{Laver forcing} \(\LL\) consists of nonempty trees \(T\subseteq
\omega^{<\omega}\) with a stem, with \(|\operatorname{succ}_T(s)|=\aleph_0\)
for all \(s\in T\) extending the stem. \emph{Miller forcing} \(\Mi\)
consists of nonempty trees \(T\subseteq\omega^{<\omega}\) such that
\[
 |\operatorname{succ}_T(s)|\in\{1,\aleph_0\}\quad(s\in T),\qquad
 \forall s\in T\ \exists t\in\operatorname{Split}(T)\quad s\subseteq t .
\]
Both orders are inclusion. The \emph{Miller square} \(\Mi\times\Mi\)
has the coordinatewise order. An \emph{increasing Laver real} uses
the isomorphic presentation on strictly increasing sequences,
via \(s\mapsto(\sum_{j\leq i}(s(j)+1)-1)_{i<|s|}\). See \cite[Section 2.3]{woh}\cite[Section 1]{spinas}.
\end{definition}

\begin{definition}\label{def:mathias}
\emph{Mathias forcing} \(\Ma\) consists of pairs \((a,A)\) with
\(a\in[\omega]^{<\omega}\), \(A\in[\omega]^\omega\), and \(a<A\),
where \(a<A\) means that every element of \(a\) precedes every
element of \(A\). The order is given by
\[
 (b,B)\leq(a,A)\quad\text{iff}\quad
 a\subseteq b,\quad b\setminus a\subseteq A,\quad B\subseteq A.
\]
We write \([a,A]=\{a\cup v:v\in[A]^\omega\}\) for the set of reals
associated with \((a,A)\). See \cite[Chapter 24]{halb}.
\end{definition}

\begin{definition}\label{def:sacks-amoeba}
A \emph{Sacks tree} is a nonempty \(T\subseteq2^{<\omega}\) with a splitting
extension of each node. Enumerate \(\operatorname{Split}(T)\) as
\((s_T(i))_i\), first by the number of proper splitting predecessors,
then lexicographically. A Sacks tree is \emph{increasing} when
\((|s_T(i)|)_i\) is strictly increasing. \emph{Increasing Sacks amoeba forcing} \(\mathbb A\) consists of \((T,k)\) with \(T\) increasing Sacks tree
and \(k\in\omega\). Its order and fusion orders are
\[
 \begin{aligned}
 (U,j)\leq(T,k)&\quad\text{iff}\quad
 U\subseteq T,\quad k\leq j,\quad
                       s_U\res(k+1)=s_T\res(k+1),\\
 (U,j)\leq^m(T,k)&\quad\text{iff}\quad
 U\subseteq T,\quad j=k,\quad
                       s_U\res(k+m+1)=s_T\res(k+m+1).
 \end{aligned}
\]
See \cite[Definitions 2.1 and 3.1]{sw}.
\end{definition}

\begin{definition}\label{def:zapletal}
Let \(\Omega\) be the club of countable \(\alpha>\omega\) closed
under ordinal exponentiation. For \(\alpha\in\Omega\) put
\[
 \begin{aligned}
 \mathcal F_\alpha&=\{f:\alpha\to\alpha:
    f\text{ is continuous and strictly increasing}\},\\
 H_a^\alpha&=\{f\in\mathcal F_\alpha:|\ran(f)\cap a|=\aleph_0\}.
 \end{aligned}
\]
The sets \(H_a^\alpha\) for \(a\subseteq\alpha\) of order type
\(\omega\) generate the \(\sigma\)-ideal \(J_\alpha\).
Zapletal's \emph{club-shooting forcing} \(P_S\) consists of Borel
\(J_\alpha\)-positive \(B\subseteq\mathcal F_\alpha\), with
\(\alpha=\alpha(B)\in\Omega\). Its order is
\[
 B'\leq B\quad\text{iff}\quad
 \alpha(B')\geq\alpha(B)\ \land\ \forall f\in B'\
                           f\res\alpha(B)\in B.
\]
See \cite[Section 4.2]{zapletal}.
\end{definition}

\begin{definition}\label{def:ultralaver}
Let \(H\) be countably infinite and
\(\bar D=(D_s)_{s\in H^{<\omega}}\) a system of nonprincipal ultrafilters
on \(H\). An ultrafilter is nonprincipal if it contains no finite set.
\emph{Ultralaver forcing} \(\mathbb L_{\bar D}\) consists of
nonempty trees \(T\subseteq H^{<\omega}\) with a stem and
\[
 \operatorname{succ}_T(s)\in D_s
              \quad(s\in T,\ \stem(T)\subseteq s).
\]
The order is inclusion. Same-stem intersections give
\(\sigma\)-centeredness \cite[Definition 1.1 and Lemma 1.2]{gksw}.
\end{definition}

\subsection{Iteration and preservation}

A \emph{slalom} is a sequence \((S_n)_{n\in\omega}\) of finite sets. It has \emph{width} \(w\)
when \(|S_n|\leq w(n)\) for every \(n\).
The \emph{Laver property} requires, for a sequence \((B_n)_{n\in\omega}\in V\) of finite sets and
\(p\Vdash\dot u\in\prod_n B_n\),
\[
 \exists q\leq p\ \exists (S_n)_n\in V\quad
 S_n\subseteq B_n,\qquad |S_n|\leq 2^n,\qquad
 q\Vdash\forall n\ \dot u(n)\in S_n .
\]
Equivalently one can use any positive width tending to infinity.

All iterations have countable support, with iterands computed in
the current model. Given a generic filter \(G\) for an iteration, write
\(G_\alpha\) for the induced generic filter for the initial segment of
length \(\alpha\) and \(V_\alpha=V[G_\alpha]\) for the corresponding model.
We use preservation of the Laver property for proper iterands
\cite[Proposition 2.14]{woh}. Under \(\CH\),
the iteration of \(\omega_2\) proper iterands of size at most
\(\aleph_1\) preserves \(\CH\) at intermediate stages and is
\(\aleph_2\)-cc \cite[Section 20]{halb}\cite[Section 2.6]{woh}.
For \(X\in[2^\omega]^{\aleph_1}\) in the final model, the
antichains deciding an enumeration of \(X\) use only boundedly
many coordinates, so \(X\) occurs at an earlier stage.

For a forcing \(P\) with the Laver property and a ground-model
\(X\subseteq 2^\omega\) with \(X\notin\SN\), we have
\(P\Vdash\check X\notin\SN\) \cite[Lemma 2.20, p.~164]{woh}.

For an increasing Laver real \(\ell\) and uncountable \(X\in V\),
Laver's destruction lemma gives
\begin{equation}\label{eq:laver-cover}
 V[\ell]\models
 \neg\exists\sigma\
 \bigl(\forall n\ |\sigma_n|=\ell(n)\ \land\ X\subseteq[\sigma]_\infty\bigr)
 \qquad\text{\cite[Lemma 2.15]{woh}.}
\end{equation}

\section{Effective Axiom A and strong measure zero}

Wohofsky asked whether a forcing with the Laver property can add a
dominating real while preserving an uncountable strong measure zero
set \cite[Question 2.18]{woh}. We rule out such a forcing when it
satisfies effective Axiom~A and has the Laver property for the same
fusion orders. The criterion gives \(\BC\) for the increasing Sacks
amoeba and Miller square iterations, answering the question about
the amoeba model \cite[Question 2.41]{woh}.

\begin{definition}\label{def:effective}
Fix a real parameter \(z\) and a recursive \emph{strongly normal} theory
\(T\), so \(H(\theta)\models T\) for all sufficiently large regular
\(\theta\). A \emph{candidate} is a countable transitive model \(M\)
of \(T\) containing \(z\). \emph{Effective Axiom~A}
\cite[Definition 2.8]{kellner} requires
\[
 P,\leq\ \in\Sigma^1_1(z),\qquad
 \{(n,q,p)\in\omega\times P\times P:q\leq_n p\},\ \epd\ \in\Sigma^1_2(z).
\]
In \(V\) and each candidate, \(\leq\) is a partial order and
\(\epd((b_i)_i,q)\) certifies that \(\{b_i:i\in\omega\}\)
is predense below \(q\). In \(V\) the fusion condition is
\[
 \forall (p_n)_n\text{ with }p_{n+1}\leq_n p_n\ (n\in\omega)
 \quad\exists q\in P\ \forall n\ q\leq p_n .
\]
In each candidate, for every dense \(D\), \(p\in P\), and \(n\in\omega\),
\[
 \exists q\leq_n p\ \exists (b_i)_i\in D^\omega\quad
                       \epd((b_i)_i,q).
\]
\end{definition}

The \emph{Laver property for the fusion relations}
\cite[Definition 5.3]{bjs} requires \(K\in(\omega\setminus\{0\})^\omega\)
such that, given \(p\Vdash\dot a\in E\) for a finite set \(E\)
and \(n\in\omega\), there are
\begin{equation}\label{eq:fl}
 q\leq_n p,\qquad F\subseteq E,\qquad |F|\leq K(n),\qquad
 q\Vdash\dot a\in F.
\end{equation}
Fusion and blocking give the ordinary Laver property from
\eqref{eq:fl}.

\begin{theorem}\label{thm:effective}
Suppose \(P\) satisfies effective Axiom~A and \eqref{eq:fl} for
the witnessing fusion relations. If \(P\) adds a dominating real,
then \(P\Vdash\check X\notin\SN\) for every uncountable
\(X\subseteq 2^\omega\) in \(V\).
\end{theorem}

\begin{proof}
Fix witnesses \(z,T,(\leq_n)_n,\epd\) to effective Axiom~A, with \(K\)
witnessing \eqref{eq:fl} for these fusion relations. Let \(\dot G\) be the
canonical name for the \(P\)-generic filter.
By \cite[Lemma 2.9 and Section 2.4]{kellner}, effective Axiom~A makes
\(P\) transitive nep and hence proper. In particular, for every candidate
\(M\), writing \(P^M\) for the interpretation of \(P\) in \(M\), every
\(r\in P^M\) has an \(M\)-generic extension \(q\leq r\) forcing that
\(\dot G\cap P^M\) is \(P^M\)-generic over \(M\).

Suppose \(p_0\Vdash\check X\in\SN\). Choose names \(\dot d,\dot\sigma\)
with \(\dot d\) dominating and
\(p_0\Vdash\forall n\ |\dot\sigma_n|=\dot d(n)\ \land\
\check X\subseteq[\dot\sigma]_\infty\).
Fix a sufficiently large regular cardinal \(\theta\) and a countable
\(N\prec H(\theta)\) containing \(P,p_0,\dot\sigma\). In \(N\), choose a
sequence of maximal antichains of \(P\res p_0\) deciding the respective
\(\dot\sigma_n\). Take an \(N\)-generic \(p\leq p_0\) and enumerate the
intersections of these antichains with \(N\):
\[
 A_n=\{a_{n,i}:i\in\omega\},\qquad
 a_{n,i}\Vdash\dot\sigma_n=u_{n,i},\qquad
 A_n\text{ predense below }p .
\]
Let \(t\) be a real coding the array \((a_{n,i},u_{n,i})_{n,i\in\omega}\).
Use these countable names and \(\dot d(n)=|\dot\sigma_n|\) below \(p\).
For any forcing extension \(W\) of \(V\), let \(P^W\) be the
interpretation of \(P\) in \(W\) using \(z\). Predensity and the antichain
property transfer to \(W\) by Shoenfield absoluteness. So does
\(p\Vdash x\in[\dot\sigma]_\infty\), for each \(x\in X\), since it says
\begin{equation}\label{eq:each-x}
 \forall r\in P\res p\ \forall m\ \exists n\ge m\ \exists i\
                  (r\parallel a_{n,i}\ \land\ u_{n,i}\subseteq x).
\end{equation}
Here \(r\parallel a\) denotes compatibility.

\begin{claim}
For every candidate \(M\) containing \(z,p,t\),
\begin{equation}\label{eq:internal-dom}
 M\models \forall f\in\omega^\omega\
                    (p\Vdash_{P^M}\check f\leq^*\dot d).
\end{equation}
\end{claim}

\begin{proof}
Fix such a candidate \(M\). By analytic absoluteness,
\(M\) also sees the \(A_n\) as predense below \(p\).
If \eqref{eq:internal-dom} fails, choose \(f\in M\cap\omega^\omega\)
and \(r\in P^M\res p\) forcing
\(f\not\leq^*\dot d\) in \(M\). Take an \(M\)-generic \(q\leq r\) and a
\(V\)-generic filter \(G\subseteq P\) containing \(q\). With \(H=G\cap P^M\),
\[
 A_n\cap H=A_n\cap G\text{, so } \dot d[H]=\dot d[G].
\]
The arithmetic failure of domination in \(M[H]\) would then hold
in \(V[G]\), a contradiction.
\end{proof}

\begin{claim}\label{cl:dom-extension}
In every forcing extension \(W\) of \(V\),
\(p\Vdash_{P^W}\check f\leq^*\dot d\) for each \(f\in W\cap\omega^\omega\).
\end{claim}

\begin{proof}
The assertion \eqref{eq:internal-dom} for all candidates containing
\(z,p,t\) is \(\Pi^1_2\) because a counterexample codes a well-founded
countable model and its satisfaction relation. By Shoenfield absoluteness,
it holds in \(W\). The joint assertion of the claim is
\[
 \forall f\ \forall r\in P^W\res p\ \exists s\leq r\ \exists m\
 \forall n\geq m\
 \forall i\in\{j:|u_{n,j}|<f(n)\}\quad s\perp a_{n,i}.
\]
If the assertion fails in \(W\), it fails in \(H(\chi)^W\) for a
sufficiently large regular cardinal \(\chi\) in \(W\). This failure
reflects to the collapse of a countable elementary submodel containing
\(z,p,t\), contradicting \eqref{eq:internal-dom} in \(W\).
\end{proof}

In \(V\) put \(p_\varnothing=p\). At each \(s\in\omega^{<\omega}\) of length \(n\)
apply \eqref{eq:fl} for every \(j\in\omega\), obtaining
\[
 \begin{gathered}
 p_{s^\frown j}\leq_n p_s,\qquad
 F_{s^\frown j}\subseteq2^j,\qquad |F_{s^\frown j}|\leq K(n),\\
 p_{s^\frown j}\Vdash(\dot\sigma_n{}^\frown0^\omega)\res j
                    \in F_{s^\frown j}.
 \end{gathered}
\]
If the first \(j\) bits of \(u_{n,i}{}^\frown0^\omega\) lie outside
\(F_{s^\frown j}\), then a common extension of \(a_{n,i}\) and
\(p_{s^\frown j}\) would force that the same prefix of
\(\dot\sigma_n{}^\frown0^\omega\) lies both inside and outside
\(F_{s^\frown j}\). Thus
\begin{equation}\label{eq:prefix-incompatibility}
 \forall i\in\omega\quad
 \bigl((u_{n,i}{}^\frown0^\omega)\res j\notin F_{s^\frown j}
        \ \Longrightarrow\ p_{s^\frown j}\perp a_{n,i}\bigr).
\end{equation}
For fixed \(s,j\), this is \(\Pi^1_1\), since the existence of a common
extension in \(P\) is \(\Sigma^1_1\). Fusion yields the \(\Pi^1_2\) assertion
\[
 \forall h\in\omega^\omega\ \exists r\in P\ \forall n\
           r\leq p_{h\res n}.
\]
By Shoenfield absoluteness, \eqref{eq:prefix-incompatibility} and the fusion
assertion hold in every forcing extension of \(V\).

Fix an increasing Laver real \(\ell\) over \(V\).
For \(f\in\omega^\omega\cap V[\ell]\), take an interval partition
\(\omega=\bigsqcup_n I_n\) with \(|I_n|=K(n)\) and put
\[
 h(n)=\max_{i\in I_n}f(i).
\]
By the fusion assertion in \(V[\ell]\), choose
\(r\in P^{V[\ell]}\) with \(r\leq p_{h\res n}\) for all \(n\).

Since $h \in V[\ell]$ and $r \le p$, we have
\begin{equation}\label{eq:branch-dom}
	r\Vdash_{P^{V[\ell]}}\check h\leq^*\dot d.
\end{equation}

\begin{claim}\label{cl:branch-cover}
\[
 r\Vdash_{P^{V[\ell]}}\ \check X\subseteq
             \limsup_n\bigcup_{s\in F_{h\res(n+1)}}[s].
\]
The inclusion also holds in \(V[\ell]\).
\end{claim}

\begin{proof}
For each \(n\), put \(s=h\res n\) and \(j=h(n)\). The node
\(s^\frown j=h\res(n+1)\) is a finite sequence of natural numbers, so
its condition \(p_{s^\frown j}\) and its set of words \(F_{s^\frown j}\)
were chosen in \(V\). By \eqref{eq:prefix-incompatibility} and
\(r\leq p_{s^\frown j}\), \(r\) is incompatible with \(a_{n,i}\) in
\(P^{V[\ell]}\) whenever
\((u_{n,i}{}^\frown0^\omega)\res j\notin F_{s^\frown j}\).
The antichain \(A_n\) is predense below \(p\) in \(P^{V[\ell]}\), so any
generic filter containing \(r\leq p\) meets \(A_n\). Its member
\(a_{n,i}\) gives \(\dot\sigma_n\) the value \(u_{n,i}\), whose first
\(j\) bits after padding with zeros must therefore lie in
\(F_{s^\frown j}\). This gives
\[
 r\Vdash_{P^{V[\ell]}}(\dot\sigma_n{}^\frown0^\omega)\res h(n)
                 \in F_{h\res(n+1)}.
\]
Let \(G\subseteq P^{V[\ell]}\) be generic over \(V[\ell]\) with \(r\in G\),
and write \(\sigma=\dot\sigma[G]\) and \(d=\dot d[G]\). For each \(x\in X\),
\eqref{eq:each-x} gives infinitely many \(n\) with \(\sigma_n\subseteq x\).
By (\ref{eq:branch-dom}), \(h(n)\leq d(n)=|\sigma_n|\) for all
sufficiently large \(n\). For every \(n\) satisfying both properties,
\[
 x\res h(n)=\sigma_n\res h(n)
   =(\sigma_n{}^\frown0^\omega)\res h(n)\in F_{h\res(n+1)}.
\]
Thus \(x\) belongs to the union of cylinders for infinitely many \(n\),
which proves the forced inclusion.

It also holds in $V[\ell]$ using Borel absoluteness.
\end{proof}

\begin{claim}
\(V[\ell]\models X\in\SN\).
\end{claim}

\begin{proof}
Work in \(V[\ell]\). Since \(|F_{h\res(n+1)}|\leq K(n)=|I_n|\), choose an
injection \(e_n:F_{h\res(n+1)}\to I_n\) for each \(n\). For each
\(s\in F_{h\res(n+1)}\), put \(\tau_i=s\res f(i)\) at position
\(i=e_n(s)\). The inequality \(f(i)\leq h(n)=|s|\) ensures that
\(|\tau_i|=f(i)\). Put \(\tau_i=0^{f(i)}\) at every unassigned position.

By Claim~\ref{cl:branch-cover}, each \(x\in X\) extends a word
\(s\in F_{h\res(n+1)}\) for infinitely many \(n\). For each such \(n\),
\(x\) extends \(\tau_{e_n(s)}\). These positions lie in disjoint blocks
\(I_n\), so \(x\in[\tau]_\infty\). Since \(f\in\omega^\omega\cap V[\ell]\)
was arbitrary, \eqref{eq:sn} gives \(X\in\SN\) in \(V[\ell]\).
\end{proof}

Taking the length function to be \(\ell\) in \eqref{eq:sn} now
contradicts \eqref{eq:laver-cover}.
\end{proof}

\subsection{Increasing Sacks amoeba and the Miller square}

\begin{lemma}\label{lem:amoeba-antichains}
\cite[Lemma 3.2]{sw}
Let \(p\in\mathbb A\) and \(m\in\omega\). For every sequence
\((A_h)_{h\in\omega}\) of maximal antichains in \(\mathbb A\), there are
\(q\leq^m p\) and countable sets \(B_h\subseteq A_h\) such that each
\(B_h\) is predense below \(q\).
\end{lemma}

\begin{lemma}\label{lem:amoeba-purely-open}
\cite[BlackBox 3.5]{sw}
Let \(p\in\mathbb A\) and let \(\mathcal U\subseteq\mathbb A\) be
purely open below \(p\), meaning that whenever \(v\leq p\) belongs to
\(\mathcal U\), every \(u\leq^0 v\) belongs to \(\mathcal U\).
Then there exists \(p'\leq^0 p\) such that for every \(v\leq p'\),
\[
 (\exists u\in\mathcal U\ \ u\leq^0 v)\ \Longrightarrow\ v\in\mathcal U.
\]
\end{lemma}

For \(v=(V,j)\), write
\[
 \ell(v)=|s_V(j)|,\qquad S(v)=V\cap 2^{\ell(v)+1}
\]
for the height of the last designated split and the level immediately
above it. If \(v\leq q=(Q,k)\), then \(V\subseteq Q_{S(v)}\).
Starting with \(v\in\mathcal U\), the next lemma gives a condition
\((W,j)\in\mathcal U\) with the same designated splits that contains
every branch of \(Q\) through \(S(v)\).

\begin{lemma}\label{lem:amoeba-purely-open-fusion}
Let \(p=(T,k)\in\mathbb A\), \(m\in\omega\), and
\(\mathcal U\subseteq\mathbb A\). There is a \(q=(Q,k)\leq^m p\)
such that whenever \(v=(V,j)\in\mathcal U\) satisfies \(v\leq q\)
and \(\ell(v)\geq |s_Q(k+m)|\), some \((W,j)\in\mathcal U\) satisfies
\[
 v\leq^0(W,j)\leq p,\qquad V\subseteq Q_{S(v)}\subseteq W.
\]
\end{lemma}

\begin{proof}
Put \(N=k+m\) and \(P_N=T\). For \(n\geq N\) we construct
\[
 (P_{n+1},k)\leq^{n-k}(P_n,k).
\]
Given \(P_n\), put
\[
 \ell_n=|s_{P_n}(n)|,\qquad L=P_n\cap 2^{\ell_n+1},\qquad
 \mathcal P(L)=\{S_i:i<r\}.
\]
Start with \(H_0=P_n\). For \(i<r\) let
\[
 \mathcal W_i=\{(W,j)\in\mathcal U:(W,j)\leq(H_i,k),\
 |s_W(j)|=\ell_n,\ W\cap 2^{\ell_n+1}=S_i\}.
\]
If \(\mathcal W_i=\varnothing\), let \(H_{i+1}=H_i\). Otherwise
choose \((W_i,j_i)\in\mathcal W_i\) and put
\[
 C=W_i\cup\bigcup_{t\in L\setminus S_i}(H_i)_t.
\]
Then \(C\) is a perfect tree satisfying
\[
 C\subseteq H_i,\qquad C\cap 2^{\ell_n+1}=L,\qquad C_{S_i}=W_i.
\]

Enumerate \(2^{<\omega}\) as \((\sigma_a)_{a\in\omega}\) by length
and lexicographically within each level. For \(a\leq n\), let
\(t_{\sigma_a}=s_{P_n}(a)\). For \(a>n\), write
\(\sigma_a=\tau{}^\frown b\) and choose successively
\[
 t_{\sigma_a}\in\operatorname{Split}(C),\qquad
 t_\tau{}^\frown b\subseteq t_{\sigma_a},\qquad
 |t_{\sigma_a}|>|t_{\sigma_{a-1}}|.
\]
This is possible since \(C\) agrees with \(P_n\) through level
\(\ell_n+1\) and is perfect. Put
\[
 H_{i+1}=\{u:\exists a\in\omega\ u\subseteq t_{\sigma_a}\}.
\]
Then \(s_{H_{i+1}}(a)=t_{\sigma_a}\), so \(H_{i+1}\) is an increasing
Sacks tree with
\[
 H_{i+1}\subseteq C,\qquad H_{i+1}\cap 2^{\ell_n+1}=L,\qquad
 (H_{i+1})_{S_i}\subseteq W_i.
\]
Setting \(P_{n+1}=H_r\) gives
\(s_{P_{n+1}}\res(n+1)=s_{P_n}\res(n+1)\).

Fusion gives
\[
 Q=\bigcap_{n\geq N}P_n,\qquad
 s_Q\res(n+1)=s_{P_n}\res(n+1)\quad(n\geq N),\qquad
 q=(Q,k)\leq^m p.
\]
Suppose \(v=(V,j)\in\mathcal U\) satisfies the hypotheses and put
\(\ell=\ell(v)\), \(S=S(v)\). Since \(s_V(j)\in\operatorname{Split}(Q)\)
and \(\ell\geq|s_Q(N)|\), for some \(n\geq N\) we have
\[
 s_V(j)=s_Q(n)=s_{P_n}(n),\qquad \ell=\ell_n.
\]
Take \(i<r\) with \(S_i=S\) at stage \(n\). Then \(v\leq q\leq(H_i,k)\),
so \(v\in\mathcal W_i\). For the chosen \((W_i,j_i)\) we have
\[
 \begin{gathered}
 V\subseteq Q_S\subseteq(P_{n+1})_{S_i}\subseteq(H_{i+1})_{S_i}\subseteq W_i,\\
 W_i\cap 2^{\leq\ell+1}=V\cap 2^{\leq\ell+1}
 =\{t:\exists s\in S\ t\subseteq s\}.
 \end{gathered}
\]
Thus \(j_i=j\), \(s_{W_i}\res(j+1)=s_V\res(j+1)\), and
\[
 v\leq^0(W_i,j)\leq(H_i,k)\leq p.
\]
\end{proof}

To see the connection with Lemma~\ref{lem:amoeba-purely-open}, let
\(v=(V,j)\leq q\) with \(\ell(v)\geq|s_Q(k+m)|\) and suppose that
\(u=(U,j)\leq^0 v\) belongs to \(\mathcal U\). Pure extensions preserve
the first \(j+1\) splits, so
\[
 \ell(u)=\ell(v),\qquad S(u)\subseteq S(v),\qquad
 |S(u)|=j+2=|S(v)|.
\]
Hence \(S(u)=S(v)\). Applying Lemma~\ref{lem:amoeba-purely-open-fusion}
to \(u\) gives \((W,j)\in\mathcal U\) with
\[
 V\subseteq Q_{S(v)}=Q_{S(u)}\subseteq W,\qquad
 s_V\res(j+1)=s_U\res(j+1)=s_W\res(j+1).
\]
Thus \(v\leq^0(W,j)\leq p\), so \(v\in\mathcal U\) if \(\mathcal U\)
is purely open below \(p\). For \(m=0\) the height requirement holds
automatically, giving Lemma~\ref{lem:amoeba-purely-open}.

\begin{corollary}\label{cor:amoeba}
Under \(\CH\), the \(\omega_2\)-stage iteration of \(\mathbb A\)
forces \(\BC\).
\end{corollary}

\begin{proof}
For \(\mathbb A\), use the fusion relations of
Definition~\ref{def:sacks-amoeba}. Code trees by their characteristic
functions on \(2^{<\omega}\). Since the Sacks tree condition and the
graph of \(s_T\) are arithmetical in \(T\), so are \(\mathbb A\),
its order, and \(\{(m,q,p):q\leq^m p\}\). Thus all three are \(\Delta^1_1\).
In a fusion sequence \((T_n,k)_n\), each initial segment of the
splitting enumeration stabilizes, so \((\bigcap_n T_n,k)\) is a lower bound.

For \(q=(Q,k)\in\mathbb A\) and \((b_i)_i\in\mathbb A^\omega\), define
\(\epd((b_i)_i,q)\) to hold iff for every \(r=(R,d)\leq q\),
there are \(i,j,\ell\in\omega\) and a nonempty \(S\subseteq R\cap 2^{\ell+1}\)
such that, writing \(b_i=(B_i,h_i)\) and \(F=R_S\cap 2^{\leq\ell+1}\),
\[
 \begin{gathered}
 j\geq\max\{d,h_i\},\qquad R_S\subseteq B_i,\qquad
 \operatorname{Split}(F)=\{s_F(0),\ldots,s_F(j)\},\\
 |s_F(0)|<\cdots<|s_F(j)|=\ell,\qquad
 s_F\res(d+1)=s_R\res(d+1),\qquad
 s_F\res(h_i+1)=s_{B_i}\res(h_i+1).
 \end{gathered}
\]
Here \(s_F\) enumerates the splitting nodes of the finite tree \(F\)
as in Definition~\ref{def:sacks-amoeba}. We also require that every
leaf of \(F\) come after \(s_F(j)\) when nodes are ordered first by
the number of proper splitting predecessors and then lexicographically.
This ensures that future splits above the leaves follow the listed
splits. All these tests are arithmetical in the trees and a finite code
for \(S\), so \(\epd\in\Pi^1_1\).

\begin{claim}
If \(\epd((b_i)_i,q)\), then \(\{b_i:i\in\omega\}\) is predense below \(q\).
\end{claim}

\begin{proof}
Fix \(r=(R,d)\leq q\) and choose \(i,j,\ell,S\) as in the definition
of \(\epd\). Put \(F_0=F\) and \(t_j=s_F(j)\). For \(n\in\omega\),
let \(L_n\) be the set of leaves of \(F_n\) and put
\[
 \rho_n(u)=|\{v\in\operatorname{Split}(F_n):v\subsetneq u\}|,\qquad
 (\rho_n(u_n),u_n)=\min_{\mathrm{lex}}\{(\rho_n(u),u):u\in L_n\}.
\]
Since \(R_S\) is perfect, choose \(t_{j+n+1}\) and define \(F_{n+1}\) by
\[
 \begin{gathered}
 t_{j+n+1}\in\operatorname{Split}(R_S),\qquad
 u_n\subseteq t_{j+n+1},\qquad |t_{j+n+1}|>|t_{j+n}|,\\
 F_{n+1}=F_n\cup
 \{v:\exists a\in 2\ (v\subseteq t_{j+n+1}{}^\frown a)\}.
 \end{gathered}
\]
Then \(L_{n+1}=(L_n\setminus\{u_n\})\cup
\{t_{j+n+1}{}^\frown a:a\in 2\}\).
The two new leaves have rank \(\rho_n(u_n)+1\), so the leaf condition
on \(F\) gives inductively
\[
 s_{F_{n+1}}=s_{F_n}{}^\frown\langle t_{j+n+1}\rangle.
\]
Since \(|\{n:\rho_n(u_n)=k\}|\leq 2^k\) for each \(k\),
we have \(\rho_n(u_n)\to\infty\) and hence
\(L_n\subseteq\{u_m:m\geq n\}\). Thus \(H=\bigcup_n F_n\) is an increasing
Sacks tree with \(s_H=s_F{}^\frown\langle t_{j+n+1}:n\in\omega\rangle\).
Since
\[
 H\subseteq R_S\subseteq R\cap B_i,\qquad
 s_H\res(d+1)=s_R\res(d+1),\qquad
 s_H\res(h_i+1)=s_{B_i}\res(h_i+1),
\]
and \(j\geq\max\{d,h_i\}\), we have \((H,j)\leq r,b_i\).
\end{proof}

\begin{claim}
For every dense \(D\subseteq\mathbb A\), \(p\in\mathbb A\), and
\(m\in\omega\), there exist \(q\leq^m p\) and \((b_i)_i\in D^\omega\)
such that \(\epd((b_i)_i,q)\).
\end{claim}

\begin{proof}
Fix a dense set \(D\subseteq\mathbb A\), \(p=(T,k)\), and \(m\in\omega\).
Choose a maximal antichain \(A\subseteq D\). Applying
Lemma~\ref{lem:amoeba-antichains} to the constant sequence \((A)_h\),
obtain \(p_0\leq^m p\) and a countable set \(B=\{b_i:i\in\omega\}\subseteq A\)
predense below \(p_0\). Put
\[
 \mathcal U=\{v\in\mathbb A:\exists i\in\omega\ v\leq b_i\}.
\]
Apply Lemma~\ref{lem:amoeba-purely-open-fusion} to \(p_0\), \(m\),
and \(\mathcal U\) to obtain \(q=(Q,k)\leq^m p_0\).

Finally, given \(r=(R,d)\leq q\), choose \(r'=(R',j)\leq r,b_i\)
by predensity of \(B\) below \(p_0\). Increase \(j\) if necessary so
that \(\ell=|s_{R'}(j)|\geq |s_Q(k+m)|\), and put
\(S=R'\cap 2^{\ell+1}\). The finite tree \(F=R_S\cap 2^{\leq\ell+1}\)
is exactly the initial part of \(R'\) through level \(\ell+1\), so it
satisfies the splitting and leaf requirements above. Since
\(r'\in\mathcal U\) and \(S=S(r')\), Lemma~\ref{lem:amoeba-purely-open-fusion} gives
\((W,j)\in\mathcal U\) with \(r'\leq^0(W,j)\) and \(Q_S\subseteq W\).
Choose \(i'\) with \((W,j)\leq b_{i'}\). Then
\(R_S\subseteq Q_S\subseteq W\subseteq B_{i'}\), and \(F\) records
the first \(j+1\) splits of both \(R'\) and \(W\). Thus
\(i',j,\ell,S\) witness the requirements of \(\epd\) for \(r\).
\end{proof}

Finite localization has bound \(K(m)=3^m\)
\cite[BlackBox 3.13]{sw}.

The construction works in each candidate if we include the existence
of \(\mathcal P(\omega)\) in the theory so that maximal antichains
can be chosen internally. Thus \(\mathbb A\) satisfies effective
Axiom~A and \eqref{eq:fl}.

The forcing \(\mathbb A\) adds a dominating real
\cite[Section 1 and Lemma 3.22]{sw} and has size at most
\(\aleph_1\) under \(\CH\). For uncountable \(X\) in the final model, choose
\(\alpha<\omega_2\) and \(Y\in V_\alpha\) with \(Y\subseteq X\) and
\(|Y|=\aleph_1\).
Theorem~\ref{thm:effective} gives \(V_{\alpha+1}\models Y\notin\SN\).
The tail has the Laver property and preserves this failure
\cite[Lemma 2.20]{woh}. Hence \(X\notin\SN\).
\end{proof}

\begin{lemma}\label{lem:miller-rectangle-cover}
\cite[Corollary 2.3 and the following remark]{spinas}
Let \(D\subseteq\Mi\times\Mi\) be open dense and
\((P,Q)\in\Mi\times\Mi\). There is an extension \((P',Q')\leq(P,Q)\),
pure in each coordinate, and a sequence \(((U_i,V_i))_i\in D^\omega\)
such that
\[
 [P']\times[Q']\subseteq\bigcup_{i\in\omega}[U_i]\times[V_i].
\]
Moreover, \((P',Q')\) can be chosen so that for every
\((x,y)\in[P']\times[Q']\) there are \(n,m\in\omega\) with
\((P'_{x\res n},Q'_{y\res m})\in D\).
\end{lemma}

\begin{lemma}\label{lem:miller-pure-decision}
\cite[Main Lemma 4.2]{spinas}
Let \(\varphi=\bigvee_{i<k}\varphi_i\) be a finite disjunction in the
forcing language of \(\Mi\times\Mi\), and let \((P,Q)\in\Mi\times\Mi\)
force \(\varphi\).
There is an extension \((P',Q')\leq(P,Q)\), pure in each coordinate,
and indices \(i_0,i_1<k\) with the following property. Put
\(s=\stem(P')\) and \(t=\stem(Q')\). For every
\(a\in\operatorname{succ}_{P'}(s)\) and
\(b\in\operatorname{succ}_{Q'}(t)\),
\[
 \begin{aligned}
 a<b&\quad\Longrightarrow\quad
 (P'_{s^\frown a},Q'_{t^\frown b})\Vdash\varphi_{i_0},\\
 a>b&\quad\Longrightarrow\quad
 (P'_{s^\frown a},Q'_{t^\frown b})\Vdash\varphi_{i_1}.
 \end{aligned}
\]
\end{lemma}

\begin{corollary}\label{cor:miller-square}
Under \(\CH\), the \(\omega_2\)-stage iteration of \(\Mi\times\Mi\)
forces \(\BC\).
\end{corollary}

\begin{proof}
For \(\Mi\times\Mi\), the condition set and forcing order are arithmetical
by Definition~\ref{def:laver-miller}, since the Miller tree axioms and
tree inclusion quantify only over finite sequences and natural numbers.
For the fusion orders on \(\Mi\), we follow Spinas~\cite{spinas}.
Fix a recursive injective node code increasing on
proper extension. Let \(B_n(T)\) be the first \(n+1\) splitting nodes in code
order, and \(S_n(T,s)\) the first \(n+1\) elements of
\(\operatorname{succ}_T(s)\). Put
\[
 \begin{aligned}
 A_n(T)&=B_n(T)\cup
 \{\nu_T(s,a):s\in B_n(T),\ a\in S_n(T,s)\},\\
 T'\leq_n T&\quad\text{iff}\quad
 T'\subseteq T\ \land\ A_n(T)\subseteq\operatorname{Split}(T').
 \end{aligned}
\]
Here \(\nu_T(s,a)\) is the first splitting extension of \(s^\frown a\).
The relation \(\{(n,T',T):T'\leq_n T\}\) is arithmetical, since
\(B_n(T)\), \(S_n(T,s)\), and \(A_n(T)\) are defined arithmetically in \(T\).
Use the coordinatewise fusion orders on \(\Mi\times\Mi\).
Along \(T_{n+1}\leq_n T_n\), the sets \(A_n(T_n)\) increase.
Each retained node eventually enters \(B_n(T_n)\), by finiteness
of the smaller codes, and gains infinitely many protected successor
directions. The initial-segment closure of \(\bigcup_n A_n(T_n)\)
is a Miller lower bound.

Since the node code increases on extension and \(\nu_T(s,a)\) is the
first splitting extension of \(s^\frown a\), the set \(A_n(T)\) contains
all splitting predecessors of its members.
For each \(s\in A_n(T)\), form the tree
\[
 U_s=\bigcup\{T_{s^\frown a}:a\in\operatorname{succ}_T(s),\
                            \nu_T(s,a)\notin A_n(T)\}.
\]
This is a Miller tree with stem \(s\), since only finitely many successor
directions are omitted. Each branch of \(T\) belongs to the piece indexed
by its last splitting node in \(A_n(T)\), so
\[
 [T]=\bigsqcup_{s\in A_n(T)}[U_s],\qquad
 |A_n(T)|\leq(n+1)(n+2).
\]
If \(U'_s\) is a pure extension of \(U_s\) for each \(s\in A_n(T)\), then
\(T'=\bigcup_{s\in A_n(T)}U'_s\) is a Miller tree. Every node of \(T'\)
has a splitting extension in one of the pieces. Each node of \(A_n(T)\)
remains splitting in its own piece, and any splitting node outside
\(A_n(T)\) lies in a single piece above its stem, since all splitting
predecessors of the protected nodes belong to \(A_n(T)\). Hence
\(T'\leq_n T\) and \([T']=\bigcup_s[U'_s]\).

Define the certificate of predensity by
\[
 \epd(((U_i,V_i))_i,(Q,R))\quad\text{iff}\quad
 [Q]\times[R]\subseteq\bigcup_i[U_i]\times[V_i].
\]
This is \(\Pi^1_1\), since branch membership is arithmetical and the
inclusion quantifies universally over pairs of reals.

\begin{claim}
If \(\epd(((U_i,V_i))_i,(Q,R))\), then \(\{(U_i,V_i):i\in\omega\}\)
is predense below \((Q,R)\).
\end{claim}

\begin{proof}
Fix \((Q',R')\leq(Q,R)\).
Then the nonempty Polish space \([Q']\times[R']\) is the union of the
countably many relatively closed sets
\[
 ([Q']\cap[U_i])\times([R']\cap[V_i])\qquad(i\in\omega).
\]
By the Baire category theorem, one of these sets has nonempty relative
interior. Thus for some \(s\in Q'\), \(t\in R'\), and \(i\in\omega\),
\[
 [Q'_s]\times[R'_t]\subseteq[U_i]\times[V_i].
\]
Both restrictions are Miller trees, and since the trees are pruned,
the inclusion of their branch sets gives \(Q'_s\subseteq U_i\) and
\(R'_t\subseteq V_i\). Hence \((Q'_s,R'_t)\) is a common extension of
\((Q',R')\) and \((U_i,V_i)\), proving predensity below \((Q,R)\).
\end{proof}

\begin{claim}
For every dense \(D\subseteq\Mi\times\Mi\), \(p\in\Mi\times\Mi\), and
\(n\in\omega\), there are \(q\leq_n p\) and \((b_i)_i\in D^\omega\)
such that \(\epd((b_i)_i,q)\).
\end{claim}

\begin{proof}
First suppose that \(D\) is open dense, and write \(p=(T,W)\).
Decompose \(T\) and \(W\) into the pieces \(U_s\) for \(s\in A_n(T)\)
and \(V_t\) for \(t\in A_n(W)\), respectively, as above.
Enumerate \(A_n(T)\times A_n(W)\) without repetition as
\(((s_h,t_h))_{h<r}\) and put
\[
 U_s^0=U_s\quad(s\in A_n(T)),\qquad
 V_t^0=V_t\quad(t\in A_n(W)).
\]
At stage \(h<r\), apply Lemma~\ref{lem:miller-rectangle-cover} to
\(D\) and \((U_{s_h}^h,V_{t_h}^h)\). Choose an extension
\((X_h,Y_h)\leq(U_{s_h}^h,V_{t_h}^h)\), pure in each coordinate,
and a sequence \(((P_{h,i},W_{h,i}))_{i\in\omega}\in D^\omega\) with
\[
 [X_h]\times[Y_h]\subseteq
 \bigcup_{i\in\omega}[P_{h,i}]\times[W_{h,i}].
\]
For the next stage put
\[
 U_s^{h+1}=
 \begin{cases}
 X_h & (s=s_h),\\
 U_s^h & (s\ne s_h),
 \end{cases}
 \qquad
 V_t^{h+1}=
 \begin{cases}
 Y_h & (t=t_h),\\
 V_t^h & (t\ne t_h)
 \end{cases}.
\]
Purity gives, for \(h\leq k\leq r\),
\[
 \begin{aligned}
 U_s^k&\subseteq U_s^h,& \stem(U_s^k)&=\stem(U_s^h)=s,\\
 V_t^k&\subseteq V_t^h,& \stem(V_t^k)&=\stem(V_t^h)=t.
 \end{aligned}
\]
In particular, even if \(s_h\) or \(t_h\) occurs again, for \(h<k\leq r\)
we have
\[
 [U_{s_h}^k]\times[V_{t_h}^k]
 \subseteq [X_h]\times[Y_h]
 \subseteq\bigcup_{i\in\omega}[P_{h,i}]\times[W_{h,i}].
\]

Since \(U_s^r,V_t^r\) are pure extensions of \(U_s,V_t\), respectively,
reassembly gives
\[
 Q=\bigcup_{s\in A_n(T)}U_s^r,\qquad
 R=\bigcup_{t\in A_n(W)}V_t^r,\qquad q=(Q,R)\leq_n p.
\]
Enumerate the conditions \((P_{h,i},W_{h,i})\) for \(h<r,\ i\in\omega\)
as \(b_j=(P_j,W_j)\) for \(j\in\omega\). Then
\[
 \begin{aligned}
 [Q]\times[R]
 &=\bigcup_{h<r}[U_{s_h}^r]\times[V_{t_h}^r]\\
 &\subseteq\bigcup_{h<r}\bigcup_{i\in\omega}[P_{h,i}]\times[W_{h,i}]
 =\bigcup_{j\in\omega}[P_j]\times[W_j].
 \end{aligned}
\]
Thus \((b_i)_i\in D^\omega\) and \(\epd((b_i)_i,q)\).
For a general dense \(D\), apply this argument to its downward closure and
weaken each recorded condition to a member of \(D\). The covering
property is preserved.
\end{proof}

To prove \eqref{eq:fl}, fix a finite set \(E\), a condition
\(p=(T,W)\Vdash\dot a\in E\), and \(n\in\omega\). As above, write
\[
 A_n(T)\times A_n(W)=\{(s_h,t_h):h<r\},\qquad
 r=|A_n(T)|\cdot|A_n(W)|
\]
and put \(U_s^0=U_s\) and \(V_t^0=V_t\).
At stage \(h<r\), the current stems are \(s_h\) and \(t_h\).
Picking a fresh element alternately from the two successor sets gives
\[
 I_h\subseteq\operatorname{succ}_{U_{s_h}^h}(s_h),\qquad
 J_h\subseteq\operatorname{succ}_{V_{t_h}^h}(t_h),\qquad
 |I_h|=|J_h|=\aleph_0,\qquad I_h\cap J_h=\varnothing.
\]
Put
\[
 P_h=\bigcup_{a\in I_h}(U_{s_h}^h)_{s_h^\frown a},\qquad
 R_h=\bigcup_{b\in J_h}(V_{t_h}^h)_{t_h^\frown b}.
\]
These are pure extensions of \(U_{s_h}^h\) and \(V_{t_h}^h\),
respectively. Since \((P_h,R_h)\leq p\), we have
\[
 (P_h,R_h)\Vdash\bigvee_{e\in E}(\dot a=\check e).
\]
By Lemma~\ref{lem:miller-pure-decision} choose an extension
\((X_h,Y_h)\leq(P_h,R_h)\), pure in both coordinates, and
\(e_h^0,e_h^1\in E\) such that for every pair
\[
 (a,b)\in\operatorname{succ}_{X_h}(s_h)\times
          \operatorname{succ}_{Y_h}(t_h)\subseteq I_h\times J_h
\]
we have
\[
 \bigl((X_h)_{s_h^\frown a},(Y_h)_{t_h^\frown b}\bigr)
 \Vdash\dot a=
 \begin{cases}
 \check{e_h^0} & (a<b),\\
 \check{e_h^1} & (a>b)
 \end{cases}.
\]
The two cases exhaust all possibilities since \(I_h\cap J_h=\varnothing\).

Put \(F_h=\{e_h^0,e_h^1\}\). Given \((P,R)\leq(X_h,Y_h)\), take
\(x\in[P]\), \(y\in[R]\) and let \(a=x(|s_h|)\), \(b=y(|t_h|)\).
Then \(s_h^\frown a\subseteq x\) and \(t_h^\frown b\subseteq y\), so
\[
 (P_{s_h^\frown a},R_{t_h^\frown b})
 \leq (P,R),\ \bigl((X_h)_{s_h^\frown a},(Y_h)_{t_h^\frown b}\bigr).
\]
Thus these restrictions are predense below \((X_h,Y_h)\), giving
\[
 (X_h,Y_h)\Vdash\dot a\in F_h,\qquad |F_h|\leq 2.
\]

Set \(U_{s_h}^{h+1}=X_h\) and \(V_{t_h}^{h+1}=Y_h\), leaving all
other pieces unchanged. Subsequent refinements are pure, so for every
\(h<r\) we have
\[
 (U_{s_h}^r,V_{t_h}^r)\leq(X_h,Y_h),\qquad
 (U_{s_h}^r,V_{t_h}^r)\Vdash\dot a\in F_h.
\]
Put
\[
 Q=\bigcup_{s\in A_n(T)}U_s^r,\qquad
 R=\bigcup_{t\in A_n(W)}V_t^r,\qquad
 q=(Q,R),\qquad F=\bigcup_{h<r}F_h.
\]
Reassembly gives \(q\leq_n p\), and
\[
 [Q]\times[R]=\bigcup_{h<r}[U_{s_h}^r]\times[V_{t_h}^r].
\]
By the predensity criterion above,
\(\{(U_{s_h}^r,V_{t_h}^r):h<r\}\) is predense below \(q\).
Each member forces \(\dot a\in F\), so \(q\Vdash\dot a\in F\).
Moreover, \(F\subseteq E\) and
\[
 |F|\leq\sum_{h<r}|F_h|\leq 2r
 =2|A_n(T)|\cdot|A_n(W)|\leq 2(n+1)^2(n+2)^2.
\]
Thus \eqref{eq:fl} holds with \(K(n)=2(n+1)^2(n+2)^2\).

As in Corollary~\ref{cor:amoeba}, the construction works in every
candidate whose theory includes the existence of \(\mathcal P(\omega)\).
Thus \(\Mi\times\Mi\) satisfies effective Axiom~A and \eqref{eq:fl}.
It adds a dominating real \cite[Section 1 and Lemma 3.22]{sw} and has
size at most \(\aleph_1\) under \(\CH\). The iteration argument in the
proof of Corollary~\ref{cor:amoeba} now gives \(\BC\).
\end{proof}

\section{A proper forcing with the ordinary Laver property}

Theorem~\ref{thm:effective} raises the question whether a proper
forcing with the ordinary Laver property and a dominating real must
destroy all old uncountable strong measure zero sets. Over \(\CH\),
we answer the existence part of Wohofsky's Question~2.18 affirmatively
\cite{woh}.

We first add a dominating real by Mathias forcing. We choose Mathias
forcing because the parametrized Galvin--Prikry theorem lets us thin
the infinite part of a condition while refining the perfect sets used
to construct \(X\) in \(V\). In the Mathias extension, for each Borel
map \(F:2^\omega\to\prod_n B_n\) with \((B_n)_n\in V\) and each \(B_n\)
finite, a single slalom in \(V\) eventually captures every \(F(x)\)
with \(x\in X\).
For each name for a sequence of lengths, the second forcing \(\QQ_X\)
uses a fresh coordinate of its generic point to code a cover of \(X\),
with dense open requirements ensuring that each \(x\in X\) is covered
infinitely often. We do not aim for the full Laver property of \(\QQ_X\).
To obtain it for the iteration, we only need localization for sequences
of finite bounds from \(V\), precisely where the choice of \(X\) applies.

\begin{theorem}\label{thm:counter}
Assume \(\CH\). There exist \(X\subseteq 2^\omega\) of size \(\aleph_1\)
and a proper forcing \(\PP\) with the Laver property such that
\[
 X\in\SN,\qquad
 \PP\text{ adds a dominating real},\qquad \PP\Vdash\check X\in\SN.
\]
\end{theorem}

Mathias forcing \(\Ma\) from Definition~\ref{def:mathias} is proper
and has the Laver property \cite[Section 2.6]{woh}\cite[Chapter 24]{halb}.
Let \(G\subseteq\Ma\) be \(V\)-generic with Mathias real \(m\).
Thinning the infinite part \(A\) of a condition \((a,A)\) shows that
the increasing enumeration of \(m\) dominates over \(V\).

\begin{theorem}\label{thm:galvin-prikry}
\cite[Theorem 2.1]{miller-comb}
Let \(A\in[\omega]^\omega\), let \(K\subseteq 2^\omega\) be nonempty
perfect or a singleton, and let \(c:[A]^\omega\times K\to r\) be a Borel
coloring for some \(1\leq r<\omega\). Then there exist \(B\in[A]^\omega\)
and \(L\subseteq K\), with \(L\) nonempty perfect when \(K\) is perfect
and \(L=K\) when \(K\) is a singleton, such that \(c\) is constant on
\([B]^\omega\times L\).
\end{theorem}

This follows from the two-color version by identifying \([A]^\omega\)
with \([\omega]^\omega\) and a nonempty perfect \(K\) with \(2^\omega\),
and applying the theorem finitely many times. For a singleton \(K=\{x\}\),
apply the perfect-set case to the coloring \((v,y)\mapsto c(v,x)\) on
\([A]^\omega\times2^\omega\).

\begin{lemma}\label{lem:mathias}
Under \(V \models \CH\) there is \(X\subseteq 2^\omega\) of size \(\aleph_1\)
such that for each sequence \((B_n)_{n\in\omega}\in V\) of nonempty finite sets
and each Borel \(F:\omega\times 2^\omega\to\prod_n B_n\) in \(V\)
or in \(W=V[m]\), there is \(S\in V\) with
\[
 S(n)\subseteq B_n,\qquad |S(n)|\leq n+1,\qquad
 \forall j\ \forall x\in X\ \forall^\infty n\quad F(j,x)(n)\in S(n).
\]
\end{lemma}

\begin{proof}
\begin{claim}
Every Borel \(F:\omega\times2^\omega\to\prod_n B_n\) in \(W\)
has the form \(F(j,x)=H(m,j,x)\) for some Borel map
\[
 H:[\omega]^\omega\times\omega\times2^\omega\longrightarrow\prod_n B_n
\]
coded in \(V\).
\end{claim}

\begin{proof}
First fix \(z=\dot z^G\in 2^\omega\cap W\) and
\(p_0\in G\) forcing \(\dot z\in 2^\omega\).
In \(V\), choose for each \(k\) a maximal antichain \(A_k\) below
\(p_0\) deciding \(\dot z(k)\). Set
\[
 D=\bigl\{q\leq p_0:\forall k\in\omega\ \exists C\in[A_k]^{\leq\omega}
 \ (C\text{ is predense below }q)\bigr\}.
\]
Given \(p\leq p_0\), take a countable \(M\prec H_\theta\) containing
\(\Ma,p_0,p,(A_k)_k\) for sufficiently large regular \(\theta\).
By properness, choose an \(M\)-generic \(q\leq p\).
Then \(A_k\cap M\) is predense below \(q\) for every \(k\), since
extending \(A_k\) to a maximal antichain of \(\Ma\) in \(M\) adds
only conditions incompatible with \(p_0\).
Thus \(D\) is dense below \(p_0\).

Take \(q\in G\cap D\) and fix witnesses \((C_k)_k\) in \(V\).
By predensity and genericity, \(|G\cap C_k|=1\) for every \(k\).
For \(r=(a,A)\in\Ma^V\), write \([r]=[a,A]\). Then
\[
 r\in G\iff m\in[r].
\]
The forward implication is immediate. If \(m\in[r]\), then for each
\(s\in G\), the longer stem and the intersection of the two infinite
parts give a common extension of \(r,s\), since \(m\in[r]\cap[s]\).
Hence \(r\in G\) by genericity.

Define \(R:[\omega]^\omega\to2^\omega\) in \(V\) by
\[
 R(v)(k)=1\iff v\in\bigcup\{[r]:r\in C_k,\ r\Vdash\dot z(k)=1\}.
\]
Each \([r]\) is closed and each \(C_k\) is countable, so \(R\) is Borel.
The unique member of \(G\cap C_k\) decides \(\dot z(k)\), hence \(R(m)=z\).

In \(W\), the countably many fibers \(\{x:F(j,x)(n)=b\}\)
all lie in \(\mathbf{\Sigma}^0_\alpha\) for some \(1\leq\alpha<\omega_1\).
By properness, \(\omega_1^W=\omega_1^V\).
The standard recursive code in \(V\) for a universal
\(\mathbf{\Sigma}^0_\alpha\) set \(U\subseteq 2^\omega\times2^\omega\)
remains universal in \(W\). Choose \(z_{j,n,b}\in 2^\omega\) in \(W\) with
\[
 F(j,x)(n)=b\iff (z_{j,n,b},x)\in U.
\]
Using an enumeration of the triples in \(V\), encode
\((z_{j,n,b})_{j,n,b}\) by a single real \(z\).
Decoding \(R(v)\) for this \(z\) yields Borel maps \(R_{j,n,b}\)
coded in \(V\) with \(R_{j,n,b}(m)=z_{j,n,b}\).

Fix linear orders on the \(B_n\) in \(V\) and set
\[
 H(v,j,x)(n)=\min\{b\in B_n:(R_{j,n,b}(v),x)\in U\},
 \qquad \min\varnothing:=\min B_n.
\]
Thus \(H\) is Borel coded in \(V\), and \(H(m,j,x)=F(j,x)\) in \(W\).
\end{proof}

We now work in \(V\) and prove a uniform refinement statement.

\begin{claim}\label{cl:mathias-uniform}
Fix a Mathias condition \((a,A)\), a sequence \((B_n)_n\) as above,
a Borel map \(H:[\omega]^\omega\times\omega\times2^\omega\to\prod_n B_n\),
and a sequence \((K_i)_{i\in\omega}\) of nonempty perfect subsets of
\(2^\omega\) or singletons. There exist an infinite \(A'\subseteq A\),
a nonempty perfect set \(K_i'\subseteq K_i\) for each perfect \(K_i\)
(with \(K_i'=K_i\) for each singleton), and a slalom \(S\) with
\(S(n)\subseteq B_n\) and \(|S(n)|\leq n+1\) such that
\begin{equation}\label{eq:uniform}
 \forall i,j\ \forall^\infty n\ \forall v\in[a,A']\
       \forall x\in K_i'\quad H(v,j,x)(n)\in S(n).
\end{equation}
\end{claim}

\begin{proof}
Let \(I_k=[d_k,d_{k+1})\) for \(d_k=(k+1)^2 4^k-1\).
At the beginning of step \(k\), we have constructed the following data.
\begin{enumerate}
\item An increasing sequence \((c_\ell)_{\ell<k}\) of elements of \(A\).
\item Decreasing infinite sets \(A_0\supseteq\cdots\supseteq A_k\),
all contained in \(A\), with every element of \(A_k\) above all the
chosen \(c_\ell\).
\item For each \(i\), a nonempty family \(\mathcal L_{i,k}\) of at most
\(2^k\) pairwise disjoint nonempty perfect subsets of \(K_i\) if \(K_i\)
is perfect, and \(\mathcal L_{i,k}=\{K_i\}\) if \(K_i\) is a singleton.
\item The values \(S(n)\) for \(n<d_k\), with \(S(n)\subseteq B_n\)
and \(|S(n)|\leq n+1\).
\end{enumerate}
For \(k=0\), put \(A_0=A\) and \(\mathcal L_{i,0}=\{K_i\}\) for all
\(i\). Since \(d_0=0\), this initializes the construction.

\emph{Step \(k\).}
For each \(i,j\leq k\), each \(L\in\mathcal L_{i,k}\), and each
\(t\subseteq\{c_0,\dots,c_{k-1}\}\), consider the finite Borel coloring
\[
 (v,x)\in[A_k]^\omega\times L
 \longmapsto H(a\cup t\cup v,j,x)\res I_k .
\]
Starting with \(A_k\) and the pieces of the families \(\mathcal L_{i,k}\),
process these finitely many colorings in turn. At each application of
Theorem~\ref{thm:galvin-prikry}, thin the current infinite set and refine
the current subset of the piece indexed by \((i,L)\) so that the
coloring becomes constant on their product. Further refinements preserve
the homogeneity obtained in earlier applications. Denote the final
infinite subset of \(A_k\) by \(\widehat A_k\) and the final refinement of
each processed piece by \(L^*_{i,L}\). Thus for every \(i,j,L,t\) under
consideration, the corresponding coloring is constant on
\([\widehat A_k]^\omega\times L^*_{i,L}\).
For \(n\in I_k\) let \(S(n)\) collect the \(n\)-th components of
these constant colors.

Choose \(c_k=\min\widehat A_k\) and put
\(A_{k+1}=\widehat A_k\setminus\{c_k\}\).
For each \(i\leq k\), split each perfect refinement \(L^*_{i,L}\) into
two disjoint nonempty perfect subsets of diameter at most \(2^{-k-1}\).
These subsets form \(\mathcal L_{i,k+1}\), with singletons kept as
they are. Put \(\mathcal L_{i,k+1}=\mathcal L_{i,k}\) for \(i>k\).
Each old piece contributes at most two new pieces, giving
\(|\mathcal L_{i,k+1}|\leq2^{k+1}\). Since at most \(2^k\) pieces of
each family and \(2^k\) choices of \(t\) were considered, for \(n\in I_k\)
we have
\[
 |S(n)|\leq(k+1)^2\,2^k\,2^k\leq n+1.
\]
This completes the construction of the data for step \(k+1\), since
the new values of \(S(n)\) cover \(I_k=[d_k,d_{k+1})\).

Put \(A'=\{c_k:k\in\omega\}\) and
\[
 K_i'=\bigcap_{k\in\omega}\bigcup\mathcal L_{i,k}.
\]
The successive binary splittings and the diameter bounds ensure that
\(K_i'\) is nonempty perfect whenever \(K_i\) is perfect.
Fix \(i,j\) and \(k\geq\max\{i,j\}\). Every \(v\in[a,A']\)
has the form \(a\cup t\cup w\), where
\(t\subseteq\{c_0,\dots,c_{k-1}\}\) and \(w\in[\widehat A_k]^\omega\).
Each \(x\in K_i'\) belongs to a piece of \(\mathcal L_{i,k+1}\) and hence
to the final refinement \(L^*_{i,L}\) of some \(L\in\mathcal L_{i,k}\).
Hence \(H(v,j,x)\res I_k\) is one of the constant colors used to define
\(S\), proving \eqref{eq:uniform}.
\end{proof}

By relabeling the finite sets \(B_n\) using bijections in \(V\), we may
assume that \(B_n=\{0,\ldots,b_n-1\}\) for some positive integer \(b_n\).
Taking inverse images under the bijections gives a slalom for the
original map.
Under \(\CH\), fix an enumeration
\[
 \bigl\langle ((a_\alpha,A_\alpha),(B_n^\alpha)_{n\in\omega},H_\alpha)
            :\alpha<\omega_1\bigr\rangle
\]
of all triples consisting of a Mathias condition, a sequence of sets
of the above form, and a Borel map
\(H_\alpha:[\omega]^\omega\times\omega\times2^\omega\to\prod_n B_n^\alpha\).
We recursively construct nonempty countable families \(\mathcal K_\alpha\)
of nonempty perfect sets, pairwise distinct points \(x_\alpha\in2^\omega\),
infinite sets \(A'_\alpha\subseteq A_\alpha\), and slaloms \(S_\alpha\).
For every \(\beta<\alpha<\omega_1\), require
\begin{equation}\label{eq:mathias-recursion}
 \begin{gathered}
 \bigcup\mathcal K_\alpha\subseteq\bigcup\mathcal K_\beta,\\
 \forall K\in\mathcal K_\beta\ \forall t\in2^{<\omega}\quad
 K\cap[t]\ne\varnothing\ \Longrightarrow\
 \exists L\in\mathcal K_\alpha\ (L\subseteq K\cap[t]).
 \end{gathered}
\end{equation}
Start with \(\mathcal K_0=\{2^\omega\}\).

\emph{Step \(\alpha\).}
Suppose that the families \(\mathcal K_\xi\) for \(\xi\leq\alpha\)
have been constructed and satisfy \eqref{eq:mathias-recursion}, and
that \(x_\xi,A'_\xi,S_\xi\) have been chosen for \(\xi<\alpha\).
Choose
\[
 x_\alpha\in\left(\bigcup\mathcal K_\alpha\right)
                  \setminus\{x_\xi:\xi<\alpha\}.
\]
This is possible since \(\bigcup\mathcal K_\alpha\) contains a nonempty
perfect set and \(\alpha\) is countable. Enumerate as
\((K_{\alpha,i})_{i\in\omega}\) the countable family
\[
 \{K\cap[t]:K\in\mathcal K_\alpha,\ t\in2^{<\omega},\
       K\cap[t]\ne\varnothing\}
 \ \cup\ \{\{x_\xi\}:\xi\leq\alpha\}.
\]
Apply Claim~\ref{cl:mathias-uniform} to
\(((a_\alpha,A_\alpha),(B_n^\alpha)_n,H_\alpha)\) and the sequence
\((K_{\alpha,i})_i\). Denote the resulting infinite set, slalom, and
refined sets by \(A'_\alpha\), \(S_\alpha\), and \(K'_{\alpha,i}\),
respectively. We have \(S_\alpha(n)\subseteq B_n^\alpha\) and
\(|S_\alpha(n)|\leq n+1\) for all \(n\), and
\begin{equation}\label{eq:mathias-stage}
 \forall i,j\ \forall^\infty n\ \forall v\in[a_\alpha,A'_\alpha]\
 \forall x\in K'_{\alpha,i}\quad H_\alpha(v,j,x)(n)\in S_\alpha(n).
\end{equation}
Put
\[
 \mathcal K_{\alpha+1}=\{K'_{\alpha,i}:K_{\alpha,i}\text{ is perfect}\}.
\]
This is a nonempty countable family of perfect sets.
Every member of \(\mathcal K_{\alpha+1}\) is contained in a member of
\(\mathcal K_\alpha\), and every nonempty cylinder piece \(K\cap[t]\)
of a member \(K\in\mathcal K_\alpha\) contains a member of
\(\mathcal K_{\alpha+1}\). Together with \eqref{eq:mathias-recursion}
for earlier levels, these facts give \eqref{eq:mathias-recursion} for
the new family as well.

\emph{Limit step.}
Let \(\lambda<\omega_1\) be a nonzero limit ordinal. Suppose that
\(\mathcal K_\beta,x_\beta,A'_\beta,S_\beta\) have been constructed for
all \(\beta<\lambda\). For each \(\beta<\lambda\), each
\(K\in\mathcal K_\beta\), and each \(t\in2^{<\omega}\) with
\(K\cap[t]\ne\varnothing\), we construct a nonempty perfect set
\(P_{\beta,K,t}\) contained in \(K\cap[t]\) and in
\(\bigcup\mathcal K_\gamma\) for every \(\gamma<\lambda\).

Fix such \(\beta,K,t\) and a strictly increasing sequence
\((\gamma_n)_{n\in\omega}\) cofinal in \(\lambda\), with
\(\beta<\gamma_0\). By \eqref{eq:mathias-recursion}, choose
\(P_\emptyset\in\mathcal K_{\gamma_0}\) contained in \(K\cap[t]\).
Having chosen \(P_s\in\mathcal K_{\gamma_n}\) for \(s\in2^n\), choose
for each \(s\) two disjoint cylinders of diameter at most \(2^{-n-1}\)
meeting \(P_s\). By \eqref{eq:mathias-recursion}, each of their
intersections with \(P_s\) contains a member of \(\mathcal K_{\gamma_{n+1}}\).
Call these members \(P_{s^\frown 0}\) and \(P_{s^\frown 1}\). Then
\[
 P_{\beta,K,t}=\bigcap_{n\in\omega}\bigcup_{s\in2^n}P_s
\]
is nonempty perfect by the binary splitting and the diameter bounds.
It is contained in \(P_\emptyset\subseteq K\cap[t]\) and in
\(\bigcup\mathcal K_{\gamma_n}\) for every \(n\), hence in
\(\bigcup\mathcal K_\gamma\) for every \(\gamma<\lambda\) by cofinality
and the decreasing unions. Put
\[
 \mathcal K_\lambda=\{P_{\beta,K,t}:\beta<\lambda,\ K\in\mathcal K_\beta,\
       t\in2^{<\omega},\ K\cap[t]\ne\varnothing\}.
\]
This family is nonempty countable and satisfies \eqref{eq:mathias-recursion}
with every earlier family. The construction thus proceeds to step \(\lambda\).

Put \(X=\{x_\alpha:\alpha<\omega_1\}\). The points were chosen pairwise
distinct, so \(|X|=\aleph_1\). For every \(\alpha<\omega_1\) and every
\(\xi\leq\alpha\), the singleton \(\{x_\xi\}\) occurs among the refined
sets \(K'_{\alpha,i}\). For \(\xi>\alpha\), we have
\(x_\xi\in\bigcup\mathcal K_{\alpha+1}\) by the decreasing unions.
Thus \(X\subseteq\bigcup_{i\in\omega} K'_{\alpha,i}\), and
\eqref{eq:mathias-stage} gives
\[
 \forall j\ \forall x\in X\ \forall^\infty n\
 \forall v\in[a_\alpha,A'_\alpha]\quad
 H_\alpha(v,j,x)(n)\in S_\alpha(n).
\]
For a fixed sequence \((B_n)_n\) and Borel map \(H\) in \(V\), the set
\[
 \{(a_\alpha,A'_\alpha):\alpha<\omega_1,\
        (B_n^\alpha)_n=(B_n)_n,\ H_\alpha=H\}
\]
is dense in \(\Ma\), since the enumeration includes the triple
\(((a,A),(B_n)_n,H)\) for every condition \((a,A)\). Now given \(F\)
in \(W\), take a ground-model Borel map \(H\) with \(F(j,x)=H(m,j,x)\)
as in the first claim. By genericity, some condition
\((a_\alpha,A'_\alpha)\) in the displayed dense set belongs to \(G\).
Hence \(m\in[a_\alpha,A'_\alpha]\). The Borel assertions
\eqref{eq:mathias-stage} are absolute for their codes, so \(S=S_\alpha\)
satisfies the lemma. For \(F\in V\), take \(H(v,j,x)=F(j,x)\) and choose
any \(\alpha\) with \((B_n^\alpha)_n=(B_n)_n\) and \(H_\alpha=H\).
Then the localization given by \(S_\alpha\) holds already in \(V\).
\end{proof}

Fix \(X\) as in Lemma~\ref{lem:mathias}. For \(f\in\omega^\omega\cap V\),
take an interval partition \((I_n)_{n\in\omega}\) of \(\omega\)
with \(|I_n|=n+1\) and put
\(h(n)=\max_{i\in I_n}f(i)\).
Localize \((x\res h(n))_n\) by Lemma~\ref{lem:mathias} in \(V\)
and truncate within each block. Hence \(X\in\SN\) in \(V\).

In \(W=V[m]\), for \(C\subseteq\omega_1\), write
\(\pi_C:(2^\omega)^{\omega_1}\to(2^\omega)^C\) for the coordinate projection.
For \(A\subseteq\omega_1\), a set \(K\subseteq(2^\omega)^{\omega_1}\)
\emph{depends only on \(A\)} if \(K=\pi_A^{-1}[\pi_A[K]]\).
For \(O\subseteq2^\omega\times(2^\omega)^{\omega_1}\), write
\(O_x=\{z:(x,z)\in O\}\) and say that \(O\) \emph{depends only on \(A\)
in its second variable} if \(O_x\) depends only on \(A\) for every \(x\in2^\omega\).
Define
\[
 \QQ_X=\left\{p=(A_p,K_p,(O_j^p)_{j\in\omega})\ \middle|\
 \begin{array}{l}
 A_p\in[\omega_1]^{\leq\aleph_0},\\
 \varnothing\ne K_p\subseteq(2^\omega)^{\omega_1}\text{ is closed},\\
 K_p\text{ depends only on }A_p,\\
 O_j^p\subseteq2^\omega\times(2^\omega)^{\omega_1}\text{ is open }(j\in\omega)\\
 \quad\text{and depends only on }A_p\text{ in its second variable},\\
 \exists j\in\omega\ \exists x\in X\quad (O_j^p)_x=(2^\omega)^{\omega_1},\\
 \forall j\in\omega\ \forall x\in X\\
 \quad (O_j^p)_x\cap K_p\text{ is dense in }K_p
 \end{array}\right\}.
\]
For \(p\in\QQ_X\), call \(A_p\) its \emph{support} and put
\[
 \mathcal U_p=\{(O_j^p)_x:j\in\omega,\ x\in X\}.
\]
Call the members of \(\mathcal U_p\) the \emph{open requirements} of \(p\).
Define \(q\leq p\) by
\begin{equation}\label{eq:qorder}
 A_p\subseteq A_q,\qquad K_q\subseteq K_p,\qquad
 \forall U\in\mathcal U_p\ \exists U'\in\mathcal U_q\
                         K_q\cap U'\subseteq U .
\end{equation}
For a finite partial function \(t:\omega_1\times\omega\to2\), write
\[
 [t]=\{y\in(2^\omega)^{\omega_1}:
       y(\alpha)(n)=t(\alpha,n)\text{ for all }(\alpha,n)\in\operatorname{dom}(t)\}.
\]
These sets form a clopen basis for the product topology. If
\([t]\cap K_p\ne\varnothing\), put
\[
 p\res [t]=\bigl(A_p\cup\{\alpha:\exists n\ (\alpha,n)\in\operatorname{dom}(t)\},
                 K_p\cap [t],(O_j^p)_{j\in\omega}\bigr).
\]
For every \(U\in\mathcal U_p\), the density of \(K_p\cap U\) in \(K_p\)
implies the density of \(K_p\cap [t]\cap U\) in \(K_p\cap [t]\).
Thus \(p\res [t]\) is a condition below \(p\).

In forcing extensions of \(W\) we use the index set \(\omega_1^W\) and interpret
open sets from \(W\) as unions of the basic clopens contained in them
in \(W\), and closed sets by their open complements.
Let \(G_{\QQ}\) be a \(\QQ_X\)-generic filter over \(W\). Define the generic point
\(z\in(2^\omega)^{\omega_1^W}\) by
\[
 z(\alpha)(n)=i\quad\Longleftrightarrow\quad
 \exists p\in G_{\QQ}\quad K_p\subseteq\{y:y(\alpha)(n)=i\}
 \qquad(i\in2).
\]
For each \((\alpha,n)\), the conditions \(p\) on whose closed set
\(K_p\) the bit \(y(\alpha)(n)\) is constant are dense by the clopen
restrictions above. The value is unique because any two
conditions in \(G_{\QQ}\) have a common stronger condition in
\(G_{\QQ}\) with a nonempty closed set. For \(p\in G_{\QQ}\), every
basic clopen neighborhood \([t]\) of \(z\) meets \(K_p\). Indeed, take a
common extension in \(G_{\QQ}\) of \(p\) and finitely many conditions
deciding the bits in \(t\). Its closed set is contained in \(K_p\cap [t]\).
Hence \(z\in K_p\), using the interpretation of closed sets above.
The bit decisions also imply that \(z\) is the unique point in
\(\bigcap_{p\in G_{\QQ}}K_p\).

Write \(\dot z\) for the name of this point. We have
\begin{equation}\label{eq:z}
 p\Vdash \dot z\in K_p\cap\bigcap\mathcal U_p .
\end{equation}
It remains to verify the open requirements. For \(U\in\mathcal U_p\) and
any \(q\leq p\), \eqref{eq:qorder} gives \(U'\in\mathcal U_q\) with
\(K_q\cap U'\subseteq U\). Since \(K_q\cap U'\) is dense in \(K_q\), choose
a basic clopen \([t]\subseteq U\) meeting \(K_q\). Then \(q\res [t]\leq q\)
forces \(\dot z\in [t]\subseteq U\). Thus \(p\) forces \(\dot z\in U\)
for every \(U\in\mathcal U_p\).

\begin{lemma}\label{lem:local}
Suppose \(p\Vdash_{\QQ_X}\dot u\in\prod_n B_n\), where
\((B_n)_{n\in\omega}\in V\) is a sequence of finite sets. In \(W\) there is a slalom \(S_p\) with
\(|S_p(n)|\leq(n+1)^2\) such that each \(U\in\mathcal U_p\)
contains a basic clopen \(D\) supported on \(A_p\) satisfying
\[
 \forall l\ \exists r\leq p\
   (K_r\subseteq D\ \land\ r\Vdash\forall n<l\ \dot u(n)\in S_p(n)).
\]
\end{lemma}
\begin{proof}
Let \(L_r\) be the compact set of possible branches for \(\dot u\)
below \(r\), and enumerate basic clopens on \(A_p\) as \((D_e)_{e\in\omega}\).
Choose \(y\in L_p\) and, for each \(k\in\omega\), a condition \(p_k\leq p\)
such that
\[
 p_k\Vdash\dot u\res k=y\res k.
\]
For each pair \(k,e\in\omega\) with \(D_e\cap K_{p_k}\ne\varnothing\), choose
\(y_{k,e}\in L_{p_k\res D_e}\).
Set
\[
 e(j,k,x)=\min\{e:D_e\cap K_{p_k}\ne\varnothing,\ D_e\subseteq(O_j^p)_x\}.
\]
Fix \(e_0\in\omega\) with \(D_{e_0}=(2^\omega)^{\omega_1}\).
If the set in the minimum is empty, put \(e(j,k,x)=e_0\).
For \(x\in X\), put \(U=(O_j^p)_x\in\mathcal U_p\).
Since \(p_k\leq p\), \eqref{eq:qorder} gives \(U'\in\mathcal U_{p_k}\)
such that \(K_{p_k}\cap U'\subseteq U\). The set \(K_{p_k}\cap U'\)
is dense in the nonempty set \(K_{p_k}\), so choose \(z\in K_{p_k}\cap U'\).
Since \(U\) is open and depends only on \(A_p\), there is a basic clopen
\(D_e\) on \(A_p\) with \(z\in D_e\subseteq U\). Thus the set in the
minimum is nonempty.
For each \(j,k\), the map
\(x\mapsto e(j,k,x)\) is Borel by compactness of \(D_e\) and openness
of \(O_j^p\). Apply Lemma~\ref{lem:mathias}
to \((y_{k,e(j,k,x)}(n))_{1\leq k\leq n}\in B_n^n\).
For its slalom \(L\), put
\[
 S_p(n)=\{y(n)\}\cup\bigcup_{a\in L(n)}\ran(a),
 \qquad |S_p(n)|\leq1+n(n+1).
\]
For \(U=(O_j^p)_x\), choose \(k\geq1\) such that
\[
 (y_{i,e(j,i,x)}(n))_{1\leq i\leq n}\in L(n)
 \qquad(n\geq k).
\]
Then \(y_{k,e(j,k,x)}\in\prod_n S_p(n)\),
using agreement with \(y\) below \(k\). Take \(D=D_{e(j,k,x)}\).
By the definition of \(e(j,k,x)\), we have \(D\subseteq U\).
Fix \(l\in\omega\). Since \(y_{k,e(j,k,x)}\in L_{p_k\res D}\),
choose \(r\leq p_k\res D\) such that
\[
 r\Vdash\dot u\res l=y_{k,e(j,k,x)}\res l.
\]
Then \(r\leq p\) and \(K_r\subseteq K_{p_k}\cap D\subseteq D\).
Since \(y_{k,e(j,k,x)}\in\prod_n S_p(n)\), we have
\[
 r\Vdash\forall n<l\quad\dot u(n)\in S_p(n).
\]
\end{proof}

\begin{lemma}\label{lem:tree-q}
The forcing \(\QQ_X\) is proper, localizes names for elements of \(\prod_n B_n\)
to width \((n+1)^3\) in \(W\) for each sequence \((B_n)_{n\in\omega}\in V\)
of finite sets, and forces \(\check X\in\SN\).
\end{lemma}

\begin{proof}
We prove three statements simultaneously.
Fix \(p\in\QQ_X\) and a \(\QQ_X\)-name \(\dot u\) such that
\(p\Vdash\dot u\in\prod_n B_n\), where \((B_n)_{n\in\omega}\in V\) is
a sequence of finite sets. Let \(\dot f\) be a \(\QQ_X\)-name with
\(p\Vdash\dot f\in\omega^\omega\).
Fix a sufficiently large regular cardinal \(\theta\) in \(W\) and a countable
\(M\prec H(\theta)^W\) containing \(\QQ_X,p,\dot u,\dot f,(B_n)_{n\in\omega}\).
Let \(\delta=M\cap\omega_1\) and fix a compatible
metric on \((2^\omega)^\delta\). Enumerate the
open dense sets in \(M\) as \(D_n\).
Take an injection \(N:\omega^{<\omega}\to\omega\) increasing
on proper extension, with \(N(\varnothing)=0\).
We recursively construct conditions \(p_s\in M\cap\QQ_X\) for
\(s\in\omega^{<\omega}\), starting with \(p_\varnothing=p\).
At each node \(s\in\omega^{<\omega}\), apply Lemma~\ref{lem:local} to
\(p_s\) to obtain a slalom \(S_s\), and enumerate its witnessing
clopens as \((E_{s,j})_{j\in\omega}\). For each \(i\in\omega\), put
\(t=s^\frown i\) and choose a condition \(p_t\) and \(k_t\in\omega\) with
\(K_{p_t}\subseteq E_{s,i}\) and
\[
 \begin{gathered}
 p_t\leq p_s,\qquad p_t\in M\cap D_{|s|},\qquad
 p_t\Vdash\dot f(|s|)=k_t,\\
 p_t\Vdash\dot u(n)\in S_s(n)\quad(n<N(t)),\qquad
 \diam\bigl(\pi_\delta[K_{p_t}]\bigr)\leq2^{-|t|}.
 \end{gathered}
\]
Indeed, by Lemma~\ref{lem:local} and density, first choose \(r\leq p_s\) in
\(D_{|s|}\) with \(K_r\subseteq E_{s,i}\), forcing \(\dot f(|s|)=k_t\)
and deciding \(\dot u\res N(t)\) as a vector in \(\prod_{n<N(t)}S_s(n)\).
Since \(A_{p_s}\subseteq M\) and each \(B_n\) is a finite set in \(M\),
the clopen code, the finite vector and \(k_t\) belong to \(M\), so
elementarity gives such an \(r\in M\).
By compatibility of the metric with the product topology, choose a basic
clopen \([a]\) supported on \(\delta\) meeting \(K_r\) such that
\(\diam(\pi_\delta[[a]])\leq2^{-|t|}\).
As \(a\) is a finite partial function on \(\delta\times\omega\), we have
\(a\in M\). Put \(p_t=r\res[a]\). Then \(p_t\in M\) and
\(K_{p_t}=K_r\cap[a]\) gives the diameter bound. Since \(D_{|s|}\) is open
and \(p_t\leq r\), all the other requirements are preserved.

By Lemma~\ref{lem:local}, for each \(U\in\mathcal U_{p_s}\) there is
\(i\in\omega\) such that \(E_{s,i}\subseteq U\). By construction,
\(K_{p_{s^\frown i}}\subseteq E_{s,i}\subseteq U\). Therefore
\[
 \forall U\in\mathcal U_{p_s}\ \exists i\in\omega\quad K_{p_{s^\frown i}}\subseteq U.
\]

For each infinite branch \(\eta\in\omega^\omega\), the sequence
\((\pi_\delta[K_{p_{\eta\res n}}])_{n\in\omega}\) consists of decreasing
nonempty compact sets whose diameters tend to zero.
Let \(z_\eta\in(2^\omega)^\delta\) be their unique common point, so that
\[
 \{z_\eta\}=\bigcap_n\pi_\delta[K_{p_{\eta\res n}}].
\]
Define the binary sequence \(e(\eta)\in2^\omega\) by
\[
 e(\eta)=0^{\eta(0)}1\,0^{\eta(1)}1\cdots.
\]
Choose \(\beta\in\omega_1\setminus\delta\) and define \(A_q\) and the
closed set \(K_q\) depending only on \(A_q\) by
\[
 \begin{gathered}
 A_q=\delta\cup\{\beta\},\qquad
 \pi_{A_q}[K_q]=\overline{\{(z_\eta,e(\eta)):\eta\in\omega^\omega\}}.
 \end{gathered}
\]
For each \(s\in\omega^{<\omega}\), define the clopen set
\[
 C_s=\{z\in(2^\omega)^{\omega_1}:
 z(\beta)\in[0^{s(0)}1\cdots0^{s(|s|-1)}1]\}.
\]

\begin{claim}\label{cl:tree-inclusion}
For every \(s\in\omega^{<\omega}\), we have \(K_q\cap C_s\subseteq K_{p_s}\).
\end{claim}

\begin{proof}
Fix \(s\in\omega^{<\omega}\).
Since \(p_s\in M\) and \(A_{p_s}\) is countable, we have
\(A_{p_s}\subseteq M\cap\omega_1=\delta\). In particular, \(K_{p_s}\)
depends only on \(\delta\). Fix \(z\in K_q\cap C_s\). By the definition
of \(K_q\) and since \(C_s\) is clopen, we have
\[
 (z\res\delta,z(\beta))\in
 \overline{\{(z_\eta,e(\eta)):\eta\in\omega^\omega,\ s\subseteq\eta\}}.
\]
For every \(\eta\in\omega^\omega\) extending \(s\), the definition of
\(z_\eta\) gives \(z_\eta\in\pi_\delta[K_{p_s}]\), so
\[
 \{(z_\eta,e(\eta)):\eta\in\omega^\omega,\ s\subseteq\eta\}
 \subseteq\pi_\delta[K_{p_s}]\times2^\omega.
\]
Since \(\pi_\delta[K_{p_s}]\) is compact and hence closed, the right-hand
side is closed and contains the closure of the left-hand side. Thus
\(z\res\delta\in\pi_\delta[K_{p_s}]\).
As \(K_{p_s}\) depends only on \(\delta\), we have \(z\in K_{p_s}\),
proving \(K_q\cap C_s\subseteq K_{p_s}\).
\end{proof}

\begin{claim}\label{cl:tree-open}
Let \(H\) be a nonempty relatively open subset of \(\pi_{A_q}[K_q]\).
For every \(\eta\in\omega^\omega\) with \((z_\eta,e(\eta))\in H\) and all
sufficiently large \(n\), we have
\[
 (z_\eta,e(\eta))\in\pi_{A_q}[K_q\cap C_{\eta\res n}]\subseteq H.
\]
\end{claim}

\begin{proof}
Fix such an \(\eta\) and choose open neighborhoods \(O_\delta\) of
\(z_\eta\) and \(O_\beta\) of \(e(\eta)\) such that
\[
 (O_\delta\times O_\beta)\cap\pi_{A_q}[K_q]\subseteq H.
\]
For sufficiently large \(n\), putting \(t=\eta\res n\), we have
\(\pi_\delta[K_{p_t}]\subseteq O_\delta\), since it contains \(z_\eta\)
and has diameter at most \(2^{-n}\). Also
\[
 [0^{t(0)}1\cdots0^{t(n-1)}1]\subseteq O_\beta.
\]
By Claim~\ref{cl:tree-inclusion}, we have \(K_q\cap C_t\subseteq K_{p_t}\), so
we obtain
\[
 (z_\eta,e(\eta))\in\pi_{A_q}[K_q\cap C_t]
 \subseteq (O_\delta\times O_\beta)\cap\pi_{A_q}[K_q]\subseteq H.
\]
\end{proof}

Define \(\mathcal U_q\) to consist of the open requirements
\[
 \bigcup_{|s|=n}C_s\quad(n\in\omega),\qquad
 ((2^\omega)^{\omega_1}\setminus C_s)\cup U
 \quad(s\in\omega^{<\omega},\ U\in\mathcal U_{p_s}).
\]
To obtain these requirements, enumerate the open sets
\[
 2^\omega\times\bigcup_{|s|=n}C_s\quad(n\in\omega),
\]
and
\[
 \bigl(2^\omega\times((2^\omega)^{\omega_1}\setminus C_s)\bigr)
 \cup O_j^{p_s}\quad(s\in\omega^{<\omega},\ j\in\omega)
\]
as \((O_j^q)_{j\in\omega}\).

\begin{claim}
The tuple \(q=(A_q,K_q,(O_j^q)_{j\in\omega})\) is a condition in
\(\QQ_X\), and
\[
 q\leq p,\qquad q\res C_s\leq p_s\quad(s\in\omega^{<\omega}).
\]
\end{claim}

\begin{proof}
By construction, \(A_q\) is countable and \(K_q\) is a nonempty closed
set depending only on \(A_q\).
The sets \(O_j^q\) are open and depend only on \(A_q\) in their second variable,
and the requirement for \(n=0\) is the whole space.
Since \(K_q\) and the requirements depend only on \(A_q\), it suffices
to verify density in \(\pi_{A_q}[K_q]\).
For each \(n\in\omega\), every branch point \((z_\eta,e(\eta))\) belongs to
\(\pi_{A_q}[K_q\cap C_{\eta\res n}]\), so the density of the branch points
gives the density of the first type of requirement.

For the second type, fix \(s\in\omega^{<\omega}\), \(U\in\mathcal U_{p_s}\)
and a nonempty relatively open set \(H\subseteq\pi_{A_q}[K_q]\).
If \(H\) meets \(\pi_{A_q}[K_q\setminus C_s]\), it already meets the
projection of the requirement. Otherwise \(H\subseteq\pi_{A_q}[K_q\cap C_s]\).
Choose a branch point \((z_\eta,e(\eta))\in H\), so \(s\subseteq\eta\).
By Claim~\ref{cl:tree-open}, for a sufficiently long initial segment \(t\) of \(\eta\)
extending \(s\), we have \(\pi_{A_q}[K_q\cap C_t]\subseteq H\).
Since \(p_t\leq p_s\), by \eqref{eq:qorder} choose
\(U'\in\mathcal U_{p_t}\) with \(K_{p_t}\cap U'\subseteq U\).
By the construction of the tree, choose \(i\in\omega\) with
\(K_{p_{t^\frown i}}\subseteq U'\). By Claim~\ref{cl:tree-inclusion} and
since \(p_{t^\frown i}\leq p_t\),
\[
 K_q\cap C_{t^\frown i}\subseteq K_{p_{t^\frown i}}
 \subseteq K_{p_t}\cap U'\subseteq U.
\]
The set \(K_q\cap C_{t^\frown i}\) is nonempty, since any branch extending
\(t^\frown i\) gives a point in its projection.
Also \(C_{t^\frown i}\subseteq C_t\), so
\(\pi_{A_q}[K_q\cap C_{t^\frown i}]\) is contained in
\(H\cap\pi_{A_q}[K_q\cap U]\), proving the required density.
Thus \(q\) is a condition.

Now fix \(s\in\omega^{<\omega}\). Since \(K_q\cap C_s\ne\varnothing\),
the clopen restriction \(q\res C_s\) is a condition. We have
\(A_{p_s}\subseteq\delta\subseteq A_q\), and by Claim~\ref{cl:tree-inclusion},
\(K_{q\res C_s}=K_q\cap C_s\subseteq K_{p_s}\).
For each \(U\in\mathcal U_{p_s}\), put
\[
 U'=((2^\omega)^{\omega_1}\setminus C_s)\cup U
 \in\mathcal U_q=\mathcal U_{q\res C_s}.
\]
Then \(K_{q\res C_s}\cap U'\subseteq U\). By \eqref{eq:qorder},
\(q\res C_s\leq p_s\). Since \(C_\varnothing=(2^\omega)^{\omega_1}\)
and \(p_\varnothing=p\), the case \(s=\varnothing\) gives \(q\leq p\).
\end{proof}

Fix \(n\in\omega\) and \(r\leq q\). Since
\(\bigcup_{|s|=n+1}C_s\in\mathcal U_q\), by \eqref{eq:qorder} there is
\(U'\in\mathcal U_r\) such that
\[
 K_r\cap U'\subseteq\bigcup_{|s|=n+1}C_s.
\]
As \(K_r\cap U'\) is dense in the nonempty set \(K_r\), there is some
\(s\in\omega^{n+1}\) with \(K_r\cap C_s\ne\varnothing\).
Then the clopen restriction \(r\res C_s\) is a condition. By
\eqref{eq:qorder}, we have
\[
 r\res C_s\leq r,\qquad
 r\res C_s\leq q\res C_s\leq p_s\in M\cap D_n.
\]
Thus \(\{q\res C_s:|s|=n+1\}\) is predense below \(q\), and so is
\(M\cap D_n\). Since this holds for every \(n\in\omega\), \(q\) is an
\(M\)-generic condition. This proves properness.

At each level, the sets \(C_s\) are pairwise disjoint, and
\(C_t\subseteq C_s\) whenever \(s\subseteq t\). By the predensity just
proved, any generic filter containing \(q\) contains exactly one
\(q\res C_s\) at each level. The corresponding nodes form an infinite
branch, and the filter also contains \(p_s\) for each node \(s\) on this
branch. For
\(N(s)\leq n<N(s^\frown i)\) on the generic branch the edge
captures \(\dot u(n)\) in \(S_s(n)\). Therefore
\[
 q\Vdash\forall n\ \dot u(n)\in T(n),\qquad
 T(n)=\bigcup_{N(s)\leq n}S_s(n),\qquad |T(n)|\leq(n+1)^3.
\]

We now extend \(q\) to obtain the strong measure zero cover for \(\dot f\).
Choose \(\gamma\in\omega_1\setminus A_q\) and identify
the factor \(2^\omega\) at coordinate \(\gamma\) with \((2^\omega)^\omega\).
Under this identification, write \(z(\gamma)=(w_n(z))_{n\in\omega}\)
for each \(z\in(2^\omega)^{\omega_1}\). These coordinates are free on
\(K_q\). In particular, \((w_n(\dot z))_{n\in\omega}\) denotes the sequence
of names for the resulting coordinates of the generic point.
For each \(l\in\omega\), define an open set
\(O_l^*\subseteq 2^\omega\times(2^\omega)^{\omega_1}\) by its sections
\[
 (O_l^*)_x=\bigcup_{n\geq l}\ \bigcup_{|s|=n+1}
 \bigl(C_s\cap\{z:w_n(z)\res k_s=x\res k_s\}\bigr)
 \qquad(x\in2^\omega).
\]
These sets depend only on \(\{\beta,\gamma\}\) in their second variable.
Let \(q'=(A_q\cup\{\gamma\},K_q,(O_j^{q'})_{j\in\omega})\), where
\[
 O_{2j}^{q'}=O_j^q,\qquad O_{2j+1}^{q'}=O_j^*
 \quad(j\in\omega).
\]
To verify that \(q'\) is a condition, it remains to show that
\((O_l^*)_x\cap K_q\) is dense in \(K_q\) for each \(l\in\omega\) and \(x\in X\).
Fix \(l\in\omega\), \(x\in X\), and a basic open set \(B\) with
\(B\cap K_q\ne\varnothing\). Under the identification of the \(\gamma\)-factor
with \((2^\omega)^\omega\), choose a basic open set \(B_0\subseteq B\)
meeting \(K_q\) which restricts only finitely many of the coordinates \(w_j\).
Choose \(n\geq l\) outside this finite set of indices.
Since \(\bigcup_{|s|=n+1}C_s\in\mathcal U_q\), its intersection with
\(K_q\) is dense in \(K_q\). Therefore there are
\(s\in\omega^{n+1}\) and \(y\in B_0\cap K_q\cap C_s\).
Define \(y'\in(2^\omega)^{\omega_1}\) by
\[
 y'(\alpha)=y(\alpha)\quad(\alpha\ne\gamma),\qquad
 w_j(y')=\begin{cases}
 x & (j=n),\\
 w_j(y) & (j\ne n).
 \end{cases}
\]
Since \(B_0\) leaves \(w_n\) unrestricted and both \(K_q\) and \(C_s\)
depend only on \(A_q\), we have \(y'\in B_0\cap K_q\cap C_s\).
Moreover, \(w_n(y')\res k_s=x\res k_s\), so
\[
 y'\in B\cap K_q\cap(O_l^*)_x.
\]
Thus \((O_l^*)_x\cap K_q\) is dense in \(K_q\), and \(q'\) is a condition.
Since \(\mathcal U_q\subseteq\mathcal U_{q'}\), we have \(q'\leq q\)
by \eqref{eq:qorder}.

Let \(G_{\QQ}\) be a generic filter over \(W\) containing \(q'\), and put
\(z=\dot z[G_{\QQ}]\) and \(f=\dot f[G_{\QQ}]\).
Fix \(x\in X\) and \(l\in\omega\). By \eqref{eq:z}, we have
\(z\in(O_l^*)_x\), so there are \(n\geq l\) and \(s\in\omega^{n+1}\) with
\[
 z\in C_s,\qquad w_n(z)\res k_s=x\res k_s.
\]
Since \(q\in G_{\QQ}\), the predensity proved above gives
\(t\in\omega^{n+1}\) with \(q\res C_t\in G_{\QQ}\). Then \eqref{eq:z} gives
\(z\in K_{q\res C_t}\subseteq C_t\). As \(z\in C_s\) and the sets at
this level are pairwise disjoint, we have \(t=s\).
Hence \(p_s\in G_{\QQ}\), so \(f(n)=k_s\).
As \(l\) was arbitrary, we obtain
\[
 q'\Vdash\forall x\in\check X\quad\exists^\infty n\
                   w_n(\dot z)\res\dot f(n)=x\res\dot f(n).
\]
This construction works for any \(p,\dot f\). Apply \eqref{eq:sn}.
\end{proof}

\begin{proof}[Proof of Theorem~\ref{thm:counter}]
Take \(\PP=\Ma*\dot{\QQ}_X\). Properness holds at both stages
and the first adds a dominating real. For a sequence \((B_n)_{n\in\omega}\in V\)
of finite bounds, the \(\QQ_X\)-slalom \(T\) has
\(T(n)\in[B_n]^{\leq(n+1)^3}\). Localize \(T\) by Mathias
forcing to width \(n+1\) in \(V\). The unions of the resulting
possibilities have size at most \((n+1)^4\). Blocking gives
the Laver property. Lemma~\ref{lem:tree-q} gives the cover.
\end{proof}

\section{Zapletal's club-shooting forcing}

Zapletal's \(P_S\) adds a club in \(\omega_1\) with finite
intersection with every ground-model set of order type \(\omega\)
\cite[Lemma 4.2.16]{zapletal}. We ask whether this avoidance can
play the role of a Laver real in an iteration proof of \(\BC\).
Using an auxiliary Laver extension, we prove the Laver property
and single-stage destruction of old uncountable strong measure
zero sets for \(P_S\), and deduce \(\BC\) in its iteration.

For \(P_S\) of Definition~\ref{def:zapletal}, we use properness and Borel
reading of names from the generic function. If \(G\subseteq P_S\) is
\(V\)-generic, write \(F:\omega_1\to\omega_1\) for its generic function
and \(\dot F\) for the name. Then \(B\in G\) iff \(F\res\alpha(B)\in B\)
\cite[Lemmas 4.2.5, 4.2.7, 4.2.13--4.2.16]{zapletal}.
For a condition \(B\subseteq\mathcal F_\delta\) and a Borel \(E\subseteq B\),
\begin{equation}\label{eq:error}
 B\Vdash \dot F\res\delta\notin E\quad\text{implies}\quad E\in J_\delta ,
\end{equation}
as a positive \(E\) itself forces membership in \(E\).

For countable nonzero limit \(\beta\), fix a bijection
\(e_\beta:\omega\to\beta\) and a cofinal sequence
\(\lambda_\beta:\omega\to\beta\) increasing from \(0\). For
\(h\in\omega^\omega\) and \(f\in\mathcal F_\beta\), put
\[
 \begin{split}
 A_\beta(h)&=\bigcup_n\left(\{\lambda_\beta(n)\}\cup
   \bigl(e_\beta[h(n)]\cap[\lambda_\beta(n),\lambda_\beta(n+1))\bigr)\right),\\
 D_\beta(f)(n)&=e_\beta^{-1}\bigl(\min(\ran(f)\setminus\lambda_\beta(n))\bigr).
 \end{split}
\]
Here \(e_\beta[k]\) is the image of the first \(k\) integers.

\begin{lemma}\label{lem:z-basic}
Let \(\beta\) be a countable nonzero limit ordinal. For
\(h,k\in\omega^\omega\) and \(f\in\mathcal F_\beta\), the following hold.
\begin{enumerate}
\item \(\ot(A_\beta(h))=\omega\).
\item If \(h\leq^* k\), then \(A_\beta(h)\subseteq^* A_\beta(k)\).
\item
We can fix a family \(\langle h_a:a\subseteq\beta,\ \ot(a)=\omega,\ \sup a=\beta\rangle\)
in \(\omega^\omega\) such that \(a\subseteq A_\beta(h_a)\) for every such \(a\).
\item If \(h\) is increasing and \(|\ran(f)\cap A_\beta(h)|<\aleph_0\),
then \(h\leq^*D_\beta(f)\).
\end{enumerate}
\end{lemma}

\begin{proof}
Each interval \([\lambda_\beta(n),\lambda_\beta(n+1))\) contributes
finitely many points to \(A_\beta(h)\), including \(\lambda_\beta(n)\).
This gives (1). If \(h\leq^* k\), then \(e_\beta[h(n)]\subseteq e_\beta[k(n)]\)
for all sufficiently large \(n\), which gives (2).

For (3), each intersection \(a\cap[\lambda_\beta(n),\lambda_\beta(n+1))\)
is finite, so choose \(h_a(n)\) large enough that \(e_\beta[h_a(n)]\)
contains this intersection.

For (4), put \(x_n=\min(\ran(f)\setminus\lambda_\beta(n))\).
Since \(f\) is strictly increasing from \(\beta\) into \(\beta\),
its range is cofinal in \(\beta\), so this minimum exists.
Since \(\ran(f)\cap A_\beta(h)\) is finite and \(\lambda_\beta\) is cofinal,
choose \(n_0\) such that
\(\ran(f)\cap A_\beta(h)\subseteq\lambda_\beta(n_0)\).
For every \(n\geq n_0\), we have \(x_n\geq\lambda_\beta(n)\), and hence
\(x_n\notin A_\beta(h)\). Let \(m\geq n\) be such that
\(\lambda_\beta(m)\leq x_n<\lambda_\beta(m+1)\).
By the definition of \(A_\beta(h)\), it follows that
\(x_n\notin e_\beta[h(m)]\), so \(e_\beta^{-1}(x_n)\geq h(m)\).
Since \(h\) is increasing,
\[
 D_\beta(f)(n)=e_\beta^{-1}(x_n)\geq h(m)\geq h(n).
\]
This holds for all \(n\geq n_0\), so \(h\leq^*D_\beta(f)\).
\end{proof}

\begin{lemma}\label{lem:z-selection}
Let \(B\subseteq\mathcal F_\delta\) be a condition and let \(\ell\)
be an increasing Laver real over \(V\). In \(V[\ell]\)
there is \(f\in B\) outside every old Borel \(E\in J_\delta\), with
\[
 \ell\leq^*D_\beta(f\res\beta)
 \quad\text{for nonzero limit }\beta\leq\delta
                       \text{ with }f\res\beta\in\mathcal F_\beta .
\]
\end{lemma}

\begin{proof}
By the definition of \(J_\delta\), positivity of \(B\) is equivalent to
\[
 \forall (a_n)_n\in\{a\subseteq\delta:\ot(a)=\omega\}^\omega\
 \exists f\in B\ \forall n\quad |\ran(f)\cap a_n|<\aleph_0.
\]
To see that this is a \(\Pi^1_2\) statement with real parameters,
use the bijection \(e_\delta:\omega\to\delta\) fixed above and define
\(i<_\delta j\) iff \(e_\delta(i)<e_\delta(j)\). A recursive pairing
function \((n,k)\mapsto\langle n,k\rangle\) lets us code the relation
\(<_\delta\) on \(\omega\) by a single real.

Enumerate each \(a_n\) as \(\{\alpha_{n,0}<\alpha_{n,1}<\cdots\}\).
Code the entire sequence \((a_n)_n\) and the function \(f:\delta\to\delta\)
by reals \(x,y\in\omega^\omega\), respectively, via
\[
 x(\langle n,k\rangle)=e_\delta^{-1}(\alpha_{n,k}),\qquad
 y(i)=e_\delta^{-1}(f(e_\delta(i))).
\]
Writing \(x_{n,k}=x(\langle n,k\rangle)\), the requirement on \(x\)
is \(\forall n,k\quad x_{n,k}<_\delta x_{n,k+1}\). Since each enumeration
is injective,
\[
 |\ran(f)\cap a_n|<\aleph_0
 \quad\Longleftrightarrow\quad
 \exists K\ \forall k\geq K\ \forall i\quad y(i)\ne x_{n,k}.
\]
These tests quantify only over natural numbers, and \(f\in B\) is a
Borel condition on \(y\). With the codes for \(<_\delta\) and \(B\) as
parameters, our assertion therefore has the form
\(\forall x\in\omega^\omega\ \exists y\in\omega^\omega\ R(x,y)\)
with \(R\) Borel. If \(x\) fails to code such a sequence, we take
\(R(x,y)\) to hold for every \(y\).

By Shoenfield absoluteness, \(B\) remains positive in \(V[\ell]\).
In \(V[\ell]\) apply it to the countably many \(A_\beta(\ell)\)
for nonzero limits \(\beta\leq\delta\). Fix \(f\in B\) such that
\[
 |\ran(f)\cap A_\beta(\ell)|<\aleph_0
 \quad\text{for every nonzero limit }\beta\leq\delta.
\]
For \(a\in V\) with \(a\subseteq\delta\) and \(\ot(a)=\omega\),
take \(h_a\) in \(V\) as in Lemma~\ref{lem:z-basic} and use
\(a\subseteq A_{\sup a}(h_a)\subseteq^* A_{\sup a}(\ell)\).
It follows that \(|\ran(f)\cap a|<\aleph_0\), so \(f\notin H_a^\delta\)
for every such \(a\).
For any Borel \(E\in J_\delta\) in \(V\), choose in \(V\) a sequence
\((a_n)_n\) of such sets with \(E\subseteq\bigcup_n H_{a_n}^\delta\).
This Borel inclusion remains true in \(V[\ell]\) by absoluteness,
so \(f\notin E\).

For every nonzero limit \(\beta\leq\delta\) with
\(f\res\beta\in\mathcal F_\beta\), we have
\[
 |\ran(f\res\beta)\cap A_\beta(\ell)|
 \leq |\ran(f)\cap A_\beta(\ell)|<\aleph_0.
\]
By Lemma~\ref{lem:z-basic}(4), \(\ell\leq^*D_\beta(f\res\beta)\).
\end{proof}

\begin{theorem}\label{thm:zap}
The forcing \(P_S\) has the Laver property and forces
\(\check X\notin\SN\) for every uncountable \(X\subseteq 2^\omega\)
in \(V\). Over \(\CH\) its \(\omega_2\)-stage iteration forces
\(\BC\).
\end{theorem}

\begin{proof}
Fix an increasing Laver real \(\ell\) over \(V\). For the Laver property,
start with a condition forcing \(\dot u\in\prod_n B_n\), where
\((B_n)_{n\in\omega}\in V\) is a sequence of finite sets. By Borel reading of names and
\eqref{eq:error}, take a refinement \(B\) of height \(\delta\) and a
Borel map \(H:B\to\prod_n B_n\) in \(V\) such that
\(B\Vdash\dot u=H(\dot F\res\delta)\). Apply Lemma~\ref{lem:z-selection} to \(B\) and
\(\ell\) to choose \(f\in B\) in \(V[\ell]\). The Laver property
of \(\LL\) gives a slalom \(S\in V\) of width \(2^n\) for \(H(f)\).
Then \(\{g\in B:\forall n\ H(g)(n)\in S(n)\}\) is positive
because it contains \(f\). This condition forces
\(H(\dot F\res\delta)(n)\in S(n)\) for all \(n\).

Fix an uncountable \(X\subseteq2^\omega\) in \(V\). Below a condition of
height \(\alpha\), use lengths \(D_\alpha(\dot F\res\alpha)(n)\).
Suppose a stronger condition forces that there is a sequence
of basic clopen sets \(([\sigma_n])_n\) such that
\(|\sigma_n|=D_\alpha(\dot F\res\alpha)(n)\) for all \(n\) and
each point of \(X\) belongs to infinitely many of these sets.
Read the cover by \(H':B'\to(2^{<\omega})^\omega\) on a refinement \(B'\)
of height \(\delta'\geq\alpha\). Apply Lemma~\ref{lem:z-selection} to
\(B'\) and \(\ell\) to choose \(g\in B'\) in \(V[\ell]\).
By \eqref{eq:error}, for each \(x\in X\) the sets
\[
 \{f\in B':x\notin[H'(f)]_\infty\},\qquad
 \{f\in B':\exists n\ |H'(f)_n|\ne D_\alpha(f\res\alpha)(n)\}
\]
belong to \(J_{\delta'}\). The selected \(g\) avoids them all, so
\[
 X\subseteq[H'(g)]_\infty,\qquad
 |H'(g)_n|=D_\alpha(g\res\alpha)(n)\geq \ell(n)\quad\text{eventually}.
\]
The inequality follows from Lemma~\ref{lem:z-selection}, since \(B'\)
refines the original condition of height \(\alpha\) and hence
\(g\res\alpha\in\mathcal F_\alpha\).
Truncate to lengths \(\ell(n)\), contradicting \eqref{eq:laver-cover}.

Under \(\CH\), \(|P_S|\leq\aleph_1\) by counting Borel codes.
Reflect a subset of size \(\aleph_1\) to an intermediate stage.
The next stage takes it outside \(\SN\), and the tail preserves
this by the Laver property \cite[Lemma 2.20]{woh}.
\end{proof}

\section{Strongly meager sets in the Laver model}

Bartoszy\'nski and Shelah ruled out strongly meager sets of size
\(\mathfrak c\) in the Laver model \cite{bs}. Wohofsky asked whether
the model satisfies \(\dBC\) \cite[Question 3.33]{woh}. We answer
negatively by using fusion and a \(\CH\) recursion to construct a
ground-model set of size \(\aleph_1\). Every null set in the final
model is disjoint from some translate of this set.

\begin{theorem}\label{thm:dBC}
Assume \(\CH\). There is \(X\subseteq 2^\omega\) of size \(\aleph_1\)
such that the \(\omega_2\)-stage Laver iteration forces
\(\check X\in\SM\). Thus the Laver model satisfies \(\neg\dBC\).
\end{theorem}

\subsection{A fusion for closed sets}

Fix probability measures \((\nu_i)_{i\in\omega}\) on \(2^\omega\).
We work with real-valued functions. Put
\[
 D_i=\{f\in L^\infty(\nu_i):0\leq f\leq1\ \nu_i\text{-almost everywhere}\},
 \qquad
 D=\prod_{i\in\omega}\prod_{j\geq1}D_i.
\]
Give each \(D_i\) the relative weak-star topology inherited from
\(L^\infty(\nu_i)\) and \(D\) the product topology.
We call the coordinates \(u(i,j)\) of \(u\in D\) \emph{weights}.
Products and inequalities are understood coordinatewise, up to
\(\nu_i\)-null sets.

Recall that for a normed space \(X\), the weak-star topology on
\(X^*\) is the topology of pointwise convergence on \(X\).
For \(X=L^1(\nu_i)\), it is well known that \(X^*\) can be identified
with \(L^\infty(\nu_i)\) via the pairing
\(\langle f,g\rangle=\int fg\,d\nu_i\).
Since \(D_i\) is the closed ball of radius \(1/2\) about the constant
function \(1/2\) in \(X^*\), it is weak-star compact by the
Banach--Alaoglu theorem. Thus \(D\) is compact by Tychonoff's theorem.

For \(i\in\omega\), \(j\geq1\) and \(a\in2^{<\omega}\), define the
\emph{cylinder test}
\[
 I_{i,j,a}(u)=\int_{[a]}u(i,j)\,d\nu_i \qquad (u\in D).
\]
For example, if \(u(i,j)=1_{K_{ij}}\), then
\(I_{i,j,a}(u)=\nu_i([a]\cap K_{ij})\).
In the fusion below we want to keep finitely many such quantities
positive. We allow weights to take any value in \([0,1]\) because
weak-star limits of indicator functions need not be indicator functions.

\begin{proposition}\label{prop:cylinder-tests}
The countable family of cylinder tests generates the topology of \(D\).
In particular, for \(u_n,u\in D\),
\[
 u_n\to u
 \quad\Longleftrightarrow\quad
 I_{i,j,a}(u_n)\to I_{i,j,a}(u)
 \quad\text{for all }i,j,a.
\]
For any enumeration \((I_n)_{n\in\omega}\) of the tests, a compatible
metric on \(D\) is given by
\[
 d(u,v)=\sum_{n\in\omega}2^{-n-1}|I_n(u)-I_n(v)|.
\]
\end{proposition}

\begin{proof}
Each test is continuous since it pairs one coordinate with
\(1_{[a]}\in L^1(\nu_i)\). To see that the tests separate points,
we prove a comparison that we will also use below. Fix \(i\) and
let \(f,g\in L^\infty(\nu_i)\). Suppose that
\[
 \int_{[a]} f\,d\nu_i\leq\int_{[a]} g\,d\nu_i
 \qquad\text{for every }a\in2^{<\omega}.
\]
The inequality holds on finite unions of cylinders by subdividing
them to a common length, and hence on all Borel sets by the monotone
class theorem. Taking the set \(\{f>g\}\) gives \(f\leq g\) almost
everywhere. Applying this in both directions at each coordinate
shows that equal test values imply equal weights.

Thus \(u\mapsto(I_n(u))_{n\in\omega}\) is a continuous injection
from the compact space \(D\) into the Hausdorff space \([0,1]^\omega\),
so it is a homeomorphism onto its image. This proves the assertion
about the topology and convergence. The metric \(d\) is the pullback
of the usual weighted sum metric on \([0,1]^\omega\).
\end{proof}

For \(c\in D\) and \(\varepsilon>0\), write
\[
 B_d(c,\varepsilon)=\{u\in D:d(u,c)<\varepsilon\}
\]
for the open ball of radius \(\varepsilon\) about \(c\).

To interpret \(D\) in forcing extensions, we describe the image of
the embedding by test values. It is the closed set of sequences
\((x_{i,j,a})_{i,j,a}\) satisfying, for all \(i,j,a\),
\[
 0\leq x_{i,j,a}\leq\nu_i([a]),\qquad
 x_{i,j,a}=x_{i,j,a^\frown 0}+x_{i,j,a^\frown 1}.
\]
Indeed, the test values satisfy these conditions. Conversely, for
each \(i,j\) such a sequence determines a unique finite Borel measure
\(\rho_{i,j}\leq\nu_i\) by \(\rho_{i,j}([a])=x_{i,j,a}\).
By the Radon--Nikodym theorem, setting \(u(i,j)=d\rho_{i,j}/d\nu_i\)
gives \(u\in D\) with \(I_{i,j,a}(u)=x_{i,j,a}\).

The fusion uses the following two facts about multiplication in \(D\).

\begin{proposition}\label{prop:products-squares}
\renewcommand{\labelenumi}{(\theenumi)}
\begin{enumerate}
\item For each fixed \(h\in D\), the map \(u\mapsto hu\) is continuous
from \(D\) to \(D\).
\item The relation
\begin{equation}\label{eq:squareclosed}
 R_D=\{(u,v)\in D^2:v\geq u^2\}
\end{equation}
is closed in \(D^2\). Thus if \(u_n\to u\), \(v_n\to v\) and
\(v_n\geq u_n^2\) for every \(n\), then \(v\geq u^2\).
For every \((u,v)\in R_D\) and every cylinder test \(I\),
\(I(u)>0\) implies \(I(v)>0\).
\end{enumerate}
\end{proposition}

\begin{proof}
For (1), suppose \(u_n\to u\) in \(D\). For each cylinder test,
\[
 I_{i,j,a}(hu_n)
 =\int \bigl(1_{[a]}h(i,j)\bigr)u_n(i,j)\,d\nu_i
 \longrightarrow I_{i,j,a}(hu),
\]
since \(1_{[a]}h(i,j)\in L^1(\nu_i)\) is fixed.
By Proposition~\ref{prop:cylinder-tests}, \(hu_n\to hu\).

For (2), observe that \(t^2-(2rt-r^2)=(t-r)^2\). Thus for \(0\leq t\leq1\),
the supremum of \(2rt-r^2\) over rational \(r\in[0,1]\) is \(t^2\).
Consequently \((u,v)\in R_D\) exactly when
\[
 I_{i,j,a}(v)+r^2\nu_i([a])\geq 2rI_{i,j,a}(u)
 \qquad\text{for all }i,j,a\text{ and }r\in\mathbb Q\cap[0,1].
\]
Indeed, the comparison in the proof of Proposition~\ref{prop:cylinder-tests}
gives \(v(i,j)+r^2\geq 2ru(i,j)\)
almost everywhere for each \(r\). Since there are only countably many
such \(r\), we can take the supremum outside a single null set.
Each inequality between cylinder tests defines a closed set, so
their intersection \(R_D\) is closed.
The assertion about positive tests follows since \(u(i,j)\) and
\(u(i,j)^2\) are positive on the same set and \(v(i,j)\geq u(i,j)^2\)
almost everywhere.
\end{proof}

We next approximate a name for an element of \(D\) on a Laver tree.
Let \(T\in\LL\) and let \(A\subseteq T\) be a finite subtree rooted
at \(\stem(T)\).
For \(s\in A\), let
\[
 E_s(T)=\{m\in\omega:s^\frown m\in T\setminus A\}.
\]
We call \(s^\frown m\) an \emph{exit} at \(s\) if \(m\in E_s(T)\).

\begin{proposition}\label{prop:laver-approximation}
Let \(T\) and \(A\) be as above, and let \(\dot{\mathbb R}\) be an
\(\LL\)-name for a forcing notion. Suppose that
\((T,\dot r)\in\LL*\dot{\mathbb R}\) and that \(\dot u\) is an
\((\LL*\dot{\mathbb R})\)-name with \((T,\dot r)\Vdash\dot u\in D\).
Then there are a condition \((S,\dot q)\leq(T,\dot r)\) with
\(A\subseteq S\) and labels \((\lambda_s)_{s\in A}\in D^A\cap V\)
such that
\begin{equation}\label{eq:exit}
 \forall s\in A\ \forall\varepsilon>0\ \forall^\infty m\in E_s(S)
 \quad (S_{s^\frown m},\dot q)\Vdash d(\dot u,\lambda_s)<\varepsilon .
\end{equation}

Moreover, define \(v\in D\) by taking the pointwise product of the
labels at each coordinate. For \(i\in\omega\) and \(j\geq1\), put
\[
 v(i,j)(x)=\prod_{s\in A}\lambda_s(i,j)(x)
 \qquad\text{for \(\nu_i\)-almost every \(x\in 2^\omega\).}
\]
For any finite family
\(\mathcal I\) of cylinder tests with \(I(v)>0\) for every \(I\in\mathcal I\),
one can delete finitely many exit cones at each \(s\in A\) from \(S\)
to obtain \(S'\) such that
\[
 (S',\dot q)\Vdash I(\dot u)>0 \qquad\text{for every }I\in\mathcal I.
\]
Then \eqref{eq:exit} still holds for \(S'\) with the same labels.
\end{proposition}

\begin{proof}
\emph{Finite covers.}
Put \(\varepsilon_m=1/(m+1)\). By compactness, choose finite
\(F_m\subseteq D\) in \(V\) with
\[
 D\subseteq\bigcup_{c\in F_m}B_d(c,\varepsilon_m).
\]
As shown after Proposition~\ref{prop:cylinder-tests}, the same code
defines the closed image of the test embedding in every forcing
extension. By absoluteness of inclusion between Borel sets, the cover
therefore remains a cover in every forcing extension.

\emph{Choosing the labels.}
For each exit \(t=s^\frown m\), choose Laver names satisfying
\[
 T_t\Vdash\bigl[\,\dot q_t\leq\dot r,\quad
 \dot c_t\in\check F_m,\quad
 \dot q_t\Vdash_{\dot{\mathbb R}} d(\dot u,\dot c_t)<\varepsilon_m\,\bigr].
\]
By the standard pure decision property of Laver forcing, a pure
extension decides any name for an element of a finite ground-model set.
Thus choose \(U_t\leq T_t\) with
\[
 \stem(U_t)=t,\qquad U_t\Vdash\dot c_t=\check c_t
 \quad(c_t\in F_m).
\]
By compactness, for each \(s\in A\) choose an infinite
\(M_s\subseteq E_s(T)\) along which the centers converge. Set
\[
 \lambda_s=\lim_{\substack{m\to\infty\\m\in M_s}}c_{s^\frown m},
 \qquad
 S=\bigcup_{s\in A}\ \bigcup_{m\in M_s} U_{s^\frown m}.
\]
Every branch of \(S\) passes through exactly one retained exit.
Thus the retained exits form a front below \(S\).
Mix the names \(\dot q_t\) along this front to obtain \(\dot q\).
For \(t=s^\frown m\) with \(m\in M_s\), we have \(S_t=U_t\) and
\[
 (S_t,\dot q)\Vdash d(\dot u,\lambda_s)
 <\varepsilon_m+d(c_t,\lambda_s).
\]
The bound tends to zero, proving \eqref{eq:exit}.

\emph{Preserving positive tests.}
Since each factor takes values in \([0,1]\) almost everywhere,
\(0\leq v\leq\lambda_s\) for every \(s\in A\). By monotonicity and
continuity of the tests and \eqref{eq:exit}, for each \(s\in A\) we have
\[
 I(v)>0\ \Longrightarrow\ I(\lambda_s)>0
 \ \Longrightarrow\
 \forall^\infty m\in M_s\quad (S_{s^\frown m},\dot q)\Vdash I(\dot u)>0.
\]
At each \(s\), delete the cones of all exits exceptional for some
\(I\in\mathcal I\). Only finitely many cones are deleted at each
\(s\), so the remaining tree \(S'\) is a Laver tree containing \(A\)
and still satisfies \eqref{eq:exit} with the same labels.
Since the remaining exit cones form a maximal antichain below \(S'\),
\((S',\dot q)\) forces all the required inequalities.
\end{proof}

We now pass from one Laver tree to a countable iteration. Fix a
Laver iteration \(\PP_\delta\) with \(0<\delta<\omega_1\), a condition
\(p\in\PP_\delta\), and a \(\PP_\delta\)-name \(\dot u_\delta\) with
\(p\Vdash\dot u_\delta\in D\).

By \emph{finite-stage data} we mean a tuple
\[
 \mathcal D=\bigl(b,F,(N_\alpha)_{\alpha\in F},(\dot A_\alpha)_{\alpha\in F},\ (\dot\lambda_\alpha)_{\alpha\in F}\bigr)
\]
satisfying the requirements below. Here \(b\in\PP_\delta\) extends
\(p\), and \(F\subseteq\delta\) is a finite set containing \(0\).
It specifies the coordinates at which we retain nodes at this stage.
For each \(\alpha\in F\), \(N_\alpha\) is a positive integer in \(V\),
\(\dot A_\alpha\) is a \(\PP_\alpha\)-name for the finite subtree of
nodes to be retained, and \(\dot\lambda_\alpha\) is a \(\PP_\alpha\)-name
for a map assigning an element of \(D\) to each of those nodes.

\emph{Dividing the iteration into intervals.}
List \(F\) in increasing order and append \(\delta\), writing
\[
 0=\alpha_0<\alpha_1<\dots<\alpha_k=\delta.
\]
For \(\alpha=\alpha_i\in F\) let \(\alpha^+=\alpha_{i+1}\).
To apply Proposition~\ref{prop:laver-approximation} on each interval
\([\alpha,\alpha^+)\), we separate the first Laver forcing from the
rest of the iteration on that interval.

Fix \(\alpha\in F\). We state the requirements on trees and labels
in any \(V_\alpha\) with \(b\res\alpha\in G_\alpha\).
Write \(x=\dot x[G_\alpha]\) for the interpretation of a
\(\PP_\alpha\)-name. For \(\alpha<\beta\leq\delta\), a
\(\PP_\beta\)-name partially interpreted by \(G_\alpha\) is a name
for the forcing on \([\alpha,\beta)\), and we retain its dot.

\emph{Nodes retained under strengthening.}
Write
\[
 b\res[\alpha,\alpha^+)=(T_\alpha,\dot r_\alpha)
 \quad\in\quad
 \LL*\dot{\PP}_{[\alpha+1,\alpha^+)}.
\]
Here \(T_\alpha\) is the Laver tree at coordinate \(\alpha\), and
\(\dot r_\alpha\) is an \(\LL\)-name for a condition on
\([\alpha+1,\alpha^+)\). We require \(A_\alpha\) to be a finite
subtree of \(T_\alpha\) rooted at \(\stem(T_\alpha)\). It contains
the stem, every \(s\in A_\alpha\) extends the stem, and all nodes
between the stem and \(s\) belong to \(A_\alpha\).

We say that a strengthening \((S,\dot q)\leq(T_\alpha,\dot r_\alpha)\)
\emph{preserves} \(A_\alpha\) if
\[
 \stem(S)=\stem(T_\alpha),\qquad A_\alpha\subseteq S.
\]
For example, if \(A_\alpha=\{\stem(T_\alpha)\}\), any pure extension
of \(T_\alpha\) preserves \(A_\alpha\). At this stage we specify no
nodes at other coordinates of this interval. The support of
\(\dot r_\alpha\) may be infinite.

The nodes of \(A_\alpha\) may depend on \(G_\alpha\), but their number
must be the integer specified by \(\mathcal D\). For each \(\alpha\in F\)
we require
\[
 b\res\alpha\Vdash |\dot A_\alpha|=N_\alpha.
\]

\emph{Approximation on each interval and products of labels.}
Starting with the last interval and working backwards, we approximate
the name \(\dot u_{\alpha^+}(\mathcal D)\) at the right endpoint in
the model \(V_\alpha\) at the left endpoint. We set
\(\dot u_\delta(\mathcal D)=\dot u_\delta\) for all data.

Write \(\lambda_{\alpha,s}=\lambda_\alpha(s)\) for the values of the
labeling \(\lambda_\alpha\colon A_\alpha\to D\). We require each label
to approximate \(\dot u_{\alpha^+}(\mathcal D)\) in the sense of
\eqref{eq:exit} in Proposition~\ref{prop:laver-approximation}.
For each \(s\in A_\alpha\) and \(\varepsilon>0\), all but finitely
many exits \(s^\frown m\) at \(s\) must satisfy
\begin{equation}\label{eq:interval-exit}
 ((T_\alpha)_{s^\frown m},\dot r_\alpha)
 \Vdash_{[\alpha,\alpha^+)}
 d(\dot u_{\alpha^+}(\mathcal D),\lambda_{\alpha,s})<\varepsilon.
\end{equation}
Here an exit is an immediate successor \(s^\frown m\in T_\alpha\setminus A_\alpha\).

As in Proposition~\ref{prop:laver-approximation}, take the pointwise
product of the \(N_\alpha\) labels at each coordinate, writing
\[
 u_\alpha(\mathcal D)=\prod_{s\in A_\alpha}\lambda_{\alpha,s}\in D\cap V_\alpha.
\]
Since \(u_\alpha(\mathcal D)\leq\lambda_{\alpha,s}\) for every
\(s\in A_\alpha\), the single inequality \(I(u_\alpha(\mathcal D))>0\)
gives \(I(\lambda_{\alpha,s})>0\) for all these labels.
We call the name \(\dot u_{\alpha^+}(\mathcal D)\) the \emph{input}
of the interval and the product \(u_\alpha(\mathcal D)\) its
\emph{output}. For \(\alpha>0\) use the maximum principle to choose
a \(\PP_\alpha\)-name \(\dot u_\alpha(\mathcal D)\) for this product
as the input of the preceding interval. At coordinate \(0\) we obtain
\(u_0(\mathcal D)\in V\) and take its canonical name.

For example, if \(F=\{0,\beta\}\), first form \(u_\beta(\mathcal D)\)
in \(V_\beta\) from the labels approximating \(\dot u_\delta\) on
\([\beta,\delta)\). Then form \(u_0(\mathcal D)\) in \(V\) from the
labels approximating \(\dot u_\beta(\mathcal D)\) on \([0,\beta)\).

\emph{Two observations about approximation.}
First, strengthening the interval condition while preserving \(A_\alpha\)
and keeping the input and labels fixed preserves \eqref{eq:interval-exit}.
Each remaining exit cone strengthens the original cone, so there are
no new exceptional exits.

Second, suppose \(C\subseteq D\) is a closed ball in \(V_\alpha\) and
\((T_\alpha,\dot r_\alpha)\Vdash_{[\alpha,\alpha^+)}
\dot u_{\alpha^+}(\mathcal D)\in C\). Then every \(\lambda_{\alpha,s}\)
belongs to \(C\). Otherwise some \(B_d(\lambda_{\alpha,s},\varepsilon)\)
would be disjoint from \(C\). Since \(s\) has infinitely many exits,
\eqref{eq:interval-exit} gives an exit cone forcing the input into
this open ball, a contradiction. By continuity the same argument works
for closed sets defined by \(I(u)\leq c\) or \(I(u)\geq c\).

In the next three lemmas write the given finite-stage data as
\[
 \mathcal D=\bigl(b,F,(N_\eta)_{\eta\in F},(\dot A_\eta)_{\eta\in F},(\dot\lambda_\eta)_{\eta\in F}\bigr).
\]
We use primes for the updated data, writing \(N'_\eta\) and
\(u_\eta(\mathcal D')\) for the new node counts and products.
All updates use the same \(p\) and \(\dot u_\delta\). Comparisons of
old and new trees or labels at \(\eta\) are understood to be forced
by \(b'\res\eta\). Even when the retained finite tree is unchanged,
the ambient Laver tree may shrink.

\begin{lemma}\label{lem:stage-tests}
Let \(\mathcal D\) be finite-stage data.
\renewcommand{\labelenumi}{(\theenumi)}
\begin{enumerate}
\item Put \(L_{ij}(u)=1-I_{i,j,\varnothing}(u)\).
If \(b\Vdash L_{ij}(\dot u_\delta)\leq 2^{-j}\), then
\begin{equation}\label{eq:mass}
 L_{ij}(u_0(\mathcal D))\leq 2^{-j}\prod_{\alpha\in F}N_\alpha .
\end{equation}
\item Suppose \(\mathcal I\) is a finite family of cylinder tests with
\(I(u_0(\mathcal D))>0\) for every \(I\in\mathcal I\). There is a
\(b'\leq b\) such that
\[
 \mathcal D'=\bigl(b',F,(N_\eta)_{\eta\in F},(\dot A_\eta)_{\eta\in F},(\dot\lambda_\eta)_{\eta\in F}\bigr)
\]
is finite-stage data and \(b'\Vdash I(\dot u_\delta)>0\) for every
\(I\in\mathcal I\). In particular, \(u_0(\mathcal D')=u_0(\mathcal D)\).
\end{enumerate}
\end{lemma}

\begin{proof}
For (1), fix \(i,j\) and enumerate \(F\cup\{\delta\}\) as
\(0=\alpha_0<\dots<\alpha_k=\delta\). For \(r\leq k\) put
\[
 C_r=2^{-j}\prod_{r\leq h<k}N_{\alpha_h}.
\]
By backwards induction from \(k\) to \(0\) we prove
\[
 b\res\alpha_r\Vdash L_{ij}(\dot u_{\alpha_r}(\mathcal D))\leq C_r.
\]
At \(k\) the product is empty, so \(C_k=2^{-j}\), and the assertion
is our hypothesis since \(\dot u_{\alpha_k}(\mathcal D)=\dot u_\delta\).

Assume the assertion at \(r+1\). Put \(\alpha=\alpha_r\),
\(\alpha^+=\alpha_{r+1}\), and work in any \(V_\alpha\) with
\(b\res\alpha\in G_\alpha\). Factoring \(b\res\alpha^+\) at \(\alpha\),
the induction hypothesis gives
\[
 (T_\alpha,\dot r_\alpha)\Vdash_{[\alpha,\alpha^+)}
 L_{ij}(\dot u_{\alpha^+}(\mathcal D))\leq C_{r+1}.
\]
By continuity of \(L_{ij}\), the set defined by \(L_{ij}(u)\leq C_{r+1}\)
is closed. Thus \(L_{ij}(\lambda_{\alpha,s})\leq C_{r+1}\) for all
\(s\in A_\alpha\). Indeed, a label violating this bound would have an
open ball about it throughout which \(L_{ij}(u)>C_{r+1}\).
By \eqref{eq:interval-exit} one of the infinitely many exit cones
at \(s\) would force the input into this ball, a contradiction.

Put \(f_s=\lambda_{\alpha,s}(i,j)\). Since \(\nu_i\) is a probability
measure and \([\varnothing]=2^\omega\), we have
\(L_{ij}(u)=\int(1-u(i,j))\,d\nu_i\). As \(0\leq f_s\leq1\)
almost everywhere, repeated use of
\(1-xy=(1-x)+x(1-y)\leq(1-x)+(1-y)\) gives
\[
 \begin{aligned}
 L_{ij}(u_\alpha(\mathcal D))
 &=\int\Bigl(1-\prod_{s\in A_\alpha}f_s\Bigr)\,d\nu_i\\
 &\leq\sum_{s\in A_\alpha}\int(1-f_s)\,d\nu_i
 =\sum_{s\in A_\alpha}L_{ij}(\lambda_{\alpha,s})\\
 &\leq N_\alpha C_{r+1}=C_r .
 \end{aligned}
\]
The last estimate uses \(|A_\alpha|=N_\alpha\) as specified by
\(\mathcal D\). This proves the assertion at \(r\), since the estimate
holds in every such \(V_\alpha\). At \(r=0\), \(\PP_0\) is trivial and
\(C_0=2^{-j}\prod_{\alpha\in F}N_\alpha\), giving \eqref{eq:mass} in \(V\).

For (2), traverse the same intervals in increasing order. Starting with
\(c_0=b\), construct a decreasing sequence \(c_0,\dots,c_k\) so that
for every \(r\leq k\),
\[
 \mathcal D_r=\bigl(c_r,F,(N_\eta)_{\eta\in F},
             (\dot A_\eta)_{\eta\in F},(\dot\lambda_\eta)_{\eta\in F}\bigr)
\]
is finite-stage data and
\[
 c_r\res\alpha_r\Vdash I(\dot u_{\alpha_r}(\mathcal D_r))>0
 \qquad(I\in\mathcal I).
\]
At \(r=0\) this follows from \(I(u_0(\mathcal D))>0\) in \(V\), since
\(\mathcal D_0=\mathcal D\) and \(\alpha_0=0\).

Given \(c_r\) for \(r<k\), put \(\alpha=\alpha_r\),
\(\alpha^+=\alpha_{r+1}\), and work in \(V_\alpha\) with
\(c_r\res\alpha\in G_\alpha\). Only coordinates below \(\alpha\) have
changed, so the restriction of \(c_r\) to \([\alpha,\alpha^+)\) is
still \((T_\alpha,\dot r_\alpha)\). By induction and monotonicity,
for each \(s\in A_\alpha\) and \(I\in\mathcal I\),
\[
 0<I(u_\alpha(\mathcal D_r))
 =I\Bigl(\prod_{t\in A_\alpha}\lambda_{\alpha,t}\Bigr)
 \leq I(\lambda_{\alpha,s}).
\]
The last inequality uses that each factor lies in \([0,1]\) almost everywhere.

Apply the last part of the proof of Proposition~\ref{prop:laver-approximation}
to the existing labels. Since the tests are finite in number and continuous,
for each \(s\) choose \(\varepsilon_s>0\) such that
\(d(u,\lambda_{\alpha,s})<\varepsilon_s\) gives \(I(u)>0\) for all
\(I\in\mathcal I\). By \eqref{eq:interval-exit}, for all but finitely
many exits at \(s\),
\[
 ((T_\alpha)_{s^\frown m},\dot r_\alpha)
 \Vdash_{[\alpha,\alpha^+)} I(\dot u_{\alpha^+}(\mathcal D_r))>0
 \qquad(I\in\mathcal I).
\]
Delete the exceptional exit cones at each \(s\) to obtain \(S_\alpha\).
Only finitely many are deleted at each node, so \(S_\alpha\) is a Laver
tree preserving the stem and \(A_\alpha\). As \(A_\alpha\) is finite,
every branch of \(S_\alpha\) leaves it through exactly one remaining exit.
These exits form a front, so
\[
 (S_\alpha,\dot r_\alpha)
 \Vdash_{[\alpha,\alpha^+)} I(\dot u_{\alpha^+}(\mathcal D_r))>0
 \qquad(I\in\mathcal I).
\]

Back in \(V\), use the maximum principle below \(c_r\res\alpha\) to
choose a \(\PP_\alpha\)-name \(\dot S_\alpha\) for such a tree.
Replace only \(c_r(\alpha)\) by \(\dot S_\alpha\) to obtain
\(c_{r+1}\leq c_r\). The forcing statement on the interval gives
\[
 c_{r+1}\res\alpha^+\Vdash I(\dot u_{\alpha^+}(\mathcal D_r))>0
 \qquad(I\in\mathcal I).
\]

We have kept the names for the finite trees and labels, so the node
counts and products are unchanged. In particular, if \(\alpha^+<\delta\),
then \(c_{r+1}\res\alpha^+\) forces
\(\dot u_{\alpha^+}(\mathcal D_{r+1})=\dot u_{\alpha^+}(\mathcal D_r)\).
If \(\alpha^+=\delta\), both sides are \(\dot u_\delta\).
On \([\alpha,\alpha^+)\), \eqref{eq:interval-exit} still holds at
the remaining exits. On all other intervals both the name of the
condition and the input are unchanged. Thus \(\mathcal D_{r+1}\)
is finite-stage data and the assertion holds at \(r+1\).

Since \(\alpha_k=\delta\), setting \(b'=c_k\) and \(\mathcal D'=\mathcal D_k\)
gives \(b'\Vdash I(\dot u_\delta)>0\) for all \(I\in\mathcal I\).
The labels at \(0\) are unchanged, so \(u_0(\mathcal D')=u_0(\mathcal D)\).
\end{proof}

We next enlarge \(F\) and the trees named by the \(\dot A_\alpha\),
respectively. Both operations strengthen \(b\) without changing the
stems at the coordinates already retained. When strengthening an initial
segment, we keep each later interval as a name over that initial segment.

\begin{lemma}\label{lem:insert-coordinate}
Given finite-stage data \(\mathcal D\) and \(\beta\in\delta\setminus F\),
put \(F'=F\cup\{\beta\}\). There are finite-stage data
\[
 \mathcal D'=\bigl(b',F',(N'_\eta)_{\eta\in F'},(\dot A'_\eta)_{\eta\in F'},(\dot\lambda'_\eta)_{\eta\in F'}\bigr)
\]
with \(b'\leq b\), \(b'\res\beta=b\res\beta\), and
\[
 \begin{aligned}
 N'_\eta&=N_\eta,\qquad A'_\eta=A_\eta,\qquad \lambda'_\eta=\lambda_\eta \qquad(\eta\in F),\\
 A'_\beta&=\{\stem(T_\beta)\},\qquad
 \stem(T'_\beta)=\stem(T_\beta),\qquad N'_\beta=1 .
 \end{aligned}
\]
Here \(T_\beta,T'_\beta\) interpret \(b(\beta),b'(\beta)\), respectively.
The new product \(u_\beta(\mathcal D')\) is the single label at the stem,
and \(u_\eta(\mathcal D')=u_\eta(\mathcal D)\) for each \(\eta\in F\).
\end{lemma}

\begin{proof}
Let \(\alpha=\max(F\cap\beta)\) and let \(\gamma\) be the old \(\alpha^+\).
Split \([\alpha,\gamma)\) at \(\beta\).

On \([\beta,\gamma)\), work in \(V_\beta\) and apply
Proposition~\ref{prop:laver-approximation} to the input
\(\dot u_\gamma(\mathcal D)\), retaining only the stem. Choose names
for the resulting condition and stem label. Replace just the interval
\([\beta,\gamma)\) of \(b\) by this condition to obtain \(b'\).
The stem label is \(u_\beta(\mathcal D')\).

On \([\alpha,\beta)\) we must verify \eqref{eq:interval-exit} for the
old labels with the new input \(\dot u_\beta(\mathcal D')\).
Fix \(s\in A_\alpha\) and \(\varepsilon>0\). For all but finitely many
exits at \(s\), the original condition restricted to the exit cone forces
\(d(\dot u_\gamma(\mathcal D),\lambda_{\alpha,s})\leq\varepsilon/2\).
Fix such an exit and pass to \(V_\beta\) along its cone.
The refined condition on \([\beta,\gamma)\) still forces this bound,
so the single label \(u_\beta(\mathcal D')\) belongs to the same closed ball.
Thus the cone on \([\alpha,\beta)\) forces
\(d(\dot u_\beta(\mathcal D'),\lambda_{\alpha,s})\leq\varepsilon/2<\varepsilon\).
This gives \eqref{eq:interval-exit} on both new intervals. Since
\(u_\alpha(\mathcal D')=u_\alpha(\mathcal D)\), the inputs on earlier
intervals are unchanged.
\end{proof}

Adding a node may change the product at its coordinate, in which case
we must recompute the labels on earlier intervals. The key is that every
test positive on \(u_0(\mathcal D)\) is also positive on \(u_0(\mathcal D)^2\).

\begin{lemma}\label{lem:add-successor}
Let \(\mathcal D\) be finite-stage data and \(\mathcal I\) a finite family
of cylinder tests with \(I(u_0(\mathcal D))>0\) for each \(I\in\mathcal I\).
Fix \(\alpha\in F\) and a \(\PP_\alpha\)-name \(\dot s\) such that
\(b\res\alpha\Vdash\dot s\in\dot A_\alpha\). There are a \(\PP_\alpha\)-name
\(\dot m\) for a natural number and finite-stage data
\[
 \mathcal D'=\bigl(b',F,(N'_\eta)_{\eta\in F},(\dot A'_\eta)_{\eta\in F},(\dot\lambda'_\eta)_{\eta\in F}\bigr)
\]
with \(b'\leq b\) satisfying the following conditions.
\renewcommand{\labelenumi}{(\theenumi)}
\begin{enumerate}
\item In \(V_\alpha\), \(s^\frown m\in T_\alpha\setminus A_\alpha\) and
\[
 A'_\alpha=A_\alpha\cup\{s^\frown m\},\qquad
 \lambda'_\alpha\res A_\alpha=\lambda_\alpha,\qquad N'_\alpha=N_\alpha+1.
\]
In particular, \(u_\alpha(\mathcal D')=u_\alpha(\mathcal D)\lambda'_{\alpha,s^\frown m}\).
\item For every \(\eta\in F\setminus\{\alpha\}\), \(A'_\eta=A_\eta\)
and \(N'_\eta=N_\eta\). For \(\eta>\alpha\), \(\lambda'_\eta=\lambda_\eta\).
For \(\eta<\alpha\), \(\lambda'_{\eta,t}\geq\lambda_{\eta,t}^2\)
for every \(t\in A_\eta\).
\item \(I(u_0(\mathcal D'))>0\) for each \(I\in\mathcal I\).
\end{enumerate}
\end{lemma}

\begin{proof}
We first examine how the product at \(\alpha\) depends on the exit we
choose to retain. At \(\alpha=0\) we can apply the tests directly to
this product. For \(\alpha>0\) it becomes the input of the preceding
interval, so our choice must take account of approximation there.
In both cases we leave the condition and labels on \([\alpha^+,\delta)\)
unchanged.

\emph{The product after retaining one exit.}
Work in \(V_\alpha\) with \(b\res\alpha\in G_\alpha\). For each
\(m\in E_s(T_\alpha)\) put \(t_m=s^\frown m\). Apply
Proposition~\ref{prop:laver-approximation} on the cone rooted at \(t_m\),
retaining \(\{t_m\}\) and using input \(\dot u_{\alpha^+}(\mathcal D)\).
Write the resulting condition and label at \(t_m\) as
\[
 (S_m,\dot q_m)\leq ((T_\alpha)_{t_m},\dot r_\alpha),\qquad \rho_m\in D.
\]

If we choose \(m\), replace only the cone above \(t_m\) in \(T_\alpha\)
by \(S_m\). The exits from \(A_\alpha\) form a front, so we can mix
the tail names, using \(\dot q_m\) above \(t_m\) and \(\dot r_\alpha\)
above all other exits. This strengthens the interval condition.
Adjoin \(t_m\) to \(A_\alpha\), giving it label \(\rho_m\) and retaining
all old labels. At \(t_m\), \eqref{eq:interval-exit} follows from
\eqref{eq:exit} in Proposition~\ref{prop:laver-approximation} applied
with \(\{t_m\}\). At the old nodes the only change is that \(t_m\)
ceases to be an exit at \(s\). Conditions above all other exits are
unchanged, so the old labels still satisfy \eqref{eq:interval-exit}.
The new node count is \(N_\alpha+1\) and the product is
\[
 v_m=u_\alpha(\mathcal D)\rho_m.
\]

\emph{The limit of the candidate products.}
We show that \(\rho_m\to\lambda_{\alpha,s}\) as \(m\) tends to
infinity in \(E_s(T_\alpha)\). Fix \(\varepsilon>0\).
By \eqref{eq:interval-exit} at \(s\), for all sufficiently large \(m\)
the condition \(((T_\alpha)_{t_m},\dot r_\alpha)\) forces
\(d(\dot u_{\alpha^+}(\mathcal D),\lambda_{\alpha,s})\leq\varepsilon\).
So does \((S_m,\dot q_m)\). By the observation about closed balls
before Lemma~\ref{lem:stage-tests}, \(d(\rho_m,\lambda_{\alpha,s})\leq\varepsilon\).

Applying Proposition~\ref{prop:products-squares}(1) with fixed factor
\(u_\alpha(\mathcal D)\) gives
\[
 v_m\longrightarrow w_\alpha:=u_\alpha(\mathcal D)\lambda_{\alpha,s}.
\]
Since \(\lambda_{\alpha,s}\) is one factor of \(u_\alpha(\mathcal D)\)
and all other factors are at most \(1\),
\[
 w_\alpha\geq u_\alpha(\mathcal D)^2.
\]

\emph{The case \(\alpha=0\).}
By hypothesis and Proposition~\ref{prop:products-squares}(2),
\(I(w_0)>0\) for each \(I\in\mathcal I\). Since \(I(v_m)\to I(w_0)\)
and \(\mathcal I\) is finite, choose a single \(m\) with \(I(v_m)>0\)
for all these tests. Strengthening the first interval as above gives
\(u_0(\mathcal D')=v_m\) and satisfies all three requirements.

\emph{Choosing a successor when \(\alpha>0\).}
Put \(\xi=\max(F\cap\alpha)\). The lower bound for \(w_\alpha\)
need not hold for the individual \(v_m\). On each exit cone of
\([\xi,\alpha)\) we therefore choose \(m\) so that the distance from
\(v_m\) to \(w_\alpha\) tends to zero with the exit index. Specifically,
above an exit \(t^\frown l\) at \(t\in A_\xi\) we require an error
less than \(1/(l+1)\). As \(l\) increases, the new labels approximating
\(v_m\) then approximate \(w_\alpha\) as well. This gives the desired
lower bound on labels in the preceding interval.

In \(V_\alpha\) the generic branch at \(\xi\) is already given.
Since \(A_\xi\) is finite, it leaves \(A_\xi\) through a unique exit
\(t^\frown l\). For this \(l\) put
\[
 m=\min\{h\in E_s(T_\alpha):d(v_h,w_\alpha)<1/(l+1)\}.
\]
The minimum exists by convergence. Use this \(m\) for the update at
\(\alpha\), so \(u_\alpha(\mathcal D')=v_m\). Represent these choices
by \(\PP_\alpha\)-names below \(b\res\alpha\). In particular \(\dot m\)
may depend on the exit, and we need not strengthen \(b\res\alpha\)
to decide it.

\emph{Comparing labels on the preceding interval.}
Back in \(V_\xi\), apply Proposition~\ref{prop:laver-approximation}
on \([\xi,\alpha)\) to the new input \(\dot u_\alpha(\mathcal D')\),
retaining \(A_\xi\). Write \((T'_\xi,\dot r'_\xi)\) for the resulting
condition and \(\lambda'_{\xi,t}\) for the new label at \(t\in A_\xi\).

\begin{claim}\label{cl:successor-labels}
For every \(t\in A_\xi\), \(\lambda'_{\xi,t}\geq\lambda_{\xi,t}^2\).
\end{claim}

\begin{proof}
Fix \(t\in A_\xi\) and \(\varepsilon>0\). For each remaining exit
\(t^\frown l\) write
\[
 q_l=((T'_\xi)_{t^\frown l},\dot r'_\xi).
\]
This strengthens the old condition above that exit, so both versions
of \eqref{eq:interval-exit} apply. Thus for all but finitely many
\(l\in E_t(T'_\xi)\), \(q_l\) forces
\[
 d(\dot u_\alpha(\mathcal D),\lambda_{\xi,t})<\varepsilon/2,\qquad
 d(\dot u_\alpha(\mathcal D'),\lambda'_{\xi,t})<\varepsilon/2.
\]
Also \(q_l\) forces the generic branch to leave \(A_\xi\) through
\(t^\frown l\). By the choice of \(\dot m\),
\[
 q_l\Vdash_{[\xi,\alpha)}
 d(\dot w_\alpha,\dot u_\alpha(\mathcal D'))<1/(l+1).
\]
There are infinitely many exits, so choose a nonexceptional \(l\)
with \(1/(l+1)<\varepsilon/2\). By the triangle inequality, \(q_l\) forces
\[
 d(\dot u_\alpha(\mathcal D),\lambda_{\xi,t})<\varepsilon,\qquad
 d(\dot w_\alpha,\lambda'_{\xi,t})<\varepsilon.
\]

By the lower bound for \(w_\alpha\), the same \(q_l\) forces
\((\dot u_\alpha(\mathcal D),\dot w_\alpha)\in R_D\).
If \((\lambda_{\xi,t},\lambda'_{\xi,t})\notin R_D\), this pair violates
one of the test inequalities defining \(R_D\) in the proof of
Proposition~\ref{prop:products-squares}(2). By continuity, for
sufficiently small \(\varepsilon>0\) the same inequality fails for
every pair whose components are within \(\varepsilon\) of the respective
labels. This contradicts the two estimates forced by \(q_l\).
\end{proof}

Multiplying the inequalities of Claim~\ref{cl:successor-labels} gives
\[
 u_\xi(\mathcal D')=\prod_{t\in A_\xi}\lambda'_{\xi,t}
 \geq\prod_{t\in A_\xi}\lambda_{\xi,t}^2=u_\xi(\mathcal D)^2.
\]

\emph{Updating the remaining intervals.}
If \(\xi>0\), proceed downwards through \(F\cap\xi\). At \(\eta\)
we already have \(u_{\eta^+}(\mathcal D')\geq u_{\eta^+}(\mathcal D)^2\).
In \(V_\eta\), apply Proposition~\ref{prop:laver-approximation} to
\(\dot u_{\eta^+}(\mathcal D')\), retaining \(A_\eta\). Now the interval
condition forces the pair of old and new inputs itself to belong to \(R_D\).
At each \(t\in A_\eta\) the remaining exits let us approximate both
labels arbitrarily closely by the respective inputs. The closedness
argument of Claim~\ref{cl:successor-labels} gives
\(\lambda'_{\eta,t}\geq\lambda_{\eta,t}^2\). Multiplication yields
\(u_\eta(\mathcal D')\geq u_\eta(\mathcal D)^2\), allowing us to continue.

Take names for the condition and labels on each interval over the
iteration up to its left endpoint. Concatenating the conditions gives
\(b'\leq b\). Each interval satisfies \eqref{eq:interval-exit} for its
new input, and only the count at \(\alpha\) increases, by one.
Thus \(\mathcal D'\) is finite-stage data satisfying (1) and (2).
Even when \(\xi=0\) we have \(u_0(\mathcal D')\geq u_0(\mathcal D)^2\),
so Proposition~\ref{prop:products-squares}(2) gives \(I(u_0(\mathcal D'))>0\)
for each \(I\in\mathcal I\).
\end{proof}

\begin{lemma}\label{lem:perfect}
Let \(\PP_\delta\) be a Laver iteration of countable length
\(\delta<\omega_1\). For \(i\in\omega\) let \(P_i\subseteq2^\omega\)
be perfect and \(\nu_i\) a nonatomic probability measure supported on
\(P_i\). Suppose that for \(i\in\omega,\ j\geq1\),
\[
 p\Vdash \dot K_{ij}\subseteq P_i\text{ is closed},\qquad
 p\Vdash \nu_i(\dot K_{ij})\geq1-2^{-j}.
\]
Then there are \(q\leq p\), nonempty perfect sets \(Q_i\subseteq P_i\)
in \(V\), and integers \(j_i\geq1\) with
\(q\Vdash\forall i\ Q_i\subseteq\dot K_{i,j_i}\).
\end{lemma}

\begin{proof}
If \(\delta=0\), take \(j_i=1\) and let \(Q_i\) be the support of
\(\nu_i\) restricted to \(K_{i1}\). This is nonempty and perfect by
nonatomicity. Assume henceforth that \(\delta>0\).

\emph{The two kinds of trees.}
Fix an increasing sequence of finite sets \((F_n)_{n\in\omega}\)
with \(0\in F_0\) and \(\bigcup_n F_n=\delta\), and put
\(n_\alpha=\min\{n:\alpha\in F_n\}\). At stage \(n\) we strengthen
the previous condition to \(b_n\leq p\) and carry out two constructions
in parallel.
\begin{itemize}
\item At each \(\alpha<\delta\), write \(\dot S_\alpha\) for the
\(\PP_\alpha\)-name for the Laver tree that will serve as \(q(\alpha)\).
For \(n\geq n_\alpha\) let \(\dot A_{\alpha,n}\) name the finite tree
retained in \(b_n(\alpha)\). We enlarge these trees and take their
union together with the initial segments of the stem to obtain
\(\dot S_\alpha\). Repeatedly adding immediate successors to each node
ensures infinite splitting in the limit.
\item For each \(i\in\omega\) we build a tree \(R_i\subseteq 2^{<\omega}\)
in \(V\) with branch set \(Q_i\). Write \(C_{i,n}\) for the set of
pairwise incompatible strings chosen at stage \(n\geq i\). Starting
with the empty string, we choose two extensions of each string at each
stage. The chosen strings and their initial segments form \(R_i\).
\end{itemize}

We link the constructions by choosing \(j_i\geq1\) once, at stage \(i\),
and ensuring at every stage \(n\geq i\) that
\[
 b_n\Vdash \nu_i([a]\cap\dot K_{i,j_i})>0
 \qquad(a\in C_{i,n}).
\]
Once \(q\) is a lower bound for all \(b_n\), arbitrarily small
cylinders along every branch of \(R_i\) meet \(\dot K_{i,j_i}\),
so we can use closedness.

\emph{Initial data and tests.}
Take a \(\PP_\delta\)-name \(\dot u_\delta\) with
\(p\Vdash\dot u_\delta(i,j)=1_{\dot K_{ij}}\). Then
\[
 p\Vdash I_{i,j,a}(\dot u_\delta)=\nu_i([a]\cap\dot K_{ij}).
\]
Let \(\mathcal D_n\) denote the finite-stage data at the end of stage
\(n\). For every \(i\leq n\) and \(a\in C_{i,n}\) we maintain two
properties. First, \(b_n\) forces \(I_{i,j_i,a}(\dot u_\delta)>0\),
which we need for the final closedness argument. Second,
\(I_{i,j_i,a}(u_0(\mathcal D_n))>0\) holds in \(V\), allowing us to
choose two extensions of \(a\) at the next stage.

Start with \(F=\{0\}\) and an empty list. Apply
Proposition~\ref{prop:laver-approximation} to \(p\) on \([0,\delta)\)
with input \(\dot u_\delta\), retaining only the stem, so \(N_0=1\).
Call the resulting data \(\mathcal D_{-1}\) and put
\(\mathcal I_{-1}=\varnothing\).

At stage \(n\) start with \(\mathcal D_{n-1}\) and \(\mathcal I_{n-1}\)
and perform the following three operations. After each application of
a lemma, use the entire resulting tuple \(\mathcal D'\) in the next application.

\emph{1. Enlarge the finite parts of the \(\dot S_\alpha\).}
Use Lemma~\ref{lem:insert-coordinate} to insert the missing coordinates
of \(F_n\) one at a time. Each insertion preserves \(u_0(\mathcal D)\).
At \(\alpha\in F_n\) the current finite tree consists of the stem alone
if \(n=n_\alpha\), and is \(A_{\alpha,n-1}\) if \(n>n_\alpha\).
In \(V_\alpha\) list its nodes by length and lexicographically within
each level. The length of this list is the integer \(N_\alpha\) in the
data, and we can take a \(\PP_\alpha\)-name for each entry.

Keeping these lists fixed, apply Lemma~\ref{lem:add-successor} once
to each listed node with \(\mathcal I=\mathcal I_{n-1}\). Newly added
nodes first appear on the lists at the next stage. Thus we make only
finitely many applications and add one fresh immediate successor to
each old node. Write \(\mathcal E_n\) for the resulting data,
\(\dot A_{\alpha,n}\) for the finite tree names and \(N_{\alpha,n}\)
for their node counts. Since each application preserves positivity,
\(I(u_0(\mathcal E_n))>0\) for every \(I\in\mathcal I_{n-1}\).

\emph{2. Choose the next splits of the \(R_i\).}
For the new index \(i=n\), choose \(j_n\geq1\) with
\(2^{-j_n}\prod_{\alpha\in F_n}N_{\alpha,n}<1\).
The condition in \(\mathcal E_n\) extends \(p\), which forces
\(L_{n,j_n}(\dot u_\delta)\leq 2^{-j_n}\). Lemma~\ref{lem:stage-tests}(1)
therefore gives
\[
 1-I_{n,j_n,\varnothing}(u_0(\mathcal E_n))
 \leq 2^{-j_n}\prod_{\alpha\in F_n}N_{\alpha,n}<1.
\]
Thus the test for the empty string is positive for \(i=n\).
For \(i<n\), operation 1 gives positivity for all strings in \(C_{i,n-1}\).

Set \(C_{n,n-1}=\{\varnothing\}\). For each \(i\leq n\), we define
a measure \(\mu_{i,n}\) on \(2^\omega\) in \(V\). For each Borel set
\(B\subseteq 2^\omega\), we integrate the weight \(u_0(\mathcal E_n)(i,j_i)\)
over \(B\) with respect to \(\nu_i\), setting
\[
 \mu_{i,n}(B)=\int_B u_0(\mathcal E_n)(i,j_i)\,d\nu_i.
\]
Since the weight takes values in \([0,1]\), we have
\(\mu_{i,n}(B)\leq\nu_i(B)\) for every Borel set \(B\).
In particular, \(\mu_{i,n}(\{x\})\leq\nu_i(\{x\})=0\) for every
\(x\in 2^\omega\). For each \(a\in C_{i,n-1}\), the definition of the test gives
\(\mu_{i,n}([a])=I_{i,j_i,a}(u_0(\mathcal E_n))>0\).
Thus we can choose two distinct points of the support of \(\mu_{i,n}\) in \([a]\)
and take incompatible initial segments of length at least \(n+1\)
extending \(a\). Both cylinders have positive \(\mu_{i,n}\)-measure.
Collect these extensions for all \(a\in C_{i,n-1}\) to form \(C_{i,n}\).

\emph{3. Force positivity of the new tests.}
Replace the list by
\[
 \mathcal I_n=\{I_{i,j_i,a}:i\leq n,\ a\in C_{i,n}\}.
\]
By operation 2, \(I(u_0(\mathcal E_n))>0\) for every \(I\in\mathcal I_n\).
Apply Lemma~\ref{lem:stage-tests}(2) to \(\mathcal E_n\) to strengthen
the condition to \(b_n\) so that
\begin{equation}\label{eq:positive-forced}
 b_n\Vdash \nu_i([a]\cap\dot K_{i,j_i})>0
 \qquad(i\leq n,\ a\in C_{i,n}).
\end{equation}
Write the resulting data as
\[
 \mathcal D_n=\bigl(b_n,F_n,(N_{\alpha,n})_{\alpha\in F_n},(\dot A_{\alpha,n})_{\alpha\in F_n},
                   (\dot\lambda_{\alpha,n})_{\alpha\in F_n}\bigr).
\]
Only the condition changed in operation 3, so \(u_0(\mathcal D_n)=u_0(\mathcal E_n)\).
Thus \(I(u_0(\mathcal D_n))>0\) for every \(I\in\mathcal I_n\).

\begin{claim}
The decreasing sequence \((b_n)_{n\in\omega}\) has a common lower
bound \(q\) in \(\PP_\delta\).
\end{claim}

\begin{proof}
Construct \(q\res\alpha\) recursively for \(\alpha\leq\delta\) so that
\(q\res\alpha\leq b_n\res\alpha\) for every \(n\). At a successor step,
work in \(V_\alpha\) with \(q\res\alpha\in G_\alpha\) and put
\[
 S_\alpha=\{t\in\omega^{<\omega}:\exists n\geq n_\alpha\
              \exists s\in A_{\alpha,n}\ (t\subseteq s)\}.
\]
Here \(t\subseteq s\) means that \(t\) is an initial segment of \(s\).
By induction \(b_n\res\alpha\in G_\alpha\) for all \(n\), so the
\(A_{\alpha,n}\) for \(n\geq n_\alpha\) form an increasing sequence
with a common root. If \(s\in A_{\alpha,n}\), operation 1 adds a fresh
immediate successor of \(s\) at every \(m>n\). Thus \(S_\alpha\) is a
Laver tree with this common root as stem.

Fix \(n\). For \(m\geq\max\{n,n_\alpha\}\), \(b_m\leq b_n\) gives
\[
 A_{\alpha,m}\subseteq b_m(\alpha)[G_\alpha]\subseteq b_n(\alpha)[G_\alpha].
\]
Since the finite trees increase and \(b_n(\alpha)[G_\alpha]\) is closed
under initial segments, \(S_\alpha\subseteq b_n(\alpha)[G_\alpha]\).
Take a name \(\dot S_\alpha\) for this tree and put \(q(\alpha)=\dot S_\alpha\).
Then \(q\res(\alpha+1)\leq b_n\res(\alpha+1)\) for every \(n\).
At limits take the union of the initial segments. The support is
countable since \(\delta\) is countable.
\end{proof}

\emph{Branches of \(R_i\) and the closed sets.}
For each \(i\) put in \(V\)
\[
 R_i=\{s\in2^{<\omega}:\exists n\geq i\ \exists a\in C_{i,n}\ (s\subseteq a)\},
 \qquad Q_i=[R_i].
\]
Each string in \(C_{i,n}\) has two incompatible extensions at the next
stage, and the lengths tend to infinity. Thus every branch of \(R_i\)
passes through exactly one string in each \(C_{i,n}\), and
\[
 Q_i=\bigcap_{n\geq i}\ \bigcup_{a\in C_{i,n}}[a].
\]
Successively choosing extensions produces a branch, and every branch
shares arbitrarily long initial segments with other branches.
Thus \(Q_i\) is nonempty and closed without isolated points.
For \(a\in C_{i,n}\), positivity of \(\mu_{i,n}([a])\) gives
\(\nu_i([a])>0\), so \([a]\) meets \(P_i\). Since \(P_i\) is closed,
\(Q_i\subseteq P_i\).

In any generic extension with \(q\in G_\delta\), fix \(x\in Q_i\).
For each \(n\geq i\) let \(a_n\in C_{i,n}\) be the unique initial
segment of \(x\) in this set. By \eqref{eq:positive-forced} and
\(q\leq b_n\), \([a_n]\) meets \(K_{i,j_i}\). Since \(|a_n|\geq n+1\),
these cylinders shrink to \(x\). Closedness gives \(x\in K_{i,j_i}\).
This argument also covers new branches through the ground-model tree
\(R_i\) coding \(Q_i\).
\end{proof}

\subsection{Null sets and countable coordinate codes}

Use the closed space \(\NullCode\) of \emph{null hull codes}
\(z=(z_j)_{j\geq1}\in\prod_{j\geq1}\mathcal P(2^{<\omega})\) with
\[
 \Lb\Bigl(\bigcup_{a\in z_j}[a]\Bigr)\leq2^{-j},\qquad
 U_n(z)=\bigcap_{j=1}^n\bigcup_{a\in z_j}[a],\qquad
 N(z)=\bigcap_{n\geq1}U_n(z).
\]
Membership in \(U_n(z)\) is open jointly in \(n,z\) and the point.
Every null set is contained in an \(N(z)\).

\begin{lemma}\label{lem:null-avoid}
In a countable Laver iteration, let \(p\Vdash\dot z\in\NullCode\).
Let \(D_0\subseteq 2^\omega\) be countable and \(P_i\subseteq 2^\omega\)
for \(i\in\omega\) nonempty perfect sets, all in \(V\). There are
\(q\leq p\), nonempty perfect \(Q_i\subseteq P_i\) in \(V\), and names
\(\dot y,\dot m_i,\dot n_x\) for \(i\in\omega,\ x\in D_0\) with
\begin{equation}\label{eq:avoid-sm}
 q\Vdash (\dot y+Q_i)\cap U_{\dot m_i}(\dot z)=\varnothing
       \ (i\in\omega),\qquad
 q\Vdash \dot y+x\notin U_{\dot n_x}(\dot z)\ (x\in D_0).
\end{equation}
\end{lemma}
\begin{proof}
Take nonatomic probabilities \(\nu_i\) supported on \(P_i\).
Work in a generic extension containing \(p\), and let \(z\) interpret
\(\dot z\). Fix \(i\). Since addition is continuous and \(N(z)\) is
Borel, \((y,a)\mapsto 1_{N(z)}(y+a)\) is a bounded Borel function.
For fixed \(a\), the set of \(y\) with \(y+a\in N(z)\) is
\(a+N(z)\). By translation invariance of Haar measure,
\(\Lb(a+N(z))=0\). Fubini's theorem for \(\Lb\times\nu_i\) gives
\[
 \begin{aligned}
 \int_{2^\omega}\nu_i(y+N(z))\,d\Lb(y)
 &=\int_{2^\omega}\int_{2^\omega}1_{N(z)}(y+a)\,d\nu_i(a)\,d\Lb(y)\\
 &=\int_{2^\omega}\int_{2^\omega}1_{N(z)}(y+a)\,d\Lb(y)\,d\nu_i(a)\\
 &=\int_{2^\omega}\Lb(a+N(z))\,d\nu_i(a)=0.
 \end{aligned}
\]
By nonnegativity, \(\nu_i(y+N(z))=0\) for \(\Lb\)-almost every \(y\).
There are only countably many \(i\) and \(x\in D_0\), and each
\(x+N(z)\) is \(\Lb\)-null. Thus we can choose one \(y\) with
\(\nu_i(y+N(z))=0\) for every \(i\) and \(y+x\notin N(z)\) for every
\(x\in D_0\).

Since \(N(z)=\bigcap_n U_n(z)\), choose \(n_x\) with
\(y+x\notin U_{n_x}(z)\) for each \(x\in D_0\). As the \(U_n(z)\)
decrease, \(\nu_i(y+U_n(z))\) tends to \(\nu_i(y+N(z))=0\).
For each \(i\in\omega,\ j\geq1\) choose \(m(i,j)\) with
\[
 K_{ij}=P_i\setminus(y+U_{m(i,j)}(z)),\qquad
 \nu_i(K_{ij})\geq 1-2^{-j}.
\]
Apply Lemma~\ref{lem:perfect} to these names and set
\(\dot m_i=\dot m(i,j_i)\).
\end{proof}

For Laver forcing use the fusion order \(\leq_n\) preserving the stem
and the first \(n\) levels above it. Apply \cite[Lemma 1.35(1)(2)]{gksw}
on the cone above each node at depth \(n\) from the stem and paste the
pure extensions together. This gives Axiom~A with continuous reading of
names in the sense of \cite[Definition 2.1]{schilhan}.

Let \(\PP_\alpha\) be the Laver iteration of length \(\alpha\), and
let \(\dot{\bar x}\) name the sequence of coordinate generic reals.
Given \(p\in\PP_\alpha\) and \(p\Vdash\dot z\in\NullCode\), by
\cite[Lemmas 2.2--2.3]{schilhan} there are \(q\leq p\), a countable
\(J\subseteq\alpha\), a closed \(S\subseteq(\omega^\omega)^J\), and
a continuous \(f:S\to\NullCode\) with
\[
 q\Vdash \dot{\bar x}\res J\in S\ \land\ \dot z=f(\dot{\bar x}\res J).
\]
For every nonempty relative basic open set \(U\) of \(S\) there is
\(q'\leq q\) forcing \(\dot{\bar x}\res J\in U\). Reindex by \(\delta=\ot(J)\).
The initial projections \(S_\beta=S\res\beta\) are closed and
\[
 S_{\beta+1}=\{(a,b):a\in S_\beta,\ b\in[T_\beta(a)]\},\qquad
 S_\lambda=\bigcap_{\beta<\lambda}
        \{a\in(\omega^\omega)^\lambda:a\res\beta\in S_\beta\}
 \quad(\lambda\text{ limit}).
\]
The \(T_\beta(a)\) are continuously given Laver trees. These
Borel identities are absolute and define a condition on
\(\delta\). Restoring the coordinates to their original positions in
\(J\) and leaving trees outside \(J\) unrestricted recovers \(q\).

For a continuous reading \(f:S\to\NullCode\), call the tuple
\[
 C=\bigl(\delta,(S_\beta)_{\beta\leq\delta},
                 (T_\beta)_{\beta<\delta},f\bigr),
 \qquad S_\delta=S,
\]
a \emph{countable coordinate code}. The code records the initial
projections but omits the original positions \(J\) of the coordinates.

Given such a code \(C\), apply Lemma~\ref{lem:null-avoid} on
\(\delta\) to the condition and name determined by \(C\). Strengthen
the resulting condition further to read the names continuously on
\(S'\subseteq S\), obtaining continuous maps \(y,m_i,n_x\).
The inclusion and the requirements
\[
 (y(a)+Q_i)\cap U_{m_i(a)}(f(a))=\varnothing,\qquad
 y(a)+x\notin U_{n_x(a)}(f(a))
\]
are closed, so basic-open density gives them on all of \(S'\).
Borel absoluteness on \(S'\times Q_i\) and \(S'\) includes new
branches. Reinsert \(S'\) on \(J\). Its fiber trees are included
in the old ones, so the resulting condition \(r\in\PP_\alpha\) satisfies
\(r\leq q\leq p\) and forces \eqref{eq:avoid-sm} in the original iteration.

\subsection{The recursion under \texorpdfstring{\(\CH\)}{CH}}

\begin{proof}[Proof of Theorem~\ref{thm:dBC}]
Each countable coordinate code can be represented by a real, so by \(\CH\)
we can enumerate all such codes as \((C_\xi)_{\xi<\omega_1}\).
We will choose one point \(x_\xi\) at each stage. The key is to find
a single translation for \(C_\xi\) that works both for the countably
many points already chosen and for all points still to be chosen.
We do this by restricting the latter to a union of perfect sets.

\emph{Objects of the recursion.}
Start with \(\mathcal P_0=\{2^\omega\}\). At stage \(\xi<\omega_1\)
we have a nonempty countable family \(\mathcal P_\xi\) of nonempty
perfect sets and the set \(X_{<\xi}=\{x_\eta:\eta<\xi\}\).
Let \(f_\xi\) be the continuous reading in \(C_\xi\). We construct
\begin{itemize}
\item a closed set \(S'_\xi\subseteq\operatorname{dom}(f_\xi)\)
corresponding to a strengthening of the condition coded by \(C_\xi\), and
a continuous map \(y_\xi:S'_\xi\to 2^\omega\) giving the translation,
\item a nonempty perfect set \(Q_\xi(P,a)\subseteq P\cap[a]\) for
each \(P\in\mathcal P_\xi\) and \(a\in 2^{<\omega}\) with
\(P\cap[a]\ne\varnothing\),
\item the next family \(\mathcal P_{\xi+1}\) of finite unions
\(R_\xi(P,n)\) of these perfect sets,
\item a new point
\(x_\xi\in\bigcup\mathcal P_{\xi+1}\setminus X_{<\xi}\).
\end{itemize}

\emph{Inductive requirements.}
Write \(P\res n=\{x\res n:x\in P\}\). For every \(\eta<\xi\)
we require the following.
\begin{enumerate}
\item[(1)] Every \(Q\in\mathcal P_\xi\) is contained in some
\(P\in\mathcal P_\eta\).
\item[(2)] For each \(P\in\mathcal P_\eta\) and \(n\in\omega\)
there is \(Q\in\mathcal P_\xi\) with \(Q\subseteq P\) and
\(Q\res n=P\res n\).
\end{enumerate}
By (1), every point chosen from stage \(\xi\) onward belongs to
\(\bigcup\mathcal P_{\xi+1}\). Requirement (2) lets us preserve
finitely many splittings when we pass to a limit.

\emph{Successor step.}
As above, use Lemma~\ref{lem:null-avoid} and continuous reading of names
to strengthen the condition coded by \(C_\xi\) with
\(D_0=X_{<\xi}\) and the countable family of all nonempty
\(P\cap[a]\) listed above. Each is a relatively clopen subset of
a perfect set and hence perfect. A single application gives
\(S'_\xi,y_\xi\) and all the \(Q_\xi(P,a)\). By \eqref{eq:avoid-sm},
for every \(b\in S'_\xi\) we have
\[
 \forall\,x\in X_{<\xi}\cup\bigcup_{P,a}Q_\xi(P,a)\quad
 y_\xi(b)+x\notin N(f_\xi(b)).
\]
For \(P\in\mathcal P_\xi\) and \(n\in\omega\), put
\[
 R_\xi(P,n)=\bigcup_{a\in P\res n}Q_\xi(P,a),\qquad
 \mathcal P_{\xi+1}=\{R_\xi(P,n):P\in\mathcal P_\xi,\ n\in\omega\}.
\]
Each \(R_\xi(P,n)\) is perfect, lies in \(P\), and meets every
length-\(n\) cylinder that meets \(P\). Thus (1) and (2) hold
between levels \(\xi\) and \(\xi+1\), and hence by transitivity
for all earlier levels. Since \(X_{<\xi}\) is countable, we can
choose \(x_\xi\in\bigcup\mathcal P_{\xi+1}\setminus X_{<\xi}\).

\emph{Limit step.}
Let \(\lambda<\omega_1\) be a nonzero limit ordinal. To form
\(\mathcal P_\lambda\), we construct one perfect set for each triple
\((\eta,P,n)\) with \(\eta<\lambda\), \(P\in\mathcal P_\eta\)
and \(n\in\omega\). Fix such a triple and choose
\(\eta=\eta_0<\eta_1<\cdots\) cofinal in \(\lambda\).
Start with \(P_0=P\) and \(n_0=n\). Given \(P_k\in\mathcal P_{\eta_k}\),
choose \(n_{k+1}>n_k\) so that every string in \(P_k\res n_k\)
has at least two extensions in \(P_k\res n_{k+1}\).
By (2) choose \(P_{k+1}\in\mathcal P_{\eta_{k+1}}\) with
\[
 P_{k+1}\subseteq P_k,\qquad
 P_{k+1}\res n_{k+1}=P_k\res n_{k+1}.
\]
Put \(Q=\bigcap_k P_k\). By compactness, every string retained at
level \(n_k\) extends to a point of \(Q\). Thus \(Q\res n=P\res n\),
and the splitting at each step makes \(Q\) perfect.

Let \(\mathcal P_\lambda\) consist of all these intersections.
There are only countably many triples, and the intersection for
\((\eta,P,n)\) witnesses (2) for \(P\) and \(n\).
For (1), given \(\rho<\lambda\) and an intersection \(Q\) as above,
take \(k\) with \(\rho<\eta_k\). Then \(Q\subseteq P_k\), and by (1)
at level \(\eta_k\), some member of \(\mathcal P_\rho\) contains \(P_k\).
We can now process \(C_\lambda\) by the successor step.

\emph{Verification.}
Put \(X=\{x_\xi:\xi<\omega_1\}\). The points are distinct, and
properness preserves \(|X|=\aleph_1\). Fix \(p\in\PP_{\omega_2}\)
and a name \(\dot N\) for a null set below \(p\). Choose \(\dot z\)
with \(p\Vdash\dot N\subseteq N(\dot z)\) and, after strengthening \(p\),
read \(\dot z\) continuously on countably many coordinates \(J\).
Let \(C_\xi\) be the resulting code after reindexing.

If \(\eta<\xi\), then \(x_\eta\in X_{<\xi}\). If \(\eta\geq\xi\),
then by (1)
\[
 x_\eta\in\bigcup\mathcal P_{\eta+1}
 \subseteq\bigcup\mathcal P_{\xi+1}
 \subseteq\bigcup_{P,a}Q_\xi(P,a).
\]
Thus the same translation \(y_\xi\) works for every point of \(X\).
Reinserting \(S'_\xi\) on \(J\) gives a condition \(q\leq p\)
forcing \(\dot y_\xi\notin\check X+N(\dot z)\), and hence
\(\dot y_\xi\notin\check X+\dot N\). By density the iteration
forces \(\check X\in\SM\).
\end{proof}

\section{\texorpdfstring{\((\EE,\MM)^*\)}{(E, M)*}}

Weiss asked whether \((\EE,\MM)^*=[2^\omega]^{\leq\aleph_0}\)
is consistent with \(\mathsf{ZFC}\) \cite[Question 9]{weiss}
\cite[Question 2.22, p.~124]{weiss-centenary}. Tsaban asked whether
\(\mathsf{ZFC}\) proves the existence of an uncountable \(X\) with
\(X+E\ne2^\omega\) for every \(E\in\EE\) \cite[Question 10]{weiss}.
Cie\'slak proved the following equivalence \cite[Theorem 2.17]{cieslak}.
\[
 \bigl\{X\subseteq 2^\omega:\forall E\in\EE\ (X+E\ne 2^\omega)\bigr\}
 =[2^\omega]^{\leq\aleph_0}
 \quad\Longleftrightarrow\quad
 (\EE,\MM)^*=[2^\omega]^{\leq\aleph_0}.
\]
We first give an inequality between two cardinal invariants sufficient
for every uncountable \(X\) to admit an \(E\in\EE\) with \(X+E=2^\omega\).
We then force this inequality by iteration, answering Weiss's question
positively and Tsaban's negatively.

\subsection{Two cardinal invariants and a sufficient condition}

Define the \emph{covering number for translates} of sets in \(\EE\) by
\[
 \covtE=\min\bigl\{|B|:B\subseteq 2^\omega,\ \exists F\in\EE\ (B+F=2^\omega)\bigr\}.
\]
This is the least size of a cover of \(2^\omega\) by translates of a
single \(F\in\EE\). Since \(\EE\) is a translation-invariant \(\sigma\)-ideal,
the usual covering number satisfies
\(\aleph_1\leq\operatorname{cov}(\EE)\leq\covtE\).

If \(\covtE=\aleph_1\), some \(B\in[2^\omega]^{\aleph_1}\) admits an
\(F\in\EE\) with \(B+F=2^\omega\). To obtain this for every such \(B\)
we introduce a second cardinal invariant \(\epat\).

View \(2^\omega\) as a vector space over \(\mathbb F_2\) and write
\(\supp(a)=\{n:a(n)\ne0\}\) for the \emph{support} of \(a\in2^\omega\).
Put
\[
 \mathbb F_2^{(\omega)}=\{a\in2^\omega:|\supp(a)|<\aleph_0\},\qquad
 a\cdot x=\sum_n a(n)x(n)\in\mathbb F_2\quad(a\in \mathbb F_2^{(\omega)},\ x\in2^\omega).
\]
Let \(\Pi\) consist of all sequences \(\bar a=(a_j)_{j\in\omega}\)
of elements of \(\mathbb F_2^{(\omega)}\setminus\{0\}\) with pairwise
disjoint supports. We call these sequences \emph{linear predictors}.
For \(\bar a\in\Pi\) put
\[
 \err_{\bar a}(x)=(a_j\cdot x)_{j\in\omega}\in2^\omega.
\]
This sequence records the errors of the predictor. Indeed, put
\(d_j=\max\supp(a_j)\). Since \(a_j(d_j)=1\),
\[
 a_j\cdot x
 =\sum_{i<d_j}a_j(i)x(i)+x(d_j).
\]
Use the earlier coordinates to predict \(x(d_j)\) by
\[
 \sum_{i<d_j}a_j(i)x(i).
\]
Over \(\mathbb F_2\), \(a_j\cdot x\) is \(0\) for a correct prediction
and \(1\) for an error. The \(d_j\) need not be increasing, so we record
the errors in the order of the indices \(j\).

Ordinary linear prediction requires the error sequence for a given
point to be eventually zero \cite[Section 3.1]{brendle}. Here we ask
which error patterns a single predictor can realize on a set \(A\).
Write \(=^*\) for equality off a finite set. For \(A,B\subseteq 2^\omega\)
we say that \(\bar a\in\Pi\) \emph{realizes} all patterns in \(B\)
on \(A\) if
\[
 \forall r\in B\ \exists x\in A\quad\err_{\bar a}(x)=^*r.
\]
Equivalently, \(B\subseteq\err_{\bar a}[A]+\mathbb F_2^{(\omega)}\).
Each coordinate occurs in at most one support, so \(x=^*x'\) gives
\(\err_{\bar a}(x)=^*\err_{\bar a}(x')\). Keeping just one representative
of each \(=^*\)-class in \(A\) therefore preserves the realizable patterns.

\begin{definition}\label{def:epat}
The \emph{pattern evasion number} \(\epat\) is the least infinite cardinal
\(\kappa\) for which there are \(A,B\subseteq 2^\omega\) satisfying
the following three conditions.
\renewcommand{\labelenumi}{(\theenumi)}
\begin{enumerate}
\item \(|A|=|B|=\kappa\).
\item Distinct elements of \(A\) are inequivalent modulo \(=^*\).
\item No \(\bar a\in\Pi\) realizes all patterns in \(B\) on \(A\), i.e.,
 \[
   \forall\bar a\in\Pi\ \exists r\in B\ \forall x\in A\
        \exists^\infty j\quad a_j\cdot x\ne r(j).
 \]
\end{enumerate}
\end{definition}

For a countably infinite set \(W\) and \(\mathcal U\subseteq\mathcal P(W)\),
a \emph{pseudointersection} of \(\mathcal U\) is a set \(P\subseteq W\)
with \(P\subseteq^*U\) for every \(U\in\mathcal U\).
Let \(\mathfrak p\) be the least size of a family whose finite
intersections are all infinite and which has no infinite pseudointersection.
Let \(\mathfrak b\) be the least size of an unbounded family in
\((\omega^\omega,\leq^*)\).

\begin{lemma}\label{lem:epat-bounds}
\(\aleph_1\leq\mathfrak p\leq\epat\leq\mathfrak b\leq\mathfrak c\).
\end{lemma}
\begin{proof}
\emph{Lower bound.}
For an infinite \(\kappa<\mathfrak p\), let \(A,B\) satisfy (1) and (2)
of Definition~\ref{def:epat}. We show that (3) fails. Choose a maximal
subset of \(A\) linearly independent modulo \(\mathbb F_2^{(\omega)}\).
Its cosets span all \(\kappa\) distinct cosets represented in \(A\)
by finite sums, so this subset also has size \(\kappa\). Enumerate
it as \((x_\xi)_{\xi<\kappa}\) and write \(B=\{r_\xi:\xi<\kappa\}\).

Let \(W\) be the countably infinite set of nonempty finite initial
segments of members of \(\Pi\). Consider the subsets
\[
 \begin{aligned}
 U_\xi&=\{s\in W:\forall j<|s|\quad s(j)\cdot x_\xi=r_\xi(j)\}
                    &&(\xi<\kappa),\\
 W_k&=\{s\in W:|s|>k,\ \forall j<|s|\quad s(j)\res k=0\}
                    &&(k\in\omega).
 \end{aligned}
\]

\begin{claim}\label{cl:epat-finite-intersections}
Every finite intersection of members of
\(\{U_\xi:\xi<\kappa\}\cup\{W_k:k\in\omega\}\) is infinite.
\end{claim}

\begin{proof}
Since \(W_{k+1}\subseteq W_k\), it suffices, given finite \(F\subseteq\kappa\)
and \(k\in\omega\), to construct \(s\in W_k\cap\bigcap_{\xi\in F}U_\xi\)
of any prescribed length \(m>k\).

Construct the entries in order. Given \(s(0),\ldots,s(j-1)\), choose
\(p\geq k\) so that their supports lie in \([0,p)\), taking \(p=k\)
when \(j=0\). For \(s(j)\) we seek a nonzero finitely supported vector
\(a\) supported on \([p,\infty)\) satisfying
\[
 a\cdot x_\xi=r_\xi(j)\qquad(\xi\in F).
\]

We first find a finite interval \([p,q)\) on which the restrictions of
the \(x_\xi\), \(\xi\in F\), are linearly independent. By independence
of the cosets, for each nonempty \(G\subseteq F\) the sum
\(\sum_{\xi\in G}x_\xi\) has infinite support. Choose \(n_G\geq p\)
with \(\sum_{\xi\in G}x_\xi(n_G)=1\). There are only finitely many
such \(G\), so take \(q\) with all \(n_G\) in \([p,q)\) and \(q-p>|F|\).
No nonempty subsum vanishes on this interval, which gives independence
over \(\mathbb F_2\).

Thus the coefficient matrix of the system
\[
 \sum_{p\leq n<q}x_\xi(n)a(n)=r_\xi(j)\qquad(\xi\in F)
\]
in the unknowns \(a(n)\in2\) has full row rank \(|F|\), so every
right-hand side admits a solution. Even for the zero right-hand side
there is a nonzero solution since \(q-p>|F|\). Extend a nonzero solution
by zero off the interval and put \(s(j)=a\).

The resulting \(m\) entries have disjoint supports above or at \(k\),
so \(s\in W_k\). The equations give \(s\in U_\xi\) for all \(\xi\in F\).
\end{proof}

By Claim~\ref{cl:epat-finite-intersections} and \(\kappa<\mathfrak p\),
take an infinite pseudointersection \(P\subseteq W\) of all \(U_\xi,W_k\).
Construct \(\bar a\in\Pi\) and a sequence \((s_j)_j\) in \(W\) recursively.
At step \(j\) choose \(k\geq j\) with the supports of all \(a_i\),
\(i<j\), in \([0,k)\). Since \(P\subseteq^*W_k\), \(P\cap W_k\)
is infinite. Choose \(s_j\) there distinct from all earlier \(s_i\).
As \(|s_j|>k\geq j\), we may put \(a_j=s_j(j)\). This gives \(\bar a\in\Pi\).

Fix \(\xi<\kappa\). Only finitely many \(s_j\) lie outside \(U_\xi\),
since they are distinct members of \(P\) and \(P\setminus U_\xi\) is finite.
For every sufficiently large \(j\) we therefore have
\(s_j(i)\cdot x_\xi=r_\xi(i)\) for every \(i<|s_j|\). Taking \(i=j\)
gives \(a_j\cdot x_\xi=r_\xi(j)\). Thus \(\err_{\bar a}(x_\xi)=^*r_\xi\)
for every \(\xi<\kappa\), so \(B\subseteq\err_{\bar a}[A]+\mathbb F_2^{(\omega)}\).

\emph{Upper bound.}
Take a \(\leq^*\)-increasing unbounded sequence
\((f_\xi)_{\xi<\mathfrak b}\) of strictly increasing functions.
At each \(\xi<\mathfrak b\) choose \(x_\xi\in2^\omega\) supported
on \(\ran(f_\xi)\) and inequivalent modulo \(=^*\) to all earlier points.
There are \(\mathfrak c\) candidates, each class is countable, and
\(|\xi|<\mathfrak b\leq\mathfrak c\). Put \(A=\{x_\xi:\xi<\mathfrak b\}\).
Let \(B\) consist of \(\mathfrak b\) pairwise \(=^*\)-inequivalent
points taking the value \(1\) at every even coordinate.

To check Definition~\ref{def:epat}(3), fix \(\bar a\in\Pi\). Since the
patterns in \(B\) are \(1\) at every even coordinate, put
\[
 g(n)=\max\bigcup_{j\leq 2n}\supp(a_{2j}).
\]
This is the largest coordinate at which one of \(a_0,a_2,\ldots,a_{4n}\)
takes the value \(1\).

\begin{claim}\label{cl:epat-bound-pattern}
If \(\xi<\mathfrak b\) and \(\err_{\bar a}(x_\xi)=^*r\) for some
\(r\in B\), then \(f_\xi\leq^*g\).
\end{claim}

\begin{proof}
By eventual equality, for some \(j_0\) and all \(j\geq j_0\),
\[
 a_{2j}\cdot x_\xi=\err_{\bar a}(x_\xi)(2j)=r(2j)=1.
\]
Since the dot product is \(1\), choose a coordinate \(k_j\) at which
both vectors are \(1\). Then
\[
 k_j\in\supp(a_{2j})\cap\supp(x_\xi)\subseteq\supp(a_{2j})\cap\ran(f_\xi).
\]
The \(k_j\) are distinct by disjointness of the supports.

Fix \(n\geq j_0\). By definition, \(k_n,k_{n+1},\ldots,k_{2n}\) are
all at most \(g(n)\), giving at least \(n+1\) such values in \(\ran(f_\xi)\).
If \(f_\xi(n)>g(n)\), strict increase gives \(f_\xi(i)>g(n)\) for all
\(i\geq n\), leaving at most \(n\) values at most \(g(n)\), a contradiction.
Thus \(f_\xi(n)\leq g(n)\) for every \(n\geq j_0\).
\end{proof}

By unboundedness choose \(\eta<\mathfrak b\) with \(f_\eta\not\leq^*g\).
For \(\xi\geq\eta\), \(f_\eta\leq^*f_\xi\) precludes \(f_\xi\leq^*g\).
By Claim~\ref{cl:epat-bound-pattern} only indices \(\xi<\eta\) can
realize a pattern in \(B\).

For each such \(\xi\), at most one \(r\in B\) satisfies
\(\err_{\bar a}(x_\xi)=^*r\), since two would be \(=^*\)-equivalent.
Hence
\[
 \bigl|\{r\in B:\exists x\in A\ \err_{\bar a}(x)=^*r\}\bigr|
 \leq|\eta|<\mathfrak b=|B|.
\]
Thus \(\bar a\) misses a pattern in \(B\). Since it was arbitrary,
Definition~\ref{def:epat}(3) holds.
\end{proof}

\begin{theorem}\label{thm:em-criterion}
In \(\mathsf{ZFC}\), if \(\aleph_1=\covtE<\epat\), then
\[
 \forall X\in[2^\omega]^{\aleph_1}\ \exists E\in\EE\quad X+E=2^\omega .
\]
In particular, \((\EE,\MM)^*=\ctbl\).
\end{theorem}
\begin{proof}
Since \(\covtE=\aleph_1\), choose \(B\in[2^\omega]^{\aleph_1}\)
and \(F\in\EE\) with \(B+F=2^\omega\). As \(\mathbb F_2^{(\omega)}\)
is countable, replacing \(F\) by \(F+\mathbb F_2^{(\omega)}\) lets us
assume \(F+\mathbb F_2^{(\omega)}=F\).

Fix \(X\in[2^\omega]^{\aleph_1}\). Since each \(=^*\)-class is countable,
choose \(A\subseteq X\) of size \(\aleph_1\) with pairwise inequivalent
elements. As \(|A|=|B|=\aleph_1<\epat\), some \(\bar a\in\Pi\)
satisfies \(B\subseteq\err_{\bar a}[A]+\mathbb F_2^{(\omega)}\). Thus
\[
 2^\omega=B+F
 \subseteq\err_{\bar a}[A]+\mathbb F_2^{(\omega)}+F
 =\err_{\bar a}[A]+F .
\]

The map \(\err_{\bar a}\) is continuous and linear. Since the supports
of the \(a_j\) are nonempty and disjoint, the bits \(a_j\cdot x\) are
independent and uniform under Haar measure. Thus \(\err_{\bar a}\)
preserves Haar measure and pulls closed null sets back to closed null
sets. Hence \(E=\err_{\bar a}^{-1}[F]\) belongs to \(\EE\).

Given \(z\in2^\omega\), the cover above gives \(x\in A\) with
\(\err_{\bar a}(z)\in\err_{\bar a}(x)+F\). By linearity,
\(\err_{\bar a}(z-x)\in F\), so \(z-x\in E\). This proves \(X+E=2^\omega\).
Every uncountable set has a subset of size \(\aleph_1\), so the conclusion
follows from the equivalence at the start of the section.
\end{proof}

\subsection{Consistency of the inequality and the iteration theorem}

\begin{theorem}\label{thm:em}
There is a forcing extension of a model of \(\CH\) satisfying
\[
 \aleph_1=\covtE<\epat=\aleph_2 .
\]
In particular, \((\EE,\MM)^*=\ctbl\) is consistent by
Theorem~\ref{thm:em-criterion}.
\end{theorem}

As Cie\'slak observes \cite[before Question 2.19, p.~10]{cieslak},
if \(X\in\SN\cup\SM\), then \(X+E\ne2^\omega\) for all \(E\in\EE\).
By the same equivalence, \((\EE,\MM)^*=\ctbl\) implies both \(\BC\)
and \(\dBC\). This gives another proof of the consistency of
\(\BC+\dBC\) due to Goldstern, Kellner, Shelah and Wohofsky \cite{gksw}.

To bound \(\covtE\) from above in the proof of Theorem~\ref{thm:em},
we use an anti-localization cardinal. Take positive integers \(m_n\)
tending to infinity and put
\[
 q_n=2^{m_n},\qquad \bar{q}=(q_n)_{n\in\omega},\qquad
 \prod\bar{q}=\{y\in\omega^\omega:\forall n\in\omega\quad y(n)<q_n\}.
\]
The \emph{anti-localization cardinal} for slaloms of width \(1\)
can be written as follows \cite[Definition 3.6 and Fact 3.7]{cm}.
\[
 \daLc=\min\bigl\{|D|:D\subseteq \prod\bar{q},\,
   \forall z\in \prod\bar{q}\ \exists y\in D\ \forall^\infty n\quad y(n)\ne z(n)\bigr\}.
\]
Identify \(q_n\) with \(\mathbb F_2^{m_n}\) and \(\prod\bar q\) with
\(2^\omega\) by concatenating the blocks in order. If \(\sum_n1/q_n=\infty\),
then
\begin{equation}\label{eq:covt-alc}
 \aleph_1\leq\operatorname{cov}(\EE)\leq\covtE\leq\daLc .
\end{equation}
Indeed, \(F=\{w\in\prod\bar q:\forall^\infty n\ w(n)\ne0\}\) is
\(F_\sigma\) and null since \(\prod_{n\geq N}(1-1/q_n)=0\) for each \(N\).
For \(y\in\prod\bar q\),
\[
 y+F=\{z\in \prod\bar{q}:\forall^\infty n\ y(n)\ne z(n)\},
\]
so any witness \(D\) to \(\daLc\) satisfies \(D+F=\prod\bar q\).

We use Knuth's up-arrow notation, defined for positive integers \(a\) by
\[
 a\uparrow\uparrow 1=a,\qquad
 a\uparrow\uparrow(n+1)=a^{a\uparrow\uparrow n}\quad(n\geq1).
\]
Partition \(\omega\) into consecutive intervals \(J_t\), \(t\geq2\),
of length \(2\uparrow\uparrow(t+1)\). For \(n\in J_t\) put
\(q_n=|J_t|=2\uparrow\uparrow(t+1)\). Each interval contributes exactly
\(1\) to the sum, so
\[
 \sum_{n\in\omega}\frac1{q_n}
 =\sum_{t\geq2}1=\infty .
\]
By \eqref{eq:covt-alc} it suffices to obtain
\(\aleph_1=\daLc<\epat=\aleph_2\) for this sequence \(\bar q\).

We use a countable support iteration of length \(\omega_2\).
To raise \(\epat\), at each stage we add a single \(\bar a\in\Pi\)
realizing all patterns from the preceding model on every uncountable
\(A\subseteq2^\omega\) in that model. To keep \(\daLc\) small, we ensure
that the ground-model \(\prod\bar q\) still witnesses it in the final
model by preserving the predictor avoidance relation defined below.

We recall the preservation theorem of Goldstern and Kellner
\cite[Section 2]{gk}. Fix an increasing sequence \((R_j)_{j\in\omega}\)
of arithmetical binary relations on \(\omega^\omega\) and put
\[
 R=\bigcup_{j\in\omega}R_j,\qquad
 \mathcal C=\{f\in\omega^\omega:\exists y\in\omega^\omega\ fRy\}.
\]
We say that \(y\in\omega^\omega\) \emph{avoids} \(M\) if \(fRy\)
for every \(f\in M\cap\mathcal C\). Assume the following.
\begin{enumerate}
\item \(\mathcal C\) is closed.
\item For each \(j\in\omega\) and \(y\in\omega^\omega\), the set
\(\{f\in\omega^\omega:fR_jy\}\) is closed.
\item For every countable \(M\) some \(y\in\omega^\omega\) avoids \(M\).
\end{enumerate}

\begin{definition}\label{def:gk}
\cite[Definition 2.1]{gk}
For a forcing \(P\), let \(\dot G\) be the canonical name for its generic filter.
\begin{enumerate}
\item Let \(p\in P\) and let \((\dot f^k)_{k<m}\) be a finite sequence
of \(P\)-names for members of \(\mathcal C\). A \emph{\(P\)-interpretation}
of this sequence below \(p\) is a tuple \((f^{*,k})_{k<m}\in(\omega^\omega)^m\)
for which there is a decreasing sequence \(p\geq p_0\geq p_1\geq\cdots\)
in \(P\) with
 \[
   p_l\Vdash_P\forall k<m\quad \dot f^k\res l=f^{*,k}\res l
   \qquad(l\in\omega)
 \]
By closedness each \(f^{*,k}\) belongs to \(\mathcal C\).
\item We call \(P\) \emph{weakly preserving} if for every sufficiently
large regular \(\theta\), every countable \(M\prec H(\theta)\) containing
\(P\), every \(y\) avoiding \(M\), and every \(p\in P\cap M\), there is
an \(M\)-generic \(q\leq p\) with
\[
 q\Vdash_P y\text{ avoids }M[\dot G].
\]
\item We call \(P\) \emph{preserving} if, whenever \(M,y,p\) are as
above and both \((\dot f^k)_{k<m}\) and a \(P\)-interpretation
\((f^{*,k})_{k<m}\) below \(p\) belong to \(M\), we can choose \(q\)
as in (2) satisfying in addition
 \[
   q\Vdash_P\forall k<m\ \forall j\in\omega\quad
      (f^{*,k}R_jy\ \Longrightarrow\ \dot f^kR_jy)
 \]
\item We call \(P\) \emph{densely preserving} if some dense subforcing
\(Q\subseteq P\) is preserving.
\end{enumerate}
\end{definition}

Taking the empty tuple shows that preservation implies weak preservation.
Since weak preservation is invariant under forcing equivalence, dense
preservation also implies weak preservation.

\begin{theorem}\label{thm:gk}
\cite[Theorem 2.4]{gk}
Let \((\PP_\alpha,\dot{\QQ}_\alpha)_{\alpha<\delta}\) be a countable
support iteration. If each \(\PP_\alpha\) forces that \(\dot{\QQ}_\alpha\)
is proper and densely preserving with respect to \((R_j)_j\), then
\(\PP_\delta\) is densely preserving with respect to \((R_j)_j\).
\end{theorem}

\subsection{Predictors and avoidance}\label{sec:predictors}

We use Landau notation for growth at infinity. For real-valued \(F,G\)
with \(G(t)>0\) eventually, write \(F(t)=O(G(t))\) if
\(|F(t)|\leq C G(t)\) for some \(C>0\) and all sufficiently large \(t\).
The constant may depend on fixed parameters. Write \(F(t)=o(G(t))\)
if \(F(t)/G(t)\to0\). We use \(\log\) for the natural logarithm,
\(\log_2\) for the logarithm to base \(2\), and \(\log^2 x=(\log x)^2\).

Put
\[
 u(r)=\max(2,\min\{i\in\omega:r\leq 2\uparrow\uparrow(i+1)\}),\qquad
 h_i(t)=2\uparrow\uparrow\bigl(u(t)^{i+1}+1\bigr).
\]
Fix \(i\) and put \(s=u(t)\). Then \(s\to\infty\) with \(t\), and for
\(s>2\) we have \(2\uparrow\uparrow s<t\leq 2\uparrow\uparrow(s+1)\).
For every positive integer \(k\), \(2\uparrow\uparrow k\geq2^k\).
Indeed, \(2\uparrow\uparrow1=2\), and the induction step is
\[
 2\uparrow\uparrow(k+1)=2^{2\uparrow\uparrow k}\geq 2^{2^k}\geq 2^{k+1}.
\]
For sufficiently large \(s\),
\[
 s^{i+1}\leq 2^s\leq 2\uparrow\uparrow s\leq t-1.
\]
It follows that
\[
 0\leq\frac{h_i(t)}{|J_t|}
 \leq\frac{2\uparrow\uparrow t}{2\uparrow\uparrow(t+1)}
 =\frac{2\uparrow\uparrow t}{2^{2\uparrow\uparrow t}}\longrightarrow0,
\]
Thus \(h_i(t)=o(|J_t|)\).

Also \(u(t)^{i+2}\geq u(t)^{i+1}+1\), so \(t\leq h_i(t)\) and
\(2^{h_i(t)}\leq h_{i+1}(t)\).

\begin{definition}\label{def:predictor}
Put \(\Sigma_n=\prod_{k<n}q_k\). A \emph{predictor of class \(i\)}
is a pair \(f=(i,(f_n)_n)\) consisting of a positive integer \(i\)
and a sequence of functions satisfying, for \(t\geq2\) and \(n\in J_t\),
\begin{equation}\label{eq:predictor-row-sum}
 f_n:\Sigma_n\times q_n\longrightarrow[0,1]\cap |J_t|^{-2}\mathbb Z,\qquad
 \sum_{v<q_n} f_n(\sigma,v)\leq1\quad(\sigma\in\Sigma_n).
\end{equation}
Call \(f_n\) the \emph{table} of weights at coordinate \(n\), and
\(f\res J_t=(f_n)_{n\in J_t}\) the table on \(J_t\).
For fixed \(\sigma\in\Sigma_n\), the \emph{row sum}
\(\sum_{v<q_n}f_n(\sigma,v)\) adds up all the weights in row
\(\sigma\) of \(f_n\).
For \(y\in\prod\bar q\) write \(p_n^f(y)=f_n(y\res n,y(n))\)
for the weight assigned to \(y(n)\). We say that \(y\) \emph{avoids}
\(f\) on \(J_t\) if both inequalities hold in
\begin{equation}\label{eq:avoid-predictor}
 \max_{n\in J_t}p_n^f(y)\leq\frac1{h_i(t)},\qquad
 \sum_{n\in J_t}p_n^f(y)\leq t^{1/i}.
\end{equation}
For fixed \(y\), the \emph{interval sum} \(\sum_{n\in J_t}p_n^f(y)\)
adds up the weights assigned to \(y(n)\) as \(n\) ranges over \(J_t\).
For \(j\in\omega\) put
\[
 f R_j y\quad\Longleftrightarrow\quad
 y\text{ avoids }f\text{ on }J_t\text{ for every }t\geq\max(2,j),
\]
and let \(R=\bigcup_j R_j\).
\end{definition}

For example, given \(z\in\prod\bar q\), use the indicator of the
singleton \(\{z(n)\}\) at each \(n\), putting
\[
 f_n(\sigma,v)=1_{\{z(n)\}}(v)=
 \begin{cases}
  1 & (v=z(n)),\\
  0 & (v\ne z(n))
 \end{cases}.
\]
For \(n\in J_t\), both \(0\) and \(1\) belong to
\([0,1]\cap |J_t|^{-2}\mathbb Z\), and every row sums to \(1\).
Thus \(f=(1,(f_n)_n)\) is a predictor of class \(1\).
Since \(p_n^f(y)=1\) exactly when \(y(n)=z(n)\) and \(1/h_1(t)<1\),
the maximum bound in Definition~\ref{def:predictor} is equivalent to
\(y(n)\ne z(n)\) for every \(n\in J_t\). The interval sum is then zero.
Hence \(f R y\) is equivalent to \(\forall^\infty n\ y(n)\ne z(n)\).

The set of predictor codes and each \(R_j\) are closed. A code records
\(i\) at coordinate \(0\) and the table \(f\res J_t\) at coordinate
\(t-1\). There are finitely many possible tables on \(J_t\), since
each \(\Sigma_n\) is finite and each entry has finitely many possible
values. For \(y\in\omega^\omega\) use the residue of \(y(n)\) modulo
\(q_n\). Invalid codes and failures of avoidance on an interval are
detected on finitely many coordinates. Each \(R_j\) is arithmetical,
since raising both sides of the second inequality in
\eqref{eq:avoid-predictor} to the power \(i\) reduces it to a rational
comparison.

For a probability distribution \(\rho\) on a finite set \(S\), write
\(\rho(a)=\rho(\{a\})\) for the mass at \(a\in S\). For an event
\(B\subseteq S\) and a random variable \(X:S\to\mathbb R\), write
\[
 \Pr\nolimits_\rho(B)=\rho(B)=\sum_{a\in B}\rho(a),\qquad
 \Expect_\rho[X]=\sum_{a\in S}X(a)\rho(a),
\]
omitting the subscript when the distribution is clear.

\begin{lemma}\label{lem:avoid-countable}
For every countable family \(\mathcal F\) of predictors there exists
\(y\in\prod\bar q\) with \(f R y\) for all \(f\in\mathcal F\).
\end{lemma}
\begin{proof}
The empty case is immediate. Enumerate \(\mathcal F\) as
\(f^0,f^1,\ldots\), allowing repetitions, and let \(i_k\) be the class
of \(f^k\). It suffices to avoid each \(f^k\) on all sufficiently late
intervals.

\begin{claim}\label{cl:avoid-finite-block}
For every positive integer \(m\) there is a \(t_m\geq2\) such that,
for every \(t\geq t_m\), any choice of \(y\) below \(\min J_t\)
extends through \(J_t\) so as to avoid all of \(f^0,\ldots,f^{m-1}\)
on \(J_t\).
\end{claim}

\begin{proof}
Fix \(m\). We first keep only candidates satisfying the maximum bound
in \eqref{eq:avoid-predictor}. Choosing uniformly among them will then
satisfy all \(m\) sum bounds with positive probability.

Given \(n\in J_t\) and \(y\res n=\sigma\), let
\[
 V_n(\sigma)=\{v<q_n:\forall k<m\ f^k_n(\sigma,v)\leq1/h_{i_k}(t)\}.
\]
For each \(k<m\), if at least \(h_{i_k}(t)\) entries exceeded
\(1/h_{i_k}(t)\), their sum alone would exceed \(1\), contradicting
\eqref{eq:predictor-row-sum}. As \(q_n=|J_t|\),
\[
 |V_n(\sigma)|\geq |J_t|-\sum_{k<m}h_{i_k}(t).
\]
Each term of the finite sum is \(o(|J_t|)\), and \(m\) is fixed.
Thus for all sufficiently large \(t\), uniformly in \(n\in J_t\)
and \(\sigma\in\Sigma_n\),
\begin{equation}\label{eq:candidate-count}
 |V_n(\sigma)|\geq |J_t|/2.
\end{equation}

Fix such a \(t\) and any \(y\res\min J_t\). In increasing order of
\(n\in J_t\), choose \(y(n)\) uniformly from \(V_n(y\res n)\).
Every outcome satisfies the maximum bound for all \(k<m\).

Put \(X_k=\sum_{n\in J_t}p_n^{f^k}(y)\) for \(k<m\).
By \eqref{eq:predictor-row-sum} and \eqref{eq:candidate-count},
\[
 \Expect[p_n^{f^k}(y)\mid y\res n=\sigma]
 =\frac{1}{|V_n(\sigma)|}\sum_{v\in V_n(\sigma)}f^k_n(\sigma,v)
 \leq\frac{1}{|V_n(\sigma)|}\leq\frac{2}{|J_t|}.
\]
This bound is independent of \(\sigma\), so averaging over the prefixes
gives \(\Expect[p_n^{f^k}(y)]\leq 2/|J_t|\). Summing over \(J_t\)
yields \(\Expect[X_k]\leq2\). By Markov's inequality and the union bound,
\[
 \Pr\bigl(\exists k<m\ X_k>t^{1/i_k}\bigr)
 \leq\sum_{k<m}\Pr\bigl(X_k>t^{1/i_k}\bigr)
 \leq\sum_{k<m}\frac{2}{t^{1/i_k}}\longrightarrow0 .
\]
For sufficiently large \(t\) this is less than \(1\), so some choice
satisfies both bounds for all \(k<m\). Both estimates are independent
of the initial prefix, so one \(t_m\) works for all prefixes.
\end{proof}

Increase the thresholds in Claim~\ref{cl:avoid-finite-block} if necessary
so that \(t_1<t_2<\cdots\). Choose arbitrary values on \(J_t\) for
\(2\leq t<t_1\). For \(t_m\leq t<t_{m+1}\) use the claim to extend the
prefix already constructed so as to avoid \(f^0,\ldots,f^{m-1}\) on \(J_t\).
The resulting \(y\in\prod\bar q\) satisfies \(f^k R_{t_{k+1}} y\)
for every \(k\).
\end{proof}

Applying Lemma~\ref{lem:avoid-countable} to singletons shows that
\(\mathcal C\) is exactly the set of predictor codes. Thus \(y\in\prod\bar q\)
avoids \(M\) iff \(f R y\) for every predictor \(f\in M\). This verifies
all three assumptions on \((R_j)_j\) in Theorem~\ref{thm:gk}.

\begin{lemma}\label{lem:combine-predictors}
Fix a positive integer \(i\). For each \(t\geq2\) let \(f^{t,k}\),
\(k<m_t\), be predictors of class \(i\). If \(m_t=O(\log^2(t+2))\),
there is a predictor \(F\) of class \(i+1\) such that for every
sufficiently large \(t\), every \(y\in\prod\bar q\) avoiding \(F\)
on \(J_t\) avoids all \(f^{t,k}\), \(k<m_t\), there.
\end{lemma}
\begin{proof}
On \(J_t\) with \(m_t>0\), round half the average of the entries
\(f_n^{t,k}(\sigma,v)\) up to a multiple of \(|J_t|^{-2}\), putting
\[
 F_n(\sigma,v)=|J_t|^{-2}\left\lceil
 \frac{|J_t|^2}{2m_t}\sum_{k<m_t}f_n^{t,k}(\sigma,v)\right\rceil\qquad(n\in J_t).
\]
Use the zero table if \(m_t=0\).

Fix \(n\in J_t\) and \(\sigma\in\Sigma_n\). The row sum is zero for
\(m_t=0\), so assume \(m_t>0\). Rounding adds less than \(|J_t|^{-2}\)
per entry, hence less than \(1/|J_t|\) over all \(q_n=|J_t|\) entries.
Each original row sums to at most \(1\) by \eqref{eq:predictor-row-sum}.
Thus
\[
 \begin{aligned}
 \sum_{v<q_n}F_n(\sigma,v)
 &\leq \frac{1}{2m_t}\sum_{k<m_t}\sum_{v<q_n}f_n^{t,k}(\sigma,v)
       +\frac{q_n}{|J_t|^2}\\
 &\leq \frac{m_t}{2m_t}+\frac{1}{|J_t|}
 =\frac12+\frac{1}{|J_t|}\leq1,
 \end{aligned}
\]
where we used \(|J_t|\geq2\). All entries are nonnegative multiples
of \(|J_t|^{-2}\), so \(F=(i+1,(F_n)_n)\) is a predictor of class \(i+1\).

Rounding upwards gives \(f_n^{t,k}\leq 2m_t F_n\) for every \(k<m_t\).
We check that multiplying the two bounds for \(F\) by \(2m_t\)
eventually gives bounds at least as strong as those required for \(f^{t,k}\).

For the interval sum put
\[
 \epsilon=\frac1i-\frac1{i+1}=\frac1{i(i+1)}>0.
\]
Since \(i\) is fixed, \(m_t=O(\log^2(t+2))\) and
\(\log^2(t+2)=o(t^\epsilon)\) give \(2m_t/t^\epsilon\to0\).
Thus eventually \(2m_t\leq t^\epsilon\) and
\[
 2m_t t^{1/(i+1)}
 \leq t^\epsilon t^{1/(i+1)}
 =t^{\epsilon+1/(i+1)}=t^{1/i}.
\]

For the maximum, \(\epsilon\leq1\) gives \(2m_t\leq t^\epsilon\leq t\leq h_i(t)\).
Multiplying by \(h_i(t)\) and using \(h_i(t)\geq t\geq4\) gives
\[
 2m_t h_i(t)\leq h_i(t)^2\leq 2^{h_i(t)}\leq h_{i+1}(t).
\]
The last inequality was proved just after the definition of \(h_i\).

Thus for sufficiently large \(t\), if \(y\) avoids \(F\) on \(J_t\),
then for each \(k<m_t\),
\[
 \max_{n\in J_t}p_n^{f^{t,k}}(y)\leq\frac{2m_t}{h_{i+1}(t)}\leq\frac1{h_i(t)},\qquad
 \sum_{n\in J_t}p_n^{f^{t,k}}(y)\leq 2m_t t^{1/(i+1)}\leq t^{1/i}.
\]
Hence \(y\) avoids each \(f^{t,k}\) on the same interval.
\end{proof}

\subsection{Probability distributions on finite sets}

We define a family \(\mathcal A\) to express that sufficiently many
candidates remain for the next term \(a\) of a linear predictor.
In the forcing \(\mathbb S\) defined below, we require the set of
candidates satisfying any finite subfamily of the constraints to
belong to \(\mathcal A\).

For example, prescribing error \(\delta\in\{0,1\}\) at \(x\in2^\omega\)
restricts us to \(a\) satisfying \(a\cdot x=\delta\). We put a probability
distribution on the candidates and measure the bias of \(a\cdot x\)
by a Fourier coefficient. We need estimates for two operations.
\begin{itemize}
\item \emph{Conditioning (Lemma~\ref{lem:conditioning}).}
If the restriction retains enough probability, the restricted set
still belongs to \(\mathcal A\). This gives the density argument
for realizing prescribed error patterns.
\item \emph{Mixing (Lemma~\ref{lem:mixture}).}
For countably many members of \(\mathcal A\), we mix their witnessing
sequences of distributions into one sequence giving each set positive
limiting mass. Lemma~\ref{lem:ultralimit} uses this sequence to pass
from agreement on finite intervals to preservation of avoidance.
\end{itemize}

\emph{Fourier coefficients and prediction bias.}
For \(l\in\omega\) identify
\[
\{a\in \mathbb F_2^{(\omega)}:\forall n\ge l\ a(n)=0\}
\]
with the product of \(l\) copies of \(\mathbb F_2\), writing
\(\mathbb F_2^l\) for both.

For a probability measure \(\rho\) on \(\mathbb F_2^l\) write
\(\supp\rho=\{a\in\mathbb F_2^l:\rho(a)>0\}\). For \(I\subseteq\mathbb F_2^l\)
with \(\rho(I)>0\), denote the conditional distribution by
\(\rho(\cdot\mid I)\), where
\[
 \rho(B\mid I)=\frac{\rho(B\cap I)}{\rho(I)},\qquad
 \rho(a\mid I)=\rho(\{a\}\mid I).
\]
For two distributions put
\(\|\rho-\mu\|_1=\sum_{a\in\mathbb F_2^l}|\rho(a)-\mu(a)|\).

For \(a,x\in\mathbb F_2^l\) and positive integers \(r\), use the
\emph{characters} \(\chi_x\) and the \emph{Fourier transform}
\(\widehat\rho\) given by
\[
 \chi_x(a)=(-1)^{a\cdot x},\quad
 \widehat\rho(x)=\sum_{a\in \mathbb F_2^l}\rho(a)\chi_x(a),
\]
\[
 B_\rho(r)=\{x\in \mathbb F_2^l:|\widehat\rho(x)|\geq1/r\},\quad \Count_\rho(r)=|B_\rho(r)|.
\]
The coefficient \(\widehat\rho(x)\) is the probability of \(a\cdot x=0\)
minus that of \(a\cdot x=1\) when \(a\) has distribution \(\rho\).
Thus \(\Count_\rho(r)\) counts the \(x\) for which the absolute bias
is at least \(1/r\). To bound this count independently of \(l\), we
restrict the growth of the bound.

\begin{definition}\label{def:admissible}
A nondecreasing function \(c\colon\mathbb N_+\to\mathbb N_+\) is
\emph{admissible} if \(u(c(r))=o(u(r)^2)\).
\end{definition}

\begin{lemma}\label{lem:selective}
Assume \(\CH\). There is a nonprincipal ultrafilter \(U\) on the
positive integers \(\mathbb N_+\) satisfying
\begin{equation}\label{eq:selective}
 \forall (L_i)_{i\geq1}\in U^\omega\
 \exists\{l_1<l_2<\cdots\}\in U\quad\forall i\geq1\ l_i\in L_i .
\end{equation}
\end{lemma}
\begin{proof}
By \(\CH\), enumerate all sequences of subsets of \(\mathbb N_+\) as
\((L_i^\alpha)_{i\geq1}\), \(\alpha<\omega_1\). Recursively construct
a \(\subseteq^*\)-decreasing sequence \((A_\alpha)_{\alpha<\omega_1}\)
of infinite subsets of \(\mathbb N_+\).

At stage \(\alpha\) take an infinite \(B\subseteq\mathbb N_+\) with
\(B\subseteq^*A_\beta\) for every \(\beta<\alpha\).
If \(B\setminus L_i^\alpha\) is infinite for some \(i\geq1\), put
\(A_\alpha=B\setminus L_i^\alpha\). Otherwise each \(B\cap L_i^\alpha\)
is infinite. Choose \(l_i\in B\cap L_i^\alpha\) successively with
\(l_1<l_2<\cdots\) and put \(A_\alpha=\{l_1,l_2,\ldots\}\).

Define
\[
 U=\{X\subseteq\mathbb N_+:\exists\alpha<\omega_1\quad A_\alpha\subseteq^*X\}.
\]
This family is upward closed, contains all cofinite sets and contains
no finite set. If \(A_\alpha\subseteq^*X\) and \(A_\beta\subseteq^*X'\),
then \(A_{\max\{\alpha,\beta\}}\subseteq^*X\cap X'\), so \(U\) is a filter.

For any \(X\subseteq\mathbb N_+\), consider the stage with
\(L_i^\alpha=X\) for all \(i\). If \(B\setminus X\) is infinite,
\(A_\alpha\) is disjoint from \(X\). Otherwise all \(l_i\) lie in
\(B\cap X\), so \(A_\alpha\subseteq X\). Thus \(U\) contains either
\(X\) or its complement and is a nonprincipal ultrafilter.

Finally, given \((L_i)_{i\geq1}\in U^\omega\), take the stage where
\(L_i^\alpha=L_i\) for every \(i\). Since \(A_\alpha,L_i\in U\),
\(A_\alpha\) cannot be disjoint from any \(L_i\). Its increasing
enumeration therefore satisfies \(l_i\in L_i\) for each \(i\).
\end{proof}

\emph{The family \(\mathcal A\) and its witnesses.}
We carry out the following construction in the intermediate model at
each stage of the iteration. Assume \(\CH\) and fix an ultrafilter \(U\)
as in Lemma~\ref{lem:selective}.

Write \(\lim_U x_l=x\) if \(\{l:x_l\in V\}\in U\) for every neighborhood
\(V\) of \(x\).

\begin{definition}\label{def:fourier-family}
Let \(\mathcal A\) consist of all \(A\subseteq\mathbb F_2^{(\omega)}\)
for which there are \(L\in U\), an admissible \(c\), and probability
measures \(\mu_l\) on \(\mathbb F_2^l\) for \(l\in L\) satisfying
\[
 \supp\mu_l\subseteq A\cap\mathbb F_2^l,\qquad \Count_{\mu_l}\leq c .
\]
Call \((\mu_l)_{l\in L}\) together with \(c\) a \emph{witness} to
\(A\in\mathcal A\).
\end{definition}

The same witness works for any \(A'\) with
\(A\subseteq A'\subseteq\mathbb F_2^{(\omega)}\), so \(\mathcal A\)
is upward closed. For \(B\subseteq\mathbb F_2^{(\omega)}\) write
\(\mu_l(B)=\mu_l(B\cap\mathbb F_2^l)\).

\begin{lemma}\label{lem:admissible-bounds}
Finite sums and products of admissible bounds are admissible.
If \(c\) is admissible and \(v\) is a nondecreasing positive
integer-valued function with \(u(v(r))=u(r)+O(1)\), then \(v\)
and \(c\circ v\) are admissible.
\end{lemma}
\begin{proof}
Recall that
\[
 u(r)=\max(2,\min\{i\in\omega:r\leq 2\uparrow\uparrow(i+1)\}).
\]

Fix admissible \(c,d\colon\mathbb N_+\to\mathbb N_+\). Both \(c+d\)
and \(cd\) are nondecreasing and positive integer-valued, so it remains
to estimate their growth.

For positive integers \(x,y\), put \(s=\max\{u(x),u(y)\}\). Then
\[
 \max\{x+y,xy\}\leq \bigl(2\uparrow\uparrow(s+1)\bigr)^2\leq 2\uparrow\uparrow(s+2).
\]
Also, for \(k=u(x)\) we have \(x\leq 2\uparrow\uparrow(k+1)\), so
\[
 2^x\leq 2^{2\uparrow\uparrow(k+1)}
 =2\uparrow\uparrow(k+2).
\]
Thus \(i=k+1\) satisfies \(2^x\leq 2\uparrow\uparrow(i+1)\).
Since \(u(2^x)\) is the least such \(i\geq2\), we obtain
\begin{equation}\label{eq:tower-height}
 \max\{u(x+y),u(xy)\}\leq s+1,\qquad u(2^x)\leq u(x)+1 .
\end{equation}
Taking \(x=c(r)\) and \(y=d(r)\) in the first inequality gives
\[
 \max\{u(c(r)+d(r)),u(c(r)d(r))\}
 \leq \max\{u(c(r)),u(d(r))\}+1
 =o(u(r)^2).
\]
Thus \(c+d\) and \(cd\) are admissible. Iterating proves the assertion
for finite sums and products.

Now suppose \(u(v(r))=u(r)+O(1)\). Then \(v\) is admissible and
\[
 \frac{u(c(v(r)))}{u(r)^2}
 =\frac{u(c(v(r)))}{u(v(r))^2}\left(\frac{u(v(r))}{u(r)}\right)^2\longrightarrow0 .
\]
Indeed, \(v(r)\to\infty\) and \(u(v(r))/u(r)\to1\), so the first
factor tends to zero by admissibility of \(c\) and the second tends to one.
\end{proof}

For \(C\geq1\) and a positive integer \(k\), \(v(r)=\lceil Cr^k\rceil\)
satisfies the hypothesis of Lemma~\ref{lem:admissible-bounds}.
Indeed, eventually \(r\leq v(r)\leq 2^r\), so by monotonicity and
\eqref{eq:tower-height}, \(u(r)\leq u(v(r))\leq u(2^r)\leq u(r)+1\).

\emph{Squared densities and Fourier coefficients.}
For distributions \(\rho,\mu\) on \(\mathbb F_2^l\) with
\(\supp\rho\subseteq\supp\mu\), write
\[
 D_2(\rho,\mu)=\sum_{a\in\supp\mu}\frac{\rho(a)^2}{\mu(a)}
\]
for the squared \(L^2(\mu)\)-norm of the density of \(\rho\) with
respect to \(\mu\). The next lemma bounds \(\Count_\rho\) in terms
of \(D_2(\rho,\mu)\) and \(\Count_\mu\).

\begin{lemma}\label{lem:l2-fourier}
Suppose \(D_2(\rho,\mu)\leq D\). For every positive integer \(r\),
\begin{equation}\label{eq:l2-fourier}
 \Count_\rho(r)\leq L\,\Count_\mu(L),\qquad L=\lceil 2Dr^2\rceil .
\end{equation}
\end{lemma}
\begin{proof}
We cover \(B_\rho(r)\) by at most \(L\) translates of \(B_\mu(L)\).

Since \(\widehat\rho(0)=\widehat\mu(0)=1\), both sets contain \(0\).
Choose \(x_1\in B_\rho(r)\), then choose \(x_2\) outside
\(x_1+B_\mu(L)\) if any point remains uncovered. In general, choose
\(x_{j+1}\) from
\[
 B_\rho(r)\setminus\bigcup_{i=1}^j\bigl(x_i+B_\mu(L)\bigr)
\]
whenever this set is nonempty. Each translate covers at least its
center, so by finiteness the procedure stops at some \(s\geq1\) with
\[
 B_\rho(r)\subseteq\bigcup_{i=1}^s\bigl(x_i+B_\mu(L)\bigr)
 \quad\text{and hence}\quad
 \Count_\rho(r)\leq s\,\Count_\mu(L).
\]
It remains to show \(s\leq L\).

For \(i<j\) we have \(x_j\notin x_i+B_\mu(L)\). Since subtraction
is addition in \(\mathbb F_2^l\), \(x_i+x_j\notin B_\mu(L)\) whenever
\(i\ne j\). Thus
\[
 |\widehat\rho(x_i)|\geq\frac1r\quad(1\leq i\leq s),\qquad
 |\widehat\mu(x_i+x_j)|<\frac1L\quad(i\ne j).
\]
We compare the mean of a character sum under \(\rho\) with its second moment under \(\mu\).

Choose signs \(\delta_i\in\{-1,1\}\) with
\(\delta_i\widehat\rho(x_i)=|\widehat\rho(x_i)|\) and put
\(F=\sum_{i=1}^s\delta_i\chi_{x_i}\). Then
\[
 \Expect_\rho[F]
 =\sum_{i=1}^s\delta_i\widehat\rho(x_i)
 =\sum_{i=1}^s|\widehat\rho(x_i)|\geq\frac{s}{r}.
\]
Each character squares to \(1\), and
\(\chi_{x_i}(a)\chi_{x_j}(a)=(-1)^{a\cdot(x_i+x_j)}=\chi_{x_i+x_j}(a)\).
In the expansion of \(F^2\) the diagonal terms sum to \(s\).
Each of the other \(s(s-1)\) terms has expectation under \(\mu\)
of absolute value less than \(1/L\), so
\[
 \Expect_\mu[F^2]
 =s+\sum_{i\ne j}\delta_i\delta_j\widehat\mu(x_i+x_j)
 \leq s+\frac{s(s-1)}{L}.
\]

Since \(\supp\rho\subseteq\supp\mu\), Cauchy--Schwarz gives
\[
 \begin{aligned}
 \bigl(\Expect_\rho[F]\bigr)^2
 &=\left(\sum_{a\in\supp\mu}
     \frac{\rho(a)}{\sqrt{\mu(a)}}\,\sqrt{\mu(a)}F(a)\right)^2\\
 &\leq\left(\sum_{a\in\supp\mu}\frac{\rho(a)^2}{\mu(a)}\right)
       \left(\sum_{a\in\supp\mu}\mu(a)F(a)^2\right)
 =D_2(\rho,\mu)\,\Expect_\mu[F^2].
 \end{aligned}
\]
Combining these estimates with \(D_2(\rho,\mu)\leq D\) and
\(L\geq2Dr^2\) gives
\[
 \frac{s^2}{r^2}
 \leq D\left(s+\frac{s(s-1)}{L}\right)
 \leq Ds+\frac{D}{L}s^2
 \leq Ds+\frac{s^2}{2r^2}.
\]
Thus \(s^2/(2r^2)\leq Ds\). Since \(s>0\), we get \(s\leq2Dr^2\leq L\), proving \eqref{eq:l2-fourier}.
\end{proof}

\begin{lemma}\label{lem:conditioning}
Let \((\mu_l)_{l\in L},c\) witness \(A\in\mathcal A\), and let
\(B\subseteq\mathbb F_2^{(\omega)}\). If for some \(\delta>0\)
\[
 L'=\{l\in L:\mu_l(B)\geq\delta\}\in U,
\]
then \(A\cap B\in\mathcal A\). In particular, for every \(B\) at least
one of \(A\cap B\) and \(A\setminus B\) belongs to \(\mathcal A\).
\end{lemma}
\begin{proof}
For \(l\in L'\) put \(\nu_l=\mu_l(\cdot\mid B)\). Then
\[
 D_2(\nu_l,\mu_l)
 =\sum_{a\in B\cap\supp\mu_l}\frac{\mu_l(a)}{\mu_l(B)^2}
 =\frac1{\mu_l(B)}\leq\frac1\delta .
\]
By Lemma~\ref{lem:l2-fourier}, taking \(v(r)=\lceil 2r^2/\delta\rceil\)
gives \(\Count_{\nu_l}(r)\leq v(r)c(v(r))\). This bound is admissible
by Lemma~\ref{lem:admissible-bounds}. Since
\(\supp\nu_l\subseteq A\cap B\cap\mathbb F_2^l\), the bound together
with \((\nu_l)_{l\in L'}\) witnesses \(A\cap B\in\mathcal A\).

Since \(\mu_l(A\cap B)+\mu_l(A\setminus B)=1\) on \(L\), one of the
two sets has mass at least \(1/2\) on a member of the ultrafilter \(U\).
Apply the first part with \(\delta=1/2\).
\end{proof}

\begin{lemma}\label{lem:mixture}
Let \(A,A_j\subseteq\mathbb F_2^{(\omega)}\) for \(j\geq1\), with
\(A\cap A_j\in\mathcal A\) for every \(j\). There is a witness
\((\mu_l)_{l\in L},c\) to \(A\in\mathcal A\) such that
\[
 \forall j\geq1\quad \lim_{l\to U}\mu_l(A_j)>0.
\]
\end{lemma}
\begin{proof}
We mix witnesses for the \(A\cap A_j\) with positive weights. To keep
the bound admissible, we first specify how many distributions to consider
at each \(r\), then choose the weights accordingly.

Choose a witness for each \(A\cap A_j\) with domain \(L_j\in U\).
Set \(L=L_1\). For \(l\in L\cap L_j\) let \(\nu_l^j\) be the distribution
of the \(j\)-th witness, and for \(l\in L\setminus L_j\) use the first
witness instead. The sum \(c_j\) of their two bounds is admissible and
\(\Count_{\nu_l^j}\leq c_j\) on \(L\).

Put \(C_m(r)=\sum_{i=1}^m c_i(2r)\). By Lemma~\ref{lem:admissible-bounds}
each \(C_m\) is admissible. Choose \(1=r_1<r_2<\cdots\) so that for
\(m\geq2\) and \(r\geq r_m\), \(u(C_m(r))\leq u(r)^2/m\).
Set \(b(r)=m\) for \(r_m\leq r<r_{m+1}\).
Since \(b\) and every \(c_j\) are nondecreasing, so is
\(c(r)=C_{b(r)}(r)=\sum_{j=1}^{b(r)}c_j(2r)\). For \(r\geq r_2\),
\(r\geq r_{b(r)}\) gives \(u(c(r))/u(r)^2\leq1/b(r)\to0\).
Thus \(c\) is admissible.

Using these thresholds, put
\[
 d_0=1,\qquad d_m=\frac{2^{-m}}{r_{m+1}}\ (m\geq1),\qquad
 \alpha_j=d_{j-1}-d_j,\qquad \mu_l=\sum_{j\geq1}\alpha_j\nu_l^j.
\]
The weights are positive and sum to \(1\), so \(\mu_l\) is a probability
distribution supported on \(A\cap\mathbb F_2^l\). For \(l\in L\cap L_j\),
\(\nu_l^j(A_j)=1\), giving \(\lim_U\mu_l(A_j)\geq\alpha_j>0\).

Fix \(l\in L\) and \(r\geq1\), and let \(m=b(r)\). Since
\(|\widehat{\nu_l^j}(x)|\leq1\) and \(\sum_{j>m}\alpha_j=d_m\leq1/(2r)\),
\[
 |\widehat\mu_l(x)|\leq\sum_{j\leq m}\alpha_j|\widehat{\nu_l^j}(x)|+\frac1{2r}.
\]
If \(x\notin\bigcup_{j\leq m}B_{\nu_l^j}(2r)\), then
\(|\widehat{\nu_l^j}(x)|<1/(2r)\) for \(j\leq m\). Hence
\[
 |\widehat\mu_l(x)|
 <\frac1{2r}\sum_{j\leq m}\alpha_j+\frac1{2r}
 \leq\frac1r,
\]
so \(x\notin B_{\mu_l}(r)\). Thus \(B_{\mu_l}(r)\subseteq\bigcup_{j\leq m}B_{\nu_l^j}(2r)\),
giving the admissible bound \(\Count_{\mu_l}(r)\leq\sum_{j=1}^{b(r)}c_j(2r)=c(r)\).
\end{proof}

\subsection{Updating the distributions}

Suppose each candidate \(a\in\mathbb F_2^l\) comes with finitely many
predictors that \(y\) must avoid. As we read \(y\), we delete candidates
for which avoidance fails and redistribute their mass among the remaining
ones. We want to preserve the mass of a designated set \(A\) and keep an
admissible bound on the number of large Fourier coefficients. A single
auxiliary predictor anticipates which choices at each coordinate would
change the distribution too much.

\begin{lemma}\label{lem:finite}
Fix an admissible bound \(c\) and a finite sequence \((i_k)_{k<m}\) of
positive integers. Put \(c'(r)=80r^3c(80r^3)\). There are integers
\(b_*\geq2\) and \(i_*\geq1\), depending only on \(c\) and \((i_k)_{k<m}\),
with the following property.

Let \(b\geq b_*\) and \(l\in\omega\). Let \(\mu\) be a probability
distribution on \(\mathbb F_2^l\) with \(\Count_\mu\leq c\), and let
\(A\subseteq\mathbb F_2^l\). For each \(a\in\mathbb F_2^l\) and \(k<m\)
let \(f^{a,k}\) be a predictor of class \(i_k\). There is an auxiliary
predictor \(P\) of class \(i_*\) such that for every \(y\) with \(P R_b y\)
there is a probability distribution \(\nu\) on \(\mathbb F_2^l\) with
\[
 \nu(A)=\mu(A),\qquad \Count_\nu\leq c',\qquad
 \supp\nu\subseteq\{a\in\supp\mu:\forall k<m\ f^{a,k} R_b y\}.
\]
\end{lemma}
\begin{proof}
By Lemma~\ref{lem:admissible-bounds}, \(c'\) is admissible.
For \(m=0\) take \(b_*=2\), \(i_*=1\), the zero predictor of class \(1\),
and \(\nu=\mu\). Assume \(m\geq1\) and put \(d=\max_{k<m}i_k\),
\(\gamma=1/d\).

\emph{Choosing the threshold \(b_*\).}
Set \(i_*=4d+4\). For each interval \(J_t\) put
\[
 H=H(t)=2^t h_d(t),\qquad w=w(t)=2^{\lceil H(t)t^{\gamma/2}\rceil}.
\]
Since \(h_d\) is nondecreasing, \(H(t+1)\geq2H(t)\). Hence
\(H(t+1)(t+1)^{\gamma/2}\geq2H(t)t^{\gamma/2}\geq H(t)t^{\gamma/2}+1\).
Even after rounding up, the exponent increases by at least one, so
\(w(t+1)\geq2w(t)\). Put \(L_t=2w(t)^3\) and \(N_t=2^{1+L_t c(L_t)}\).
The latter bounds the number of cells in the partition of the support
at each coordinate. Choose \(b_*\geq2\) so that for every \(t\geq b_*\),
\begin{equation}\label{eq:update-threshold}
 \begin{aligned}
 (t+1)\log 2+128mH(t)t^{1/i_*}&<\log w(t),\\
 400N_t mH(t)w(t)&\leq h_{i_*}(t),\\
 5\log w(t)&\leq H(t)t^\gamma/2.
 \end{aligned}
\end{equation}
The first and third inequalities hold eventually since
\(1/i_*<\gamma/2<\gamma\) and
\(\log w(t)=\lceil H(t)t^{\gamma/2}\rceil\log 2\).
For the second, put \(s=u(t)\). Since
\(h_d(t)=2\uparrow\uparrow(s^{d+1}+1)\), \(u(h_d(t))=s^{d+1}\).
By \eqref{eq:tower-height}, \(u(2^t)\leq s+1\), so
\[
 u(H(t))\leq\max\{s+1,s^{d+1}\}+1=s^{d+1}+1.
\]
Since \(\gamma/2\leq1\) and \(H(t)t\) is an integer,
\(\lceil H(t)t^{\gamma/2}\rceil\leq H(t)t\). By monotonicity and
\eqref{eq:tower-height},
\[
 u(w(t))\leq u(H(t)t)+1\leq\max\{u(H(t)),s\}+2\leq s^{d+1}+3.
\]
Applying the product estimate in \eqref{eq:tower-height} three times to
\(L_t=2w(t)^3\) gives \(u(L_t)\leq u(w(t))+3\leq s^{d+1}+6\).
Since \(L_t\to\infty\), admissibility gives
\(u(c(L_t))=o(u(L_t)^2)=o(s^{2d+2})\). Applying \eqref{eq:tower-height}
to \(N_t=2^{1+L_t c(L_t)}\) yields
\[
 u(N_t)\leq u(1+L_t c(L_t))+1
 \leq\max\{u(L_t),u(c(L_t))\}+3=O(s^{2d+2}).
\]
As \(m\) is fixed, three more applications of the product estimate give
\[
 u(400N_t mH(t)w(t))
 \leq\max\{u(400m),u(N_t),u(H(t)),u(w(t))\}+3
 =O(s^{2d+2}).
\]
Since \(s\to\infty\) and \(2d+2<i_*+1=4d+5\), eventually
\(u(400N_t mH(t)w(t))<s^{i_*+1}\). The second inequality follows from
the definition of \(h_{i_*}\). Thus we can fix \(b_*\) before choosing
\(l,\mu,A\) or the predictors \(f^{a,k}\). Given any \(b\geq b_*\),
we construct \(P\), using zero tables for \(t<b\).

\emph{Quantities controlled during the updates.}
Count each coordinate update and each update at the end of an interval
as one step. Write \(\rho_j\) for the distribution after \(j\) updates
and \(U_{a,j}\) for the product attached to each \(a\in\supp\rho_j\).
These depend on the prefix of \(y\) read so far. At the start of \(J_b\)
put \(\rho_0=\mu\) and \(U_{a,0}=1\) for \(a\in\supp\mu\).
Let \(j_t\) be the update count at the start of \(J_t\) and \(e_t\)
the count just after its last coordinate update. Thus
\[
 j_b=0,\qquad e_t=j_t+|J_t|,\qquad j_{t+1}=e_t+1.
\]
At each coordinate we multiply the product by a factor determined by
the weights. At the end of the interval we carry it over unchanged.
Let \(I\) range over the members of \(\{A,\mathbb F_2^l\setminus A\}\)
of positive \(\mu\)-mass, and let \(I(a)\) contain \(a\). As the support
shrinks, we preserve the mass of each \(I\) and keep \(\rho_j(a)\)
and \(U_{a,j}\) nondecreasing at surviving points.

Combine the squared density and the products in the sum
\[
 Z_j=\sum_{a\in\supp\rho_j} Z_{a,j},\qquad
 Z_{a,j}=\frac{\rho_j(a)^2 U_{a,j}}{\mu(a)\mu(I(a))},\qquad
 \tau_j(a)=\frac{Z_{a,j}}{Z_j}.
\]
Initially \(Z_0\) is the number of positive-mass sets \(I\), at most \(2\).
Since \(\rho_j(a)\geq\mu(a)\) and \(U_{a,j}\geq1\) on the support,
\begin{equation}\label{eq:update-control}
 D_2(\rho_j,\mu)\leq Z_j,\qquad
 \sum_{a\in I\cap\supp\rho_j}\rho_j(a\mid I)U_{a,j}\leq Z_j .
\end{equation}
Indeed, for \(a\in I\cap\supp\rho_j\),
\(\rho_j(a\mid I)U_{a,j}=\rho_j(a)U_{a,j}/\mu(I)\leq Z_{a,j}\).
The first bound controls the number of large Fourier coefficients.
The second uniformly bounds the proportion of mass removed from each
\(I\) at the end of an interval, even when \(\mu(I)\) is small.

\emph{Constructing the auxiliary predictor.}
We define the tables of \(P\) and the updates recursively from prefixes
of \(y\). If the maximum or running sum for \(P\) exceeds its bound in
\eqref{eq:avoid-predictor} during \(J_t\), stop updating along all
branches extending that prefix and use zero tables thereafter.
On all other prefixes we arrange the following.
\begin{itemize}
\item Just before updating coordinate \(n\in J_t\), let
\(j=j_t+n-\min J_t\). Then \(\log Z_{j+1}-\log Z_j\) is at most
\(64mH(t)P_n(y\res n,y(n))\).
\item The update at the end of the interval gives \(Z_{j_{t+1}}\leq2Z_{e_t}\).
\end{itemize}
If all updates so far satisfy these bounds, then for \(j_t\leq j\leq j_{t+1}\),
\begin{equation}\label{eq:update-budget}
 \log Z_j\leq(t+1)\log 2+64m\sum_{s=b}^t H(s)s^{1/i_*}
 \leq(t+1)\log 2+128mH(t)t^{1/i_*}<\log w(t).
\end{equation}
We used the interval sum bound for \(P\), then \(H(s+1)\geq2H(s)\),
and finally the first inequality of \eqref{eq:update-threshold}.

\emph{The partition and table at each coordinate.}
Let \(n\in J_t\), suppose the updates for \(\sigma=y\res n\) are complete,
and put \(j=j_t+n-\min J_t\). Partition \(\supp\rho_j\) according to
\(I(a)\) and the values of \(\chi_x(a)\) for all \(x\in B_{\rho_j}(w)\).
Recompute this partition at each coordinate. Write \(C\) for a cell,
\(N\) for the number of cells, and \(C(a)\) for the cell containing \(a\).
By \eqref{eq:update-control} and \eqref{eq:update-budget},
\(D_2(\rho_j,\mu)\leq w\). Lemma~\ref{lem:l2-fourier} with \(r=w\) gives
\[
 \Count_{\rho_j}(w)\leq L_t c(L_t),\qquad N\leq 2^{1+L_t c(L_t)}=N_t.
\]
Thus \(400NmHw\leq h_{i_*}(t)\) by the second inequality of
\eqref{eq:update-threshold}.

For each \(v<q_n=|J_t|\) put
\[
 g_{a,n}(v)=H\sum_{k<m} f^{a,k}_n(\sigma,v),\qquad
 B_v=\{a\in\supp\rho_j:g_{a,n}(v)>1\},\qquad
 p_C(v)=\rho_j(B_v\mid C).
\]
We delete \(B_v\) if \(v\) is chosen. Since \(\sum_v g_{a,n}(v)\leq mH\),
each \(a\) belongs to at most \(mH\) sets \(B_v\). Averaging within
\(C\) gives \(\sum_v p_C(v)\leq mH\). Define
\[
 \begin{aligned}
 W(v)&=\sum_{a\in\supp\rho_j}\tau_j(a)\bigl(g_{a,n}(v)+p_{C(a)}(v)\bigr),\\
 G(v)&=\frac{W(v)}{4mH}+\frac{1}{2NmH}\sum_C p_C(v),\qquad
 P_n(\sigma,v)=|J_t|^{-2}\left\lceil |J_t|^2 G(v)/2\right\rceil
 \end{aligned}.
\]
The first term of \(G(v)\) weights points by their contributions to
\(Z_j\), and the second treats all cells equally.
Since \(\sum_v W(v)\leq2mH\), we have \(\sum_v G(v)\leq1\), so the row
sum for \(P\) is at most \(1/2+1/|J_t|\).
Writing \(P(v)=P_n(\sigma,v)\), we obtain
\begin{equation}\label{eq:aux-bounds}
 W(v)\leq8mH P(v),\qquad p_C(v)\leq4NmH P(v).
\end{equation}

\emph{Updating at a coordinate.}
Let \(v=y(n)\) and suppose the avoidance bounds for \(P\) still hold
after reading \(v\). Since \(P(v)\leq1/h_{i_*}(t)\), \eqref{eq:aux-bounds}
gives for every cell \(C\)
\[
 p_C(v)\leq\frac{4NmH}{h_{i_*}(t)}\leq\frac1{100w}.
\]
Thus we can remove \(B_v\) while preserving the mass of each cell.
Set \(\supp\rho_{j+1}=\supp\rho_j\setminus B_v\) and at surviving points put
\[
 \rho_{j+1}(a)=\frac{\rho_j(a)}{1-p_{C(a)}(v)},\qquad U_{a,j+1}=U_{a,j}(1+g_{a,n}(v)).
\]
Then \(Z_{a,j+1}/Z_{a,j}=(1+g_{a,n}(v))/(1-p_{C(a)}(v))^2\).
For \(0\leq g\leq1\) and \(0\leq p\leq1/2\) we have
\((1+g)/(1-p)^2-1\leq8(g+p)\). Deleted points decrease the sum, so
\begin{equation}\label{eq:update-growth}
 \log\frac{Z_{j+1}}{Z_j}\leq\frac{Z_{j+1}-Z_j}{Z_j}\leq8W(v)\leq64mH P(v).
\end{equation}
This proves the coordinate growth bound. In each cell the removed mass
equals the mass added to the surviving points, so
\(\|\rho_{j+1}-\rho_j\|_1=2\rho_j(B_v)\leq1/(50w)\).
For \(x\in B_{\rho_j}(w)\), \(\chi_x\) is constant on each cell, giving
\(\widehat{\rho_{j+1}}(x)=\widehat{\rho_j}(x)\).

\emph{Updating at the end of an interval.}
For each \(a\in\supp\rho_{e_t}\), every \(n\in J_t\) and \(k<m\) satisfy
\[
 f^{a,k}_n(y\res n,y(n))\leq1/H\leq1/h_{i_k}(t).
\]
Remove the points violating the interval sum bound, namely
\[
 B=\left\{a\in\supp\rho_{e_t}:\exists k<m\quad
 \sum_{n\in J_t}f^{a,k}_n(y\res n,y(n))>t^{1/i_k}\right\}.
\]
For \(a\in B\) we have \(g_{a,n}(y(n))\leq1\) at every coordinate,
and some \(k<m\) witnesses the violation. Thus
\[
 \log U_{a,e_t}\geq\sum_{n\in J_t}\log(1+g_{a,n}(y(n)))
 \geq\frac12\sum_{n\in J_t}g_{a,n}(y(n))
 >\frac H2 t^{1/i_k}\geq\frac H2 t^\gamma .
\]
By \eqref{eq:update-growth}, \eqref{eq:update-budget} holds through the
last coordinate. Hence \eqref{eq:update-control} gives for every \(I\)
\[
 p_I=\rho_{e_t}(B\mid I)\leq Z_{e_t} e^{-Ht^\gamma/2}
 \leq w e^{-Ht^\gamma/2}\leq w^{-4}.
\]
The last step uses the third inequality of \eqref{eq:update-threshold}.
Set \(\supp\rho_{j_{t+1}}=\supp\rho_{e_t}\setminus B\) and at surviving
points put
\[
 \rho_{j_{t+1}}(a)=\frac{\rho_{e_t}(a)}{1-p_{I(a)}},\qquad U_{a,j_{t+1}}=U_{a,e_t}.
\]
Then \(\|\rho_{j_{t+1}}-\rho_{e_t}\|_1\leq2w^{-4}\) and
\(Z_{j_{t+1}}\leq(1-w^{-4})^{-2}Z_{e_t}\leq2Z_{e_t}\).
This completes the induction and defines \(P\) on every prefix.

\emph{Fourier coefficients of the limiting distribution.}
Suppose \(P R_b y\). Each mass is nondecreasing until deletion and
zero thereafter. Since \(\mathbb F_2^l\) is finite,
\(\nu=\lim_{j\to\infty}\rho_j\) exists. Each update preserves the
mass of \(A\), so \(\nu(A)=\mu(A)\). Every \(a\in\supp\nu\) satisfies
\(f^{a,k} R_b y\) for all \(k<m\).

Fix \(r\geq1\) and take the least \(t_0\geq b\) with \(w(t_0)\geq10r\).
Write \(\rho_*=\rho_{j_{t_0}}\) for the distribution at the start of
\(J_{t_0}\). If \(t_0=b\), then \(\rho_*=\mu\). Otherwise
\eqref{eq:update-control} and \eqref{eq:update-budget} at the end of
the preceding interval give \(D_2(\rho_*,\mu)\leq w(t_0-1)<10r\).
In either case \(D_2(\rho_*,\mu)\leq10r\).

Each coordinate update preserves coefficients of absolute value at least
\(1/w(t)\) and changes the others by at most
\(\|\rho_{j+1}-\rho_j\|_1\leq1/(50w(t))\). Hence
\[
 |\widehat{\rho_{j+1}}(x)|\leq\max\{|\widehat{\rho_j}(x)|,2/w(t)\}.
\]
Iterating this estimate, even though we repartition at each coordinate,
we need only sum the changes at interval ends to obtain
\[
 |\widehat\nu(x)|\leq
 \max\{|\widehat{\rho_*}(x)|,2/w(t_0)\}+2\sum_{t\geq t_0}w(t)^{-4}.
\]
Since \(w(t+1)\geq2w(t)\), the last term is less than \(1/(2r)\),
and \(2/w(t_0)<1/(2r)\). Thus \(B_\nu(r)\subseteq B_{\rho_*}(2r)\).
Applying Lemma~\ref{lem:l2-fourier} to \(\rho_*,\mu\) with \(D=10r\) gives
\[
 \Count_\nu(r)\leq \Count_{\rho_*}(2r)\leq80r^3\,\Count_\mu(80r^3)\leq c'(r).
\]
\end{proof}

\subsection{From agreement on finite intervals to preservation}

\begin{lemma}\label{lem:ultralimit}
Let \(M\prec H(\theta)\) be countable and contain the parameters above.
Let \(m\in\omega\), and take in \(M\) a set \(A\subseteq\mathbb F_2^{(\omega)}\)
and families of predictors \((f^{a,k})_{a\in\mathbb F_2^{(\omega)},k<m}\)
and \((f^{*,k})_{k<m}\), with \(f^{a,k}\) and \(f^{*,k}\) of the
same class for every \(a,k\). For \(b\geq2\) put
\[
 A_b=\{a \in \mathbb F_2^{(\omega)}:\forall k<m\ \forall t\in[2,b)\
                             f^{a,k}\res J_t=f^{*,k}\res J_t\}.
\]
Suppose \(y\in\omega^\omega\) avoids \(M\) and \(A\cap A_b\in\mathcal A\)
for every \(b\geq2\). For any \((j_k)_{k<m}\in\omega^m\), if
\(f^{*,k} R_{j_k} y\) for every \(k<m\), then
\[
 A\cap\{a:\forall k<m\ f^{a,k} R_{j_k} y\}\in\mathcal A.
\]
\end{lemma}
\begin{proof}
Work first in \(M\). By Lemma~\ref{lem:mixture} take a witness
\((\mu_l)_{l\in L},c\) to \(A\in\mathcal A\) with
\(\lim_U\mu_l(A_b)>0\) for all \(b\geq2\). Let \(i_k\) be the class
of \(f^{*,k}\). Fix \(b_*,i_*\) from Lemma~\ref{lem:finite} for
\(c\) and \((i_k)_{k<m}\), and put
\[
 b_j=b_*+2^j\qquad(j\geq1).
\]
Apply Lemma~\ref{lem:finite} with \(b=b_j\geq b_*\) to \(\mu_l\)
and \(A_{b_j}\cap\mathbb F_2^l\) to obtain an auxiliary predictor
\(P^{l,j}\) of class \(i_*\). Since there are finitely many tables
on each interval, taking their \(U\)-limits defines a predictor
\(P^{*,j}\) of the same class by
\[
 P^{*,j}\res J_t=\lim_{l\to U}P^{l,j}\res J_t .
\]
For \(j\geq1\) set
\[
 \delta_j=\frac12\lim_{l\to U}\mu_l(A_{b_j}).
\]
Since \(b_j\geq2\), the witness from Lemma~\ref{lem:mixture} gives \(\delta_j>0\).

For \(j\geq1\) and \(t\geq2\) put
\[
 E_{j,t}=\{l\in L:P^{l,j}\res J_t=P^{*,j}\res J_t\},\qquad
 F_j=\{l\in L:\mu_l(A_{b_j})\geq\delta_j\}.
\]
Exactly one cell of the finite partition of \(L\) by the value of
\(P^{l,j}\res J_t\) belongs to \(U\). Its value is the limit
\(P^{*,j}\res J_t\), so \(E_{j,t}\in U\). Since the \(U\)-limit of
\(\mu_l(A_{b_j})\) is \(2\delta_j\) and \(\delta_j>0\),
\[
 \{l\in L:|\mu_l(A_{b_j})-2\delta_j|<\delta_j\}\in U .
\]
This set is contained in \(F_j\), so \(F_j\in U\).

For \(i\geq1\) put
\[
 L_i=\bigcap_{j=1}^i\left(F_j\cap\bigcap_{t=2}^{b_i}E_{j,t}\right).
\]
Both indices range over finite sets, so \(L_i\in U\) by closure under
finite intersections. By \eqref{eq:selective}, choose
\(\{l_1<l_2<\cdots\}\in U\) with \(l_i\in L_i\) for each \(i\).

On \(J_t\) combine the tables
\[
 P^{*,j}\res J_t\quad(b_j\leq t),\qquad
 P^{l_i,j}\res J_t\quad(1\leq j\leq i,\ b_i<t).
\]
If \(b_j\leq t\), then \(2^j\leq t\), so \(j\leq d_t:=\lfloor\log_2t\rfloor\).
Similarly \(b_i<t\) implies \(i\leq d_t\). Thus the number of tables
is at most
\[
 d_t+\sum_{i=1}^{d_t}i=d_t+\frac{d_t(d_t+1)}2=O(\log^2(t+2)).
\]
Lemma~\ref{lem:combine-predictors} combines these tables into a single
predictor \(F\). This completes the construction in \(M\).

Since \(F\in M\) and \(y\) avoids \(M\), \(y\) avoids \(F\) on every
sufficiently late interval. By Lemma~\ref{lem:combine-predictors} there
is a \(t_0\) such that on every \(J_t\) with \(t\geq t_0\), \(y\) avoids
both kinds of tables,
\begin{itemize}
\item \(P^{*,j}\res J_t\) for all \(j\geq1\) with \(b_j\leq t\),
\item \(P^{l_i,j}\res J_t\) for all pairs with \(1\leq j\leq i\) and \(b_i<t\).
\end{itemize}
Fix \(j\) with \(b_j\geq t_0\). Then \(P^{l_i,j}R_{b_j}y\) for all
\(i\geq j\). Indeed, for \(b_j\leq t\leq b_i\) the table agrees with
that of \(P^{*,j}\) since \(l_i\in L_i\), and for \(t>b_i\) the table
of \(P^{l_i,j}\) itself was included.

Put \(A'=A\cap\{a:\forall k<m\ f^{a,k} R_{b_j} y\}\).
For each \(i\geq j\), since \(P^{l_i,j}R_{b_j}y\), the distribution
\(\nu_i\) from Lemma~\ref{lem:finite} satisfies
\[
 \supp\nu_i\subseteq A'\cap\mathbb F_2^{l_i},\qquad
 \Count_{\nu_i}\leq c',\qquad \nu_i(A_{b_j})=\mu_{l_i}(A_{b_j})\geq\delta_j.
\]
Since \(c'\) is independent of \(i\) and \(\{l_i:i\geq j\}\in U\),
these distributions witness \(A'\in\mathcal A\). Apply
Lemma~\ref{lem:conditioning} with \(\delta=\delta_j\) to obtain
\(A'\cap A_{b_j}\in\mathcal A\). Fix \(a\in A'\cap A_{b_j}\) and \(k<m\).
For \(\max(2,j_k)\leq t<b_j\), \(y\) avoids \(f^{a,k}\) on \(J_t\)
by agreement with \(f^{*,k}\), and for \(t\geq b_j\) by definition of
\(A'\). Thus \(f^{a,k}R_{j_k}y\), and the conclusion follows by upward
closure of \(\mathcal A\).
\end{proof}

\subsection{The iterand}

Put
\[
 \mathcal B_*=\bigl\{\{a\in \mathbb F_2^{(\omega)}\setminus\{0\}:a\res k=0\}:k\in\omega\bigr\}
\]
and define the forcing \(\mathbb S\) by
\[
 \mathbb S=\left\{p=(\mathcal B_s^p)_{s\in(\mathbb F_2^{(\omega)})^{<\omega}}\ \middle|\
 \begin{array}{l}
 \text{for every }s\in \bigl(\mathbb F_2^{(\omega)}\bigr)^{<\omega}\\
 \quad\mathcal B_s^p\in[\mathcal P(\mathbb F_2^{(\omega)})]^{\leq\aleph_0},\\
 \quad\mathcal B_*\subseteq\mathcal B_s^p,\\
 \quad\forall\mathcal F\in[\mathcal B_s^p]^{<\omega}\quad
       \bigcap\mathcal F\in\mathcal A
 \end{array}\right\}.
\]
The order is given by
\[
 q\leq p\quad\Longleftrightarrow\quad
 \forall s\in \bigl(\mathbb F_2^{(\omega)}\bigr)^{<\omega}\quad\mathcal B_s^p\subseteq\mathcal B_s^q.
\]

\begin{lemma}\label{lem:s-initial}
The constant sequence assigning \(\mathcal B_*\) to every
\(s\in(\mathbb F_2^{(\omega)})^{<\omega}\) is a condition in \(\mathbb S\).
\end{lemma}
\begin{proof}
Since \(\mathcal B_*\) is countable, it suffices to check that its
finite intersections belong to \(\mathcal A\). For a nonempty finite
subfamily, taking the largest corresponding \(k\) gives the intersection
\(\{a\in\mathbb F_2^{(\omega)}\setminus\{0\}:a\res k=0\}\).

For \(\ell>k\) let \(V=\{a\in\mathbb F_2^\ell:a\res k=0\}\),
\(N=|V|=2^{\ell-k}\), and take the uniform distribution \(\mu\) on
\(V\setminus\{0\}\). For \(x\in\mathbb F_2^k\), every \(a\in V\)
satisfies \(a\cdot x=0\), so \(\sum_{a\in V}\chi_x(a)=N\).
For \(x\in\mathbb F_2^\ell\setminus\mathbb F_2^k\), choose \(k\leq i<\ell\)
with \(x(i)=1\). Let \(e_i\) be the \(i\)-th unit vector and partition
\(V\) into pairs \(a,a+e_i\). Since
\[
 \chi_x(a+e_i)=(-1)^{a\cdot x+x(i)}=-\chi_x(a),
\]
the terms cancel in pairs and \(\sum_{a\in V}\chi_x(a)=0\).
In both cases, removing \(\chi_x(0)=1\) and averaging the remaining
\(N-1\) terms gives
\[
 \widehat\mu(x)=\frac{\sum_{a\in V}\chi_x(a)-1}{N-1}
 =\begin{cases}1& (x\in \mathbb F_2^k),\\ -1/(N-1)& (x\in \mathbb F_2^\ell\setminus \mathbb F_2^k).\end{cases}
\]
Thus \(\Count_\mu(r)=2^k\) for \(r<N-1\), while for \(r\geq N-1\),
\(\Count_\mu(r)=2^\ell=2^kN\leq2^k(r+1)\). This bound is admissible
by \eqref{eq:tower-height}. Since \(\{\ell:\ell>k\}\in U\), the intersection
belongs to \(\mathcal A\). The empty intersection follows by upward closure.
\end{proof}

\begin{lemma}\label{lem:s-sigma-closed}
The forcing \(\mathbb S\) is \(\sigma\)-closed.
\end{lemma}
\begin{proof}
Given a decreasing sequence \(p_0\geq p_1\geq\cdots\) in \(\mathbb S\),
put for each \(s\in(\mathbb F_2^{(\omega)})^{<\omega}\)
\[
 \mathcal B_s^q=\bigcup_{n\in\omega}\mathcal B_s^{p_n}.
\]
This family is countable and contains \(\mathcal B_*\). Since the
families increase with \(n\), any finite \(\mathcal F\subseteq\mathcal B_s^q\)
is contained in some \(\mathcal B_s^{p_n}\), so \(\bigcap\mathcal F\in\mathcal A\).
Thus \(q=(\mathcal B_s^q)_s\) is a condition below every \(p_n\).
\end{proof}

Write \(V\) for the ground model of this stage and let \(G\) be
\(\mathbb S\)-generic over \(V\). For each \(s\in(\mathbb F_2^{(\omega)})^{<\omega}\)
collect the sets specified at \(s\) by conditions in \(G\) and close
under finite intersections and supersets. In \(V[G]\) put
\[
 \mathcal B_s^G=\bigcup_{p\in G}\mathcal B_s^p,\qquad
 D_s=\left\{B\subseteq \mathbb F_2^{(\omega)}:\exists\mathcal F\in[\mathcal B_s^G]^{<\omega}
 \quad\bigcap\mathcal F\subseteq B\right\}.
\]

\begin{lemma}\label{lem:generic-ultrafilters}
For each \(s\in(\mathbb F_2^{(\omega)})^{<\omega}\), \(D_s\) is a
nonprincipal ultrafilter on \(\mathbb F_2^{(\omega)}\) and \(D_s\subseteq\mathcal A\).
\end{lemma}
\begin{proof}
Fix \(s\) and a finite \(\mathcal F\subseteq\mathcal B_s^G\).
For each \(B\in\mathcal F\) choose \(p_B\in G\) with \(B\in\mathcal B_s^{p_B}\).
By directedness some \(q\in G\) extends all the \(p_B\). Thus
\(\mathcal F\subseteq\mathcal B_s^q\), giving \(\bigcap\mathcal F\in\mathcal A\).
This intersection is nonempty since it contains the support of a
probability distribution. Hence \(\varnothing\notin D_s\). Intersecting
two finite intersections gives another one, and \(D_s\) is upward closed
and contains the whole space. Thus \(D_s\) is a filter.

For finite \(K\subseteq\mathbb F_2^{(\omega)}\), choose \(k\) with the
supports of all \(a\in K\) contained in \([0,k)\). Then
\[
 \{a\in \mathbb F_2^{(\omega)}\setminus\{0\}:a\res k=0\}\subseteq \mathbb F_2^{(\omega)}\setminus K .
\]
The left side belongs to \(\mathcal B_*\subseteq\mathcal B_s^G\), so
the complement of \(K\) belongs to \(D_s\). Thus \(D_s\) contains no
finite set.

Fix \(B\subseteq\mathbb F_2^{(\omega)}\). By \(\sigma\)-closure,
\(B\in V\). We show that the following set is dense in \(\mathbb S\).
\[
 E_{s,B}=\{q\in\mathbb S:B\in\mathcal B_s^q\text{ or }\mathbb F_2^{(\omega)}\setminus B\in\mathcal B_s^q\}.
\]
Given \(p\in\mathbb S\), try adjoining \(B\) to \(\mathcal B_s^p\),
leaving all other nodes unchanged. If this fails, some finite intersection
\(A\) from \(\mathcal B_s^p\) satisfies \(A\cap B\notin\mathcal A\).
For any finite intersection \(A'\) from the same family, \(A\cap A'\in\mathcal A\).
By upward closure \(A\cap A'\cap B\notin\mathcal A\), since otherwise
\(A\cap B\in\mathcal A\). Thus Lemma~\ref{lem:conditioning} gives
\((A\cap A')\setminus B\in\mathcal A\). Since
\[
 (A\cap A')\setminus B\subseteq A'\cap(\mathbb F_2^{(\omega)}\setminus B),
\]
the right side belongs to \(\mathcal A\). As \(A'\) was arbitrary, we
can adjoin the complement of \(B\) to obtain \(q\leq p\) in \(E_{s,B}\).

Since \(G\) meets \(E_{s,B}\), either \(B\) or its complement belongs
to \(\mathcal B_s^G\), hence to \(D_s\). Every element of \(D_s\)
contains a finite intersection from \(\mathcal B_s^G\), which belongs
to \(\mathcal A\) by the first paragraph. Upward closure gives
\(D_s\subseteq\mathcal A\).
\end{proof}

Write \(\bar D=(D_s)_{s\in(\mathbb F_2^{(\omega)})^{<\omega}}\).

\begin{lemma}\label{lem:pattern-density}
Fix an uncountable set \(A\subseteq2^\omega\) and a pattern \(r\in2^\omega\)
in \(V\). Densely many \(q\in\mathbb S\) admit an \(x\in A\) such that
\begin{equation}\label{eq:character}
 \{a\in \mathbb F_2^{(\omega)}:a\cdot x=r(|s|)\}\in\mathcal B_s^q
                  \qquad(s\in (\mathbb F_2^{(\omega)})^{<\omega}).
\end{equation}
\end{lemma}
\begin{proof}
Fix \(p\in\mathbb S\). For each node \(s\) and finite
\(\mathcal F\subseteq\mathcal B_s^p\) choose a witness to
\(\bigcap\mathcal F\in\mathcal A\). The set \(W\) of chosen witnesses
is countable since the set of nodes and each \(\mathcal B_s^p\) are countable.

For each \(w=((\mu_l)_{l\in L},c)\in W\) and positive integer \(m\) put
\[
 E_{w,m}=\{y\in 2^\omega:\lim_U|\widehat\mu_l(y\res l)|>1/m\}.
\]
Then \(|E_{w,m}|\leq c(m)\). Indeed, any \(c(m)+1\) distinct points
there would have distinct prefixes of length \(l\) for all sufficiently
large \(l\). For each such point \(y\),
\(\{l\in L:y\res l\in B_{\mu_l}(m)\}\in U\). Taking a sufficiently large
\(l\) in the finite intersection of these sets gives
\(|B_{\mu_l}(m)|\geq c(m)+1\), contradicting the witness bound.

The union of all exceptional sets is countable. Since \(A\) is uncountable,
choose
\[
 x\in A\setminus\bigcup_{w\in W}\bigcup_{m\geq1}E_{w,m}.
\]
For every \(w=((\mu_l)_{l\in L},c)\in W\) we have
\(\lim_U|\widehat\mu_l(x\res l)|\leq1/m\) for every \(m\geq1\), so
the limit is zero.

Fix \(s\) and finite \(\mathcal F\subseteq\mathcal B_s^p\), and let
\(((\mu_l)_{l\in L},c)\) be their chosen witness. For
\(\delta\in\{0,1\}\) and \(l\in L\),
\[
 \mu_l(\{a:a\cdot x=\delta\})
 =\sum_{a\in \mathbb F_2^l}\mu_l(a)\frac{1+(-1)^\delta\chi_{x\res l}(a)}2
 =\frac{1+(-1)^\delta\widehat\mu_l(x\res l)}2 .
\]
For \(\delta=r(|s|)\) the \(U\)-limit of this mass is \(1/2\), so the
indices where it is at least \(1/4\) form a member of \(U\).
Lemma~\ref{lem:conditioning} gives
\[
 \bigcap\mathcal F\cap\{a\in \mathbb F_2^{(\omega)}:a\cdot x=r(|s|)\}\in\mathcal A .
\]
Thus adjoining the set in \eqref{eq:character} to each \(\mathcal B_s^p\)
keeps all finite intersections in \(\mathcal A\). The resulting condition
\(q\leq p\) satisfies \eqref{eq:character} at every node for the same \(x\in A\).
\end{proof}

\begin{lemma}\label{lem:old-patterns}
In the extension by \(\mathbb S*\dot{\mathbb L}_{\bar D}\) there is
an \(\bar a\in\Pi\) such that for every uncountable \(A\subseteq2^\omega\)
in the ground model \(V\),
\begin{equation}\label{eq:old-patterns}
 2^\omega\cap V\subseteq\err_{\bar a}[A]+\mathbb F_2^{(\omega)}.
\end{equation}
\end{lemma}
\begin{proof}
Write \((b_j)_{j\in\omega}\) for the generic branch added by ultralaver
forcing. At each node \(s\) choose \(k_s\geq|s|\) with
\(\bigcup_{i<|s|}\supp(s(i))\subseteq[0,k_s)\). Since \(\mathcal B_*\subseteq D_s\),
from the stem onwards we can restrict successors to \(a\ne0\) with
\(a\res k_s=0\). Thus for some \(j_0\) and every \(j\geq j_0\),
\(b_j\ne0\), \(\min\supp(b_j)\geq j\), and \(\supp(b_j)\) is disjoint
from all earlier supports. Taking \(a_j\) to be the \(j\)-th unit vector
for \(j<j_0\) and \(b_j\) otherwise gives \(\bar a=(a_j)_j\in\Pi\).

Fix any uncountable \(A\subseteq2^\omega\) in \(V\) and \(r\in2^\omega\cap V\).
By Lemma~\ref{lem:pattern-density} and genericity, some \(q\in G\)
and \(x\in A\) satisfy \eqref{eq:character}. Thus at every node \(s\),
\(\{a\in\mathbb F_2^{(\omega)}:a\cdot x=r(|s|)\}\in D_s\).
Every tree has a strengthening whose successors from the stem onwards
always lie in the corresponding sets. Hence eventually \(b_j\cdot x=r(j)\).
Since \(\bar a\) agrees with this branch except for finitely many initial
entries, \(\err_{\bar a}(x)=^*r\), proving \eqref{eq:old-patterns}.
\end{proof}

To prepare for the preservation proof for \(\mathbb S*\dot{\mathbb L}_{\bar D}\),
return to the first extension \(V[G]\), where \(G\subseteq\mathbb S\)
is generic over \(V\). Consider an \(\mathbb L_{\bar D}\)-name \(\dot f\)
for a predictor. For each stem \(s\) we will construct a predictor \(g_s\)
in \(V[G]\) by deciding the table of \(\dot f\) on each interval while
keeping the stem fixed. We first treat finite-valued names.

\begin{lemma}\label{lem:ultralaver-pure-decision}
Let \(K\) be finite and \(\mathbb L_{\bar D}\Vdash\dot u\in K\).
For each \(s\in(\mathbb F_2^{(\omega)})^{<\omega}\) there is a unique
\(u_s\in K\) such that every tree \(T\in\mathbb L_{\bar D}\) with
stem \(s\) admits a tree \(T'\) satisfying
\[
 T'\leq T,\qquad \stem(T')=s,\qquad T'\Vdash\dot u=u_s.
\]
Deciding a name without changing the stem is called \emph{pure decision}.
Moreover, for every \(s\),
\[
 \{a\in \mathbb F_2^{(\omega)}:u_{s^\frown a}=u_s\}\in D_s.
\]
\end{lemma}
\begin{proof}
Identifying \(\mathbb F_2^{(\omega)}\) with \(\omega\), we obtain a
pure extension deciding \(\dot u\) below any \(T\) by \cite[Lemma 1.10]{gksw}.
Trees with the same stem are compatible \cite[proof of Lemma 1.2]{gksw},
so the decided value \(u_s\) depends only on \(s\).

Take a tree \(T\) with stem \(s\) forcing \(\dot u=u_s\).
For \(a\in\operatorname{succ}_T(s)\), the subtree \(T_{s^\frown a}\)
has stem \(s^\frown a\) and forces the same value. Thus
\(u_{s^\frown a}=u_s\), and the last assertion follows from
\(\operatorname{succ}_T(s)\in D_s\).
\end{proof}

Return to \(\dot f\). Fix \(i\geq1\) and suppose \(\mathbb L_{\bar D}\)
forces that \(\dot f\) is a predictor of class \(i\). Fix a stem \(s\).
For each \(t\geq2\) there are only finitely many possibilities for
\(\dot f\res J_t\). Apply Lemma~\ref{lem:ultralaver-pure-decision} to
this name and write \(u_{s,t}\) for the value decided purely at \(s\).
Thus for every tree \(T\) with stem \(s\) and every \(t\geq2\), there
is a tree \(T_t\) with
\[
 T_t\leq T,\qquad \stem(T_t)=s,\qquad T_t\Vdash\dot f\res J_t=u_{s,t}.
\]
Since \(u_{s,t}\) is uniquely determined in \(V[G]\) independently
of \(T\), the sequence \((u_{s,t})_{t\geq2}\) belongs to \(V[G]\).

For each \(n\in\omega\), using the unique \(t\) with \(n\in J_t\), define
\[
 g_{s,n}=u_{s,t}(n),\qquad g_s=(i,(g_{s,n})_{n\in\omega}).
\]
Then \(g_s\res J_t=u_{s,t}\) for every \(t\geq2\).
Each \(u_{s,t}\) is forced to be the value of \(\dot f\res J_t\),
so its entries satisfy the range and row sum requirements in
\eqref{eq:predictor-row-sum}. These are coordinatewise requirements,
so \(g_s\) is a predictor of class \(i\) in \(V[G]\). The trees \(T_t\)
may vary with \(t\), since we need no single tree deciding all the tables.

By the last part of Lemma~\ref{lem:ultralaver-pure-decision}, for each
\(t\) the set of \(a\) for which \(g_{s^\frown a}\) and \(g_s\) agree
on \(J_t\) belongs to \(D_s\). Taking the finite intersection for
\(2\leq t<b\) gives
\begin{equation}\label{eq:agreement}
 \{a:\forall t\in[2,b)\quad g_{s^\frown a}\res J_t=g_s\res J_t\}\in D_s
 \qquad(b\in\omega).
\end{equation}
Thus agreement on any prescribed finite initial sequence of intervals
holds on a set of successors in \(D_s\). Back in \(V\), we use this
fact to verify the agreement hypothesis of Lemma~\ref{lem:ultralimit}.

\begin{lemma}\label{lem:case-a}
The forcing \(\mathbb S*\dot{\mathbb L}_{\bar D}\) is proper and densely
preserving with respect to \((R_j)_j\).
\end{lemma}
\begin{proof}
By Lemma~\ref{lem:s-sigma-closed}, \(\mathbb S\) is \(\sigma\)-closed,
and ultralaver forcing is ccc, so the two-step iteration is proper.
We show that the dense subforcing \(Q\) of pairs \((p,T)\) whose second
component is an actual tree is preserving in the sense of
Definition~\ref{def:gk}. Let \(\dot G_Q\) be the canonical name for the
\(Q\)-generic filter. Fix a countable \(M\prec H(\theta)\) containing
\(Q\) and a \(y\) avoiding \(M\). By elementarity take parameters
defining \(Q\) as above in \(M\). For each \(Q\)-name in \(M\) and each
\(i\geq1\), take a name in \(M\) returning the original value if it is
a predictor of class \(i\), and the zero predictor of class \(i\)
otherwise. Proving avoidance for all these names of specified class
will cover every predictor in \(M[\dot G_Q]\).

\emph{Interpretations and pure decision at stems.}
In \(M\) take a condition of \(Q\), a finite sequence of predictor
names \((\dot f^k)_{k<m}\) and a \(Q\)-interpretation \((f^{*,k})_{k<m}\)
below that condition. By elementarity choose a witnessing decreasing
sequence \((p_l,T_l)_l\in M\) below it with
\[
 (p_l,T_l)\Vdash\forall k<m\quad \dot f^k\res l=f^{*,k}\res l
 \qquad\text{as codes}.
\]
Replace each \(\dot f^k\) by the name with the class of \(f^{*,k}\)
specified. Since coordinate \(0\) codes the class, this preserves
the value below \((p_l,T_l)\) for \(l\geq1\).
The sequence \((g_s^k)_{s,k}\) of predictors obtained by pure decision
can be coded by a real. By \(\sigma\)-closure of \(\mathbb S\) we can
choose in \(M\) a lower bound of the \(p_l\) deciding the entire sequence.
Put \(s_l=\stem(T_l)\) for \(l\geq1\). The decided predictors satisfy
\[
 g^k_{s_l}\res l=f^{*,k}\res l\qquad(l\geq1,\ k<m).
\]
Indeed, for each of the first \(l\) digits a tree deciding that digit
purely at \(s_l\) is compatible with \(T_l\) by equality of stems.
The values decided must therefore agree.

For each \(k<m\) and \(t\geq2\) consider the tables
\(g^k_{s_l}\res J_t\) for \(l=2^r<t\) with \(r\) a positive integer.
For fixed \(k\) they have the same class and there are \(O(\log(t+2))\)
of them. By Lemma~\ref{lem:combine-predictors} combine them into one
predictor in \(M\) for each \(k\). Since \(y\) avoids \(M\) and there
are only finitely many \(k\), for some \(t_*\) and all \(t\geq t_*\),
\(y\) avoids all these \(g^k_{s_l}\) on \(J_t\). Choose \(l=2^r>t_*\).
The table on \(J_t\) is at coordinate \(t-1\) of the code, so
\[
 \begin{array}{ll}
 g^k_{s_l}\res J_t=f^{*,k}\res J_t & (2\leq t\leq l),\\
 y\text{ avoids }g^k_{s_l}\text{ on }J_t & (l<t).
 \end{array}
\]
Thus if \(f^{*,k} R_j y\), then \(g^k_{s_l} R_j y\).
We use this \(T_l\) below.

\emph{Extending the first component.}
Below the chosen lower bound take a decreasing sequence in \(\mathbb S\cap M\)
meeting every dense subset of \(\mathbb S\) in \(M\), and let \(p_\infty\)
be its union. For each \(Q\)-name \(\dot f\in M\) for a predictor of
specified class, the conditions deciding the sequence of pure decisions
at all stems are dense in \(\mathbb S\). Thus \(p_\infty\) decides this
sequence. Write its value as \(g(\dot f)=(g_s(\dot f))_s\) and put
\[
 \mathcal G=\{g(\dot f):\dot f\in M\text{ is a \(Q\)-name for a predictor of specified class}\}.
\]
This family is countable since \(M\) is countable. Each sequence was
decided by a condition in the decreasing sequence, so by elementarity
\(\mathcal G\subseteq M\). In particular \(\mathcal G\) contains the
sequences \(g^k=(g_s^k)_s\), \(k<m\), obtained from the interpretation.

For every node \(s\) and \(g\in\mathcal G\), \(g_s\in M\), so
\(g_s R_j y\) for some \(j\). Put
\[
 j(s,g)=\min\{j\in\omega:g_s R_j y\},\qquad
 B(s,g)=\{a\in\mathbb F_2^{(\omega)}:g_{s^\frown a} R_{j(s,g)} y\}
\]
and for each \(s\) define
\[
 \mathcal B_s^{p^+}=\mathcal B_s^{p_\infty}\cup\{B(s,g):g\in\mathcal G\}.
\]
Each family \(\mathcal B_s^{p^+}\) is countable since \(\mathcal G\) is.

To verify \(p^+\in\mathbb S\), fix \(s\) and a finite intersection \(A\)
from \(\mathcal B_s^{p_\infty}\). The families in the decreasing sequence
are countable and belong to \(M\), so \(A\in M\).
Enumerate any finite \(\mathcal F\subseteq\mathcal G\) as
\((g^{(k)})_{k<d}\). Define \(A_b\) as in Lemma~\ref{lem:ultralimit}
with \(f^{a,k}=g^{(k)}_{s^\frown a}\) and \(f^{*,k}=g^{(k)}_s\).
For \(j_k=j(s,g^{(k)})\) we have \(f^{*,k} R_{j_k} y\).
By \eqref{eq:agreement},
\[
 p_\infty\Vdash A_b\in D_s,\qquad A\cap A_b\in\mathcal A
 \qquad(b\geq2).
\]
Indeed, \(p_\infty\) also forces \(A\in D_s\), since \(A\) is a finite
intersection from \(\mathcal B_s^{p_\infty}\). By
Lemma~\ref{lem:generic-ultrafilters} it forces \(A\cap A_b\in D_s\subseteq\mathcal A\).
Both \(A\cap A_b\) and \(\mathcal A\) are ground-model sets, so
\(A\cap A_b\in\mathcal A\) holds in \(V\). Lemma~\ref{lem:ultralimit}
gives \(A\cap\bigcap_{g\in\mathcal F}B(s,g)\in\mathcal A\), proving
that \(p^+\) is a condition.

\emph{Restricting the ultralaver tree.}
Enumerate \(\mathcal G\) as \((h^n)_{n\in\omega}\) and put
\[
 \mathcal G_r=\{h^n:n<r\}\cup\{g^k:k<m\}.
\]
The \(\mathcal G_r\) are finite, increasing, and exhaust \(\mathcal G\).
At each node \(s\) of depth \(r\) above the stem of \(T_l\), restrict
successors to \(\bigcap_{g\in\mathcal G_r}B(s,g)\).
Since \(p^+\) forces these sets to be in \(D_s\), the resulting tree
is a pure extension.

Fix a predictor name \(\dot f\in M\) of specified class and put
\(g=g(\dot f)\). At a node \(s\) of depth \(r\) with \(g\in\mathcal G_r\),
every retained successor \(a\in B(s,g)\) satisfies
\(g_{s^\frown a}R_{j(s,g)}y\), so \(j(s^\frown a,g)\leq j(s,g)\).
Since all later restrictions use the same sequence, induction gives
\(j(t,g)\leq j(s,g)\), hence \(g_t R_{j(s,g)}y\), at every node \(t\)
extending \(s\). If an extension could force failure of
\(\dot f R_{j(s,g)}y\), a further extension could decide an interval
\(J_u\), \(u\geq\max(2,j(s,g))\), on which avoidance fails. This
contradicts the value of \(\dot f\res J_u\) decided purely at its stem.

Thus the pair consisting of \(p^+\) and the restricted tree forces
that \(y\) avoids \(M[\dot G_Q]\). In particular the sequences from
the interpretation were included starting at the stem \(s_l\).
If \(f^{*,k}R_j y\), then \(g^k_{s_l}R_j y\), so the pair forces
\(\dot f^k R_j y\). Genericity over \(M\) follows from the first-stage
\(M\)-generic condition and the countable chain condition at the second
stage. This pair is the required condition in \(Q\).
\end{proof}

\subsection{The iteration and the values of the cardinal invariants}

\begin{proof}[Proof of Theorem~\ref{thm:em}]
Under \(\CH\) iterate \(\mathbb S*\dot{\mathbb L}_{\bar D}\) with
countable support for \(\omega_2\) stages. Both \(\mathbb F_2^{(\omega)}\)
and \((\mathbb F_2^{(\omega)})^{<\omega}\) are countable, and each
\(\mathcal B_s^p\) is a countable family of subsets of \(\mathbb F_2^{(\omega)}\).
Thus the dense subforcing of pairs with actual trees has size at most
\((2^{\aleph_0})^{\aleph_0}\cdot 2^{\aleph_0}=2^{\aleph_0}\).
By Lemma~\ref{lem:case-a} and the iteration facts in Section~2,
\(\CH\) holds in every intermediate model \(V_\alpha\), \(\alpha<\omega_2\),
and the full iteration is \(\aleph_2\)-cc. In each \(V_\alpha\) we can
therefore use Lemma~\ref{lem:selective} to choose a nonprincipal
ultrafilter \(U_\alpha\) satisfying \eqref{eq:selective} and define
\(\mathcal A\) and \(\mathbb S\) at that stage. No coherence between
the \(U_\alpha\) is required.

\emph{Proof that \(\covtE=\aleph_1\).}
By \eqref{eq:covt-alc} it suffices to show \(\daLc=\aleph_1\).
By Lemma~\ref{lem:case-a} and Theorem~\ref{thm:gk} the iteration is
densely preserving, hence weakly preserving. In the final model we have
\begin{equation}\label{eq:tail-r}
 \forall f\,(\text{predictor})\quad
          \exists y\in (\prod\bar{q})\cap V\quad f R y .
\end{equation}
Indeed, in \(V\) take a countable elementary submodel \(M\) containing
the iteration, a predictor name \(\dot f\), and a condition \(p\).
By Lemma~\ref{lem:avoid-countable} choose \(y\in\prod\bar q\) avoiding
\(M\). By weak preservation some \(q\leq p\) forces that \(y\) avoids
\(M[\dot G]\). In particular \(q\Vdash\dot f R y\). Since \(p\) was
arbitrary, this proves \eqref{eq:tail-r}.

For any \(z\in\prod\bar q\) in the final model, apply \eqref{eq:tail-r}
to the class \(1\) predictor \(f_n(\sigma,v)=1_{\{z(n)\}}(v)\).
The maximum bound in \eqref{eq:avoid-predictor} gives a
\(y\in(\prod\bar q)\cap V\) with \(\forall^\infty n\ y(n)\ne z(n)\).
By ground-model \(\CH\) and preservation of \(\aleph_1\),
\(|(\prod\bar q)\cap V|=\aleph_1\), so \(\aleph_1=\covtE=\daLc\).

\emph{Proof that \(\epat=\aleph_2\).}
In the final model take arbitrary \(A,B\subseteq2^\omega\) with
\(|A|=|B|=\aleph_1\). By Section~2, \(A,B\in V_\alpha\) for some
\(\alpha<\omega_2\). Since \(A\) is uncountable in \(V_\alpha\),
Lemma~\ref{lem:old-patterns} gives for the \(\bar a\in\Pi\) added at
stage \(\alpha\)
\[
 B\subseteq 2^\omega\cap V_\alpha\subseteq\err_{\bar a}[A]+\mathbb F_2^{(\omega)}.
\]
For each \(r\in B\) the witness \(x\in A\) still satisfies
\(\err_{\bar a}(x)=^*r\) in the final model. Thus no such \(A,B\)
satisfy Definition~\ref{def:epat}(3). Together with
Lemma~\ref{lem:epat-bounds} this gives \(\aleph_2\leq\epat\).

Every real in the final model occurs at an intermediate stage, and each
intermediate model satisfies \(\CH\), so \(\mathfrak c\leq\aleph_2\).
Since \(\epat\leq\mathfrak c\) by Lemma~\ref{lem:epat-bounds},
we conclude that \(\epat=\aleph_2\).
\end{proof}

\section*{Declaration of generative AI}
During the preparation of this work, the author used OpenAI Codex with
the \texttt{gpt-6.2-sol} and \texttt{gpt-6.3-astra} models to assist with
literature searches, the discovery and development of proofs, language
editing, and \LaTeX{} drafting.
The author independently checked,
reviewed, and revised all AI-assisted material and takes full
responsibility for the content of the paper.

\end{document}